\documentclass[11pt]{amsart}
\usepackage{amscd,amsmath,amssymb,amsfonts,verbatim}
\usepackage[cmtip, all]{xy}
\usepackage{enumitem}
\usepackage{MnSymbol}
\usepackage[a4 paper, left=3cm, right=3cm, top = 2.5cm, bottom = 2.5cm ]{geometry}
\usepackage{comment}
\usepackage[colorlinks, 
linkcolor=black,anchorcolor=black, citecolor=black, 
linkcolor=black]{hyperref}

\newtheorem{thm}{Theorem}[section]
\newtheorem{prop}[thm]{Proposition}
\newtheorem{lem}[thm]{Lemma}
\newtheorem{cor}[thm]{Corollary}

\theoremstyle{definition}
\newtheorem{ques}[thm]{Question}

\theoremstyle{definition}
\newtheorem{remk}[thm]{Remark}
\newtheorem{remks}[thm]{Remarks}

\newtheorem{defn}[thm]{Definition}

\newtheorem{exm}[thm]{Example}
\newtheorem{exms}[thm]{Examples}
\newtheorem{notat}[thm]{Notation}
\numberwithin{equation}{section}

{\hfill$\square$\end{defn}}
{\hfill$\square$\end{remk}}
{\hfill$\square$\end{remks}}
{\hfill$\square$\end{exm}}
{\hfill$\square$\end{exms}}
{\hfill$\square$\end{notat}}

\newcommand{\thmref}{Theorem~\ref}
\newcommand{\propref}{Proposition~\ref}
\newcommand{\corref}{Corollary~\ref}
\newcommand{\defref}{Definition~\ref}
\newcommand{\lemref}{Lemma~\ref}

\newcommand{\sA}{{\mathcal A}}

\newcommand{\sC}{{\mathcal C}}
\newcommand{\sD}{{\mathcal D}}
\newcommand{\sE}{{\mathcal E}}
\newcommand{\sF}{{\mathcal F}}

\newcommand{\sI}{{\mathcal I}}

\newcommand{\sK}{{\mathcal K}}
\newcommand{\sL}{{\mathcal L}}

\newcommand{\sO}{{\mathcal O}}
\newcommand{\sP}{{\mathcal P}}

\newcommand{\sS}{{\mathcal S}}

\newcommand{\sW}{{\mathcal W}}
\newcommand{\sX}{{\mathcal X}}

\newcommand{\A}{{\mathbb A}}

\newcommand{\F}{{\mathbb F}}
\newcommand{\G}{{\mathbb G}}
\renewcommand{\H}{{\mathbb H}}

\newcommand{\N}{{\mathbb N}}
\renewcommand{\P}{{\mathbb P}}
\newcommand{\Q}{{\mathbb Q}}

\newcommand{\Z}{{\mathbb Z}}

\newcommand{\fm}{{\mathfrak m}}

\newcommand{\ff}{{\mathfrak f}}

\newcommand{\Ker}{{\rm Ker}}

\newcommand{\Alb}{{\rm Alb}}
\newcommand{\CH}{{\rm CH}}

\newcommand{\surj}{\twoheadrightarrow}
\newcommand{\inj}{\hookrightarrow}
\newcommand{\red}{{\rm red}}

\newcommand{\Pic}{{\rm Pic}}
\newcommand{\Div}{{\rm Div}}
\newcommand{\Hom}{{\rm Hom}}

\newcommand{\Spec}{{\rm Spec \,}}
\newcommand{\sing}{{\rm sing}}
\newcommand{\Char}{{\rm char}}

\newcommand{\nr}{\rm nr}

\newcommand{\Et}{{\rm {\bf{Et}}}}
\newcommand{\Ev}{\rm Ev}
\newcommand{\spc}{\rm sp}

\newcommand{\NS}{{\operatorname{NS}}}
\newcommand{\id}{{\operatorname{id}}}

\newcommand{\Sch}{{\operatorname{\mathbf{Sch}}}}

\newcommand{\<}{\langle}
\renewcommand{\>}{\rangle}

\newcommand{\fin}{{\operatorname{\rm fin}}}

\newcommand{\Wedge}{{\Lambda}}
\newcommand{\eff}{{\operatorname{\rm eff}}}

\newcommand{\et}{{\textnormal{\'et}}}

\newcommand{\ds}{{/\kern-3pt/}}

\newcommand{\res}{{\operatorname{res}}}

\renewcommand{\log}{{\operatorname{log}}}

\newcommand{\Tor}{{\operatorname{Tor}}}

\newcommand{\Br}{{\operatorname{Br}}}

\newcommand{\Picc}{{\mathbf{Pic}}}

\newcommand{\un}{\underline}
\newcommand{\ov}{\overline}

\renewcommand{\dim}{\text{\rm dim}}

\newcommand{\tuborg}{\left\{\begin{array}{ll}}
\newcommand{\sluttuborg}{\end{array}\right.}

\newcommand{\zar}{{\rm zar}}

\newcommand{\homg}{{\rm homog}}

\newcommand{\reg}{{\rm reg}}

\newcommand{\ns}{{\rm NS}}
\newcommand{\dlog}{{\rm dlog}}

\newcommand{\ev}{{\rm ev}}
\newcommand{\inv}{{\rm inv}}
\newcommand{\alb}{{\rm alb}}

\newcommand{\Zars}{{\rm {\bf{Zar}}}}
\newcommand{\rsw}{{\rm rsw}}
\newcommand{\Rsw}{{\rm Rsw}}

\newcommand{\Sw}{{\rm sw}}
\newcommand{\Ar}{{\rm ar}}

\newcommand{\wt}{\widetilde}
\newcommand{\wh}{\widehat}
\newcommand{\cont}{{\rm cont}}

\newcommand{\coker}{{\rm Coker}}
\newcommand{\Fil}{{\rm fil}}

\newcommand{\n}{{\un{n}}}

\newcounter{elno}

\newcounter{elno-abc}   
\newenvironment{listabc}{
                         \begin{list}{\alph{elno-abc})
                                     }{\usecounter{elno-abc}}
                      }{
                         \end{list}}
\newcounter{elno-abc-prime}   

\begin{document}
\title[Zero-cycles and Brauer group]{Zero-cycles and Brauer group over
  local fields of finite characteristic}
\author{Amalendu Krishna, Subhadip Majumder}
\address{Department of Mathematics, South Hall, Room 6607, University of California
  Santa Barbara, CA, 93106-3080, USA.}
\email{amalenduk@math.ucsb.edu}
\address{Laboratoire de Math{\'e}matiques d'Orsay, 307, rue Michel Magat,
Facult{\'e} des Sciences d'Orsay, Universit{\'e} Paris--Saclay, 91405 Orsay Cedex, France.} 
\email{subhamajumdar.sxc@gmail.com}




\maketitle
\vskip .4cm

\begin{quote}\emph{Abstract.}
  Let X be a smooth projective variety over a local field of positive
  characteristic. We describe the right kernel and left cokernel of the
  Brauer--Manin pairing associated with X, thereby extending a classical theorem
  of Saito--Sato to positive characteristic. We apply this to describe the cokernel
  of the Albanese map on the degree-zero subgroup of the Chow group of zero-cycles
  on X. This extends Kai's analogous result in characteristic zero to positive
  characteristic. Other applications include extension of some results of Ieronymou
  from characteristic zero to positive characteristic.
\end{quote}

\setcounter{tocdepth}{1}
\tableofcontents

\vskip .4cm

\section{Introduction}\label{sec:Intro}
The Chow group of zero-cycles and the Brauer group are fundamental invariants of an algebraic variety. The aim of this paper is to study these groups for smooth projective varieties over local fields of positive characteristic, and to establish several
important results that are known over local fields of characteristic zero but have
remained open in positive characteristic. In this section, we introduce the necessary background and state our main results.

\subsection{The theorem of Saito--Sato}\label{sec:BM-thm}
Let $R$ be a complete discrete valuation ring with finite residue field
and let $k$ be the quotient field of $R$. Let
$X$ be a smooth, connected and complete $k$-variety.
Let $\CH_0(X)$ denote the Chow group of 0-cycles on $X$ and let $\Br(X)$ denote the
Brauer group of $X$. One knows that there is a natural pairing
(known as the Brauer--Manin pairing)   
\begin{equation}\label{eqn:BMP-00}
  \CH_0(X) \times \Br(X) \to {\Q}/{\Z}
\end{equation}
which is functorial with respect to morphisms of complete $k$-varieties.

When $X$ is geometrically integral of dimension one, Lichtenbaum
\cite{Lichtenbaum} (in characteristic zero) and Saito \cite{Saito-Invent}
(in positive characteristic) proved that ~\eqref{eqn:BMP-00} is a perfect pairing.
In particular, it induces an isomorphism
\begin{equation}\label{eqn:BMP-01}
  A_0(X) \xrightarrow{\cong} \Hom({\Br(X)}/{\Br_0(X)}, {\Q}/{\Z}),
\end{equation} where $A_0(X)\subset \CH_0(X)$ denotes the subgroup of degree-zero
0-cycles, and $\Br_0(X)$ denotes the image of the pullback map
$\Br(k) \to \Br(X)$.

It was an open question whether the results of Lichtenbaum and Saito
could be extended to higher dimensions. This question was answered negatively by
Parimala--Suresh \cite{Parimala-Suresh}, who showed that, in general, the pairing
~\eqref{eqn:BMP-00} can have a nontrivial left kernel when $\dim(X) = 2$.

To say something about the right kernel of ~\eqref{eqn:BMP-00},
let us suppose that $X$ admits a regular
model $\sX$ which is finite type, proper, and flat over $R$.
In this setting, one observes that ~\eqref{eqn:BMP-00} induces natural
homomorphisms (this uses the fact that $\Br(R) = 0$)
\begin{equation}\label{eqn:BMP-02}
  \theta_X \colon \Br(X) \to \Hom(\CH_0(X), {\Q}/{\Z});
\end{equation}
\begin{equation}\label{eqn:BMP-03}
  \theta^\star_X \colon A_0(X) \to \Hom({\Br(X)}/{\Br(\sX) + \Br_0(X)}, {\Q}/{\Z}).
\end{equation}

A major problem concerning the pairing ~\eqref{eqn:BMP-00} is to describe the
kernel of $\theta_X$ and the cokernel of $\theta_X^\star$. In
\cite{Saito-Sato-ENS}, Saito--Sato made a major breakthrough in the study of the
Brauer--Manin pairing by resolving this problem. They showed that,
if $k$ is a local field of characteristic zero and $X$ is geometrically integral
over $k$, then $\Ker(\theta_X) = \Br(\sX)$ and $\coker(\theta^\star_X) = 0$.
This was conjectured by Colliot-Th{\'e}l{\`e}ne
\cite[Conj.~1.4]{CT-Bordeaux}, and its  prime-to-$p$ part was
solved by Colliot-Th{\'e}l{\`e}ne--Saito \cite{CTSaito}.
However, the problem has remained open in positive characteristic.
The methods of \cite{Saito-Sato-ENS} break down in positive characteristic.
One reason is that an essential ingredient in the proofs of op. cit. is Mattuck's
theorem \cite{Mattuck}, which does not hold in positive characteristic.

The first result of this paper is the following extension of the theorem
of Saito--Sato which verifies Colliot-Th{\'e}l{\`e}ne's prediction
in positive characteristic, when
$X$ admits a semistable (but not necessarily strictly semistable) reduction.

\begin{thm}\label{thm:Main-3}
  Let $\sX$ be a projective and flat $R$-scheme which is connected and regular.
  Assume that the generic fiber $X$ of $\sX$ is a smooth $k$-scheme and the
  reduced closed fiber is a simple normal crossing divisor on $\sX$. Then
  $\Ker(\theta_X) = \Br(\sX)$ and $\theta^\star_X$ is surjective.
\end{thm}
  
  \vskip.2cm

As a byproduct of the proof of \thmref{thm:Main-3}, we obtain 
the following result. The analogous result over characteristic zero local
fields was proven by Colliot-Th{\'e}l{\`e}ne-Saito \cite{CTSaito}
(prime-to-$p$ case) and Saito--Sato \cite{Saito-Sato-ENS} (general case).

\begin{thm}\label{thm:Main-5}
  Let $X$ be as in \thmref{thm:Main-3}. There is an inclusion of
  abelian groups
  \begin{equation}\label{eqn:Main-5-0}
  \frac{\Br(X)}{\Br(\sX) + \Br_0(X)} \inj
  \left(\stackrel{\infty}{\underset{i =1}\bigoplus} {\Q_p}/{\Z_p}\right)
  \bigoplus T,
  \end{equation}
  where $T$ is finite. In particular, we have the following.
  \begin{enumerate}
  \item
    $\frac{\Br(X)}{\Br(\sX) + \Br_0(X)}\{p'\}$ is finite.
  \item
    $\frac{\Br(X)}{\Br(\sX) + \Br_0(X)} \otimes_\Z {\Z}/n$ is finite for every
    integer $n$ prime to $p$.
    \end{enumerate}
\end{thm}

\begin{remks}\label{remks:Main-5-1}
  (1) The inclusion of ~\eqref{eqn:Main-5-0} is known to be an isomorphism when
  $\dim(X) =1$ and $g(X) > 0$.
  This shows that item (1) fails for the $p$-primary torsion
  group in general. However, we expect item (2) to hold for every integer $n$.

  (2) The inclusion in ~\eqref{eqn:Main-5-0} may not be an isomorphism (cf.
  Example~\ref{exm:Trivial-Br-p}).
  \end{remks}

\subsection{Theorems of Ieronymou}\label{sec:Ier**}
One of the applications of \thmref{thm:Main-3} (and its mixed
characteristic analogue) is to determine conditions
on a variety $X$ over a local field $k$ under which all Brauer classes
on $X$ have constant values on the $k$-points of $X$.
This problem is important in the study of the Brauer--Manin obstruction to
Hasse principle and weak approximation. In \cite{Ieronymou},
Ieronymou proved several
results of this kind in characteristic zero.

One of these says that
if $k$ is a $p$-adic field, and $\sX$ is a smooth
projective scheme over $\sO_k$ with generic fiber $X$ such that the special
fiber is separably rationally connected (cf. \cite{Kollar-Szabo}),
then every Brauer class in $\Br(X)$
induces the constant evaluation map on $X(k)$. He proved a similar result if the
generic fiber of $\sX$ is an Enriques surface (cf. \cite{CDL}).

The first application of \thmref{thm:Main-3} is the following extension of
a theorem of Ieronymou to positive characteristic. 

\begin{thm}\label{thm:Main-2}
  Let $R$ be a henselian discrete valuation ring with finite residue field $\ff$.
  Let $\sX$ be a connected, smooth and projective $R$-scheme with generic fiber
  $X$. Assume that the closed fiber of $\sX$ is a separably
rationally connected variety over $\ff$. Then
\[
  {\ev}_{\sA} \colon X(k) \to {\Q}/{\Z}
  \]
  is a constant map for every $\sA \in \Br(X)$.
\end{thm}

Using similar techniques which don't directly rely on \thmref{thm:Main-3}, we
also obtain the following extension of Ieronymou's theorem for Enriques surfaces to
positive characteristic.

\begin{thm}\label{thm:Main-6}
  Let $R$ be a henselian discrete valuation ring with finite residue field and let
$k$ be the quotient field of $R$.
  Let $\sX$ be a connected, smooth and projective $R$-scheme with generic fiber
  $X$. Assume that $X$ is an Enriques surface over $k$.  
Let $\sA \in \Br(X)$ have odd order. Then the evaluation
  map ${\ev}_{\sA} \colon X(k) \to {\Q}/{\Z}$ is constant.
  \end{thm}

\subsection{Theorems of Lichtenbaum and Kai}\label{sec:Kai-thm}
The Albanese map is known to play an important role in the study of the Chow
group of $0$-cycles on smooth projective varieties over fields. If $X$ is a
smooth projective variety over a field $k$, and $\Alb_X$ denotes its
Albanese variety (which exists by \cite[p.~45--46]{Lang}), then the Albanese map
is unfortunately not always surjective (unless $k$ is finite or algebraically
closed), and describing its cokernel is, in general, a difficult problem.

In this paper, we consider this problem over local fields.
Suppose first that $k$ is a local field of characteristic zero and
$\ov{k}$ is an algebraic closure of $k$ with Galois group $\Gamma$. 
Let $X$ be a geometrically integral smooth projective variety over $k$ and
$\ov{X}$ be the base change of $X$ to $\ov{k}$.
If $\dim(X) =1$, Lichtenbaum proved a duality theorem
in \cite{Lichtenbaum} which says that $\coker(\alb_X)$ is finite, and is
canonically Pontryagin dual to the cokernel of the degree map
$\Pic(\ov{X})^{\Gamma} \to \Z$.
A characteristic free proof of Lichtenbaum's duality was given 
by Saito \cite{Saito-Invent}.

When $k$ is a local field of characteristic zero, Kai \cite{Kai}
proposed a conjectural
formula for the Albanese cokernel in higher dimensions. He proved
this formula under the assumption that the Picard scheme of a smooth model is
smooth. Kai's result, in turn, provided a higher-dimensional extension of
Lichtenbaum's duality theorem.

The higher-dimensional extension of Lichtenbaum's theorem has remained an open
problem in positive characteristic,
and there is no conjectural formula for the Albanese cokernel.
As the final application of \thmref{thm:Main-3}, we extend Kai's duality theorem
to positive characteristic as follows. This shows that his proposed formula for the
Albanese cokernel may be true in positive characteristic too.

\begin{thm}\label{thm:Main-4}
  Let $\sX$ be as in \thmref{thm:Main-3}. Assume additionally that
  $\sX$ is smooth over $S$ and $X$ is geometrically integral over $k$. Let $k_s$
  denote a separable closure of $k$ and let $\Gamma$ denote the Galois group of
  ${k_s}/k$. Let $X^s$ denote the base change of $X$ by $k_s$.
  Assume that the Picard scheme $\Picc(\sX)$ is smooth over $S$.
  Then we have the following.
  \begin{enumerate}
  \item
    The cokernel of the Albanese map
    \[
    \alb_X \colon A_0(X) \to \Alb_X(k)
    \]
  is a finite $p$-group.
 \item
$\coker(\alb_X)$ is canonically Pontryagin dual to the cokernel of the map
  \[
  \Pic(X^s)^\Gamma \to \ns(X^s)^\Gamma.
  \]
  \end{enumerate}
\end{thm}

 \begin{remk}\label{remk:Main-4-0}
   \thmref{thm:Main-4} implies that the Albanese cokernel of $X$ is finite.
   The finiteness of the Albanese cokernel in higher dimensions was not known
   in positive characteristic.
   In characteristic zero, Saito--Sujatha \cite{Saito-Sujatha} proved without any
   assumption on $\Picc(\sX)$ that the Albanese cokernel is finite. But their
   proof does not extend to positive characteristic due to the failure of
   Mattuck's theorem \cite{Mattuck}.
\end{remk}

\vskip .2cm

\subsection{Outline of proofs}\label{sec:Outline}
We briefly describe the key steps in the proofs of Theorems~\ref{thm:Main-3}
and ~\ref{thm:Main-4}. The first part of Theorem~\ref{thm:Main-3}
is essentially an application of the results of \cite{KM-2}.
The main difficulty lies in proving its second part. The strategy for proving
this is to proceed by induction on the dimension of $\sX$ to reduce to the
case when $\sX$ is a relative curve over the base which was considered by
Saito \cite{Saito-Invent}. The key result which allows us to use the
induction argument is \thmref{thm:SC-change-7}. We prove this using a
specialization argument about the behavior of the Swan conductor of a Brauer
class on the generic fiber of $\sX$ when we restrict it to a good hypersurface
section of $\sX$ with respect to its embedding into a projective space over the
base. This specialization
argument uses the Bertini theorem from \S~\ref{sec:Bertini} and several
properties of the refined Swan conductor, proven in \cite{KM-2}.

To prove \thmref{thm:Main-4}, we follow the characteristic zero strategy of Kai
\cite{Kai}, although each step of the argument becomes more delicate in positive
characteristic. The proof has three main ingredients: \thmref{thm:Main-3},
\thmref{thm:Milne-4}, and Milne's positive characteristic generalization of Tate
duality for abelian varieties over $p$-adic fields (cf. \propref{prop:Milne-1}).

Theorem~\ref{thm:Milne-4} allows us to establish a direct relationship between
the Brauer--Manin and Tate--Milne pairings. Our proof of this theorem is
completely different from the characteristic zero argument in \cite{Kai}. Once
this relationship is established, \thmref{thm:Main-3} reduces the proof of
\thmref{thm:Main-5} to an injectivity statement for a certain relative Brauer
group upon passing from the model to its special fiber. This injectivity is then
obtained using the smoothness of the Picard scheme, together with a classical
result of Grothendieck on the Brauer group of the model.

In \S~\ref{sec:Ref-SW}, we review several results from \cite{KM-2} that are
used throughout this paper. In \S~\ref{sec:Esp}, we study the specialization
of Swan conductor and prove the main specialization theorem. In \S~\ref{sec:BMP},
we prove \thmref{thm:SC-change-7}, and in \S~\ref{sec:BMP-2}, we complete the
proof of Theorem~\ref{thm:Main-3}.  We begin the proof of \thmref{thm:Main-4} in
\S~\ref{sec:Kai} and complete it in \S~\ref{sec:Kai-2}. Section~\ref{sec:Bertini}
contains the proof of the Bertini theorem, which is a key ingredient in the
proofs of our main results.

\subsection{Notation}\label{sec:Notn}
We shall follow the following common notation throughout this paper.

We fix a prime $p$ for all of this paper and assume all schemes to be Noetherian
and separated $\F_p$-schemes. For a field $k$, we let $k_s$
(resp. $\ov{k}$)
denote a chosen separable (resp. algebraic) closure of $k$ such that
$k_s \subset \ov{k}$. If $k$ is a discrete valuation field, then
$\sO_k$ will denote the ring of integers of $k$.

For a commutative ring $A$, an $A$-scheme will mean a separated scheme over
$\Spec(A)$ and a subscheme will mean a locally closed subscheme.
We shall let $\Sch_A$ denote the category of separated Noetherian $A$-schemes.
The product $X \times_{\Spec(A)} Y$ will be written as $X \times_A Y$.
For a ring homomorphism $A \to A'$ and $X \in \Sch_A$, we shall write
$X \times_{\Spec(A)} \Spec(A')$ as $X_{A'}$.
For a scheme $X$, we let $X^{(q)}$ (resp. $X_{(q)}$) denote the set of points on $X$
having codimension (resp. dimension) $q$. We let $X_\reg$ (resp. $X_\sing$)
denote the regular (resp. singular) locus of $X$. All intersections of subschemes
of a scheme in this paper will be assumed to be scheme-theoretic.
For a point $x \in X$, we let
$k(x)$ denote the residue field of $x$. If $X$ is reduced, we shall let $X^N$
denote the normalization of $X$.
We let $\Sch_X$ denote the category of separated schemes over $X$.

For an abelian group $A$, we shall write $\Tor^1_{\Z}(A, {\Z}/n)$ as
$A[n]$ and $A/{nA}$ as $A/n$.
The tensor product $A \otimes_{\Z} B$ will be written as $A \otimes B$.
We shall let $A\{p\}$ (resp. $A\{p'\}$) denote the
subgroup of elements of $A$ which are annihilated by a power of (resp.
an integer prime to) $p$.

We shall let $\N_0$ (resp. $\N$) denote the set of non-negative (resp.
positive) integers. For $n \in \N_0$, we let $J^0_n = \{0, \ldots , n\}$ and
$J_n = J^0_n \cap \N$.  For a prime $p$, the symbol $I_p$ will denote the set of
all positive integers prime to $p$. If $F$ is a functor (e.g., a cohomology group)
from any category of schemes to
another category, and $X = \Spec(A)$ is an affine scheme, we shall usually write
$F(X)$ as $F(A)$.

\section{Kato filtration and refined Swan conductor}\label{sec:Ref-SW}
In this section, we recall Kato filtration and refined Swan conductor
on the {\'e}tale cohomology with torsion coefficients.
We also recollect several results from \cite{KM-1} and \cite{KM-2} which will be
used throughout this paper. Readers familiar with these results
can skip this section.

\subsection{$p$-adic {\'e}tale cohomology}\label{sec:p-adic-coh}
Given an  $\F_p$-scheme $X$, we let
$W_*\Omega^\bullet_X: = \{W_m\Omega^q_X\}_{q \ge 0, m \ge 1}$
denote the $p$-typical pro-de Rham--Witt complex of $X$ (cf. \cite{Illusie}). For $q, m \ge 1$, we let $W_m\Omega^q_{X, \log}$ be the image of
the map of {\'e}tale sheaves $\dlog \colon {\sK^M_{q,X}}/{p^m} \to W_m\Omega^q_X$,
given by $\dlog(\{x_1, \ldots , x_q\}) = \dlog[x_1]_m \wedge \cdots
\wedge \dlog[x_q]_m$, where $\sK^M_{q, X}$ is the improved Milnor $K$-theory sheaf
(cf. \cite[Chap.~I, \S~5.7]{Illusie}, \cite[\S~1.2]{Morrow-ENS}).
This map is bijective if $X$ is regular (cf. \cite[Thm.~5.1]{Morrow-ENS}).
We let $ W_m\Omega^q_{X, \log} = 0$ if either $q < 0$ or $m \le 0$.
We let $\Br(X)$ denote the cohomological
Brauer group $H^2_\et(X, \sO^\times_X)$ of $X$. If $X$ is regular, then $\Br(X)$ is
a torsion group and the restriction map
$\Br(X) \to \Br(U)$ is injective for any open $U \subset X$
(cf. \cite[Lem.~3.5.3, Thm.~3.5.7]{CTS}). 

We let ${\Zars}_{\F_p}$ (resp. ${\Et}_{\F_p}$) denote the big Zariski
(resp. {\'e}tale)
site of the category of $\F_p$-schemes.
For $X \in \Sch_{\F_p}$, we let $\sD_{\et}(X)$ denote the bounded derived category of
{\'e}tale sheaves on $X$.
Given any $n \in I_p$ and $q \in \Z$, we let ${\Z}/n(q)$ denote $q$-th power of
the classical {\'e}tale sheaf $\mu_n$ of $n$-th roots of unity on
${\Et}_{\F_p}$ (cf. \cite[p.~163]{Milne-EC}).

For $q \in \Z$ and $n = p^mr \in \N$ with $r \in I_p$, we let
${\Z}/n(q) := {\Z}/r(q) \oplus W_m\Omega^q_{(-,\log)}[-q]$
and consider it as a complex of sheaves on ${\Et}_{\F_p}$.
For $X \in \Sch_{\F_p}$, we let $H^i_\et(X, \Z/n(j)) := \H^i_\et(X, \Z/n(j))$.
If $r' \in \N$ such that $r \mid r'$ and $r' \in I_p$, we have a natural map
$\Z/r(q) \to \Z/r'(q)$, induced by the maps ${\Z}/r \cong \frac{1}{r}\Z/\Z \inj
\frac{1}{r'}\Z/\Z \cong \Z/r'$ and $\mu_r \inj \mu_{r'}$. On the other hand, the
map $\ov{p} \colon W_m\Omega^q_{(-,\log)} \to W_{m+1}\Omega^q_{(-,\log)}$
(cf. \cite[Lem.~6.14]{KM-1}) induces a
canonical map $\Z/p^m(q) \to \Z/p^{m+1}(q)$. As a result, we have canonical maps
$\Z/n(q) \to \Z/n'(q)$, whenever $n \mid n'$. In particular,
$\{\Z/n(q)\}_{n \ge 1}$ form an ind-object in the category of complexes of
sheaves on ${\Et}_{\F_p}$ for any given $q \ge 0$. 
We let $H^i_\et(X, {\Q}/{\Z}(j)) = \varinjlim_n H^i_\et(X, \Z/n(j))$.
We shall be interested in the following  cohomology groups in this paper.

\begin{defn}\label{defn:Coh-sheaf}
  For $X \in \Sch_{\F_p}$ and $q \in \N$, we let $H^q(X) =  H^q_\et(X, {\Q}/{\Z}(q-1))$
  so that $H^q(X)\{p\} = H^q_\et(X, {\Q_p}/{\Z_p}(q-1))$.
For $n \in \N$, we let $H^q_n(X) = H^q_\et(X, {\Z}/{n}(q-1))$.
We shall often use the notation $H^q_\infty(X)$ for $H^q(X)$.
\end{defn}

By \cite[Lem.~7.1]{KM-1}, the canonical map $H^q_{p^m}(R) \to H^q(R)$ is injective
and identifies $H^q_{p^m}(R)$ as $H^q(R)[p^m]$ if $R$ is a regular local
$\F_p$-algebra.
This holds for the map $H^q_n(R) \to H^q(R)$ for every $n \ge 1$ if $q \le 2$.
There is a cup product pairing
\begin{equation}\label{eqn:Pairing-1}
    \{ \ , \ \} \colon H^q_n(R) \otimes K_r^M(R) \to H^{q+r}_n(R);
\end{equation}
\[
\chi \otimes \{a_1,\ldots,a_r\} \mapsto \{\chi, a_1,\ldots,a_r\} =
\chi \cup \beta^r_n(R)(\{a_1,\ldots,a_r\})
\]
for every $n \in \N$, where $K^M_r(R)$ is the improved Milnor $K$-group of $R$ and
$\beta^q_n({R}) \colon K^M_q(R) \to H^q_\et(R, {\Z}/{n}(q))$
is the Norm-residue (also called the Bloch-Kato) map.

\begin{exm}\label{exm:Brauer-coh}
  Let $X$ be a normal  $\F_p$-scheme.
  Using the Kummer sequence (cf. \cite[Chap.~II, Exm.~2.18(b)]{Milne-EC})
and the exact sequence
\begin{equation}\label{eqn:Omega-1}
0 \to \sO^{\times}_X \xrightarrow{p^m}  \sO^{\times}_X \xrightarrow{\dlog}
W_m\Omega^1_{X, \log} \to 0
\end{equation}
of {\'e}tale sheaves on $X$, one gets that
${\Z}/n(1) \cong (\sO^{\times}_X \xrightarrow{n}  \sO^{\times}_X)[-1]$ in $\sD_\et(X)$
for every integer $n \ge 1$. In particular, there is a canonical exact sequence
\begin{equation}\label{eqn:Kummer}
  0 \to {\Pic(X)}/n \to H^2_\et(X, {\Z}/n(1)) \to \Br(X)[n] \to 0.
  \end{equation}
It follows that there are canonical isomorphisms
$H^2_\et(R, {\Z}/n(1)) \xrightarrow{\cong} \Br(R)[n]$ for all integers $n \ge 1$
and $H^2(R) \cong \Br(R)$ if $R$ is a normal $\F_p$-algebra which is either a
unique factorization domain (ufd) or a semi-local ring.
\end{exm}

\vskip .2cm

\subsection{Kato filtration on cohomology and Brauer group}\label{sec:K-fil}
If $A$ is a local ring, we let $A^h$ (resp. $\wh{A}$) denote the henselization
(resp. completion) of $A$ with respect to its maximal ideal.
If $X$ is a Noetherian scheme and $Z \subset X$ is a closed subset, we let
$\Div_Z(X)$ denote the free abelian group of Weil divisors on $X$ whose supports
are contained in $Z$. We let $\Div^{\eff}_Z(X) \subset \Div_Z(X)$ be the subgroup
of effective divisors. We let $\Div(X) = \Div_X(X)$ and
$\Div^{\eff}(X) = \Div^{\eff}_X(X)$.
If $X$ is a connected and regular, and $E \subset X$ is a
simple normal crossing (snc) divisor on $X$, we say that $(X,E)$ is an
snc-pair. A morphism $f \colon (X', E') \to (X,E)$ of
snc-pairs is a morphism of schemes $f \colon X' \to X$ such that $f^*(E)
\in \Div_{E'}(X')$. In particular, $f(U') \subset U$, where
$U' = X' \setminus E'$.
If $X$ is integral with function field $K$ and $y \in X^{(1)}$, 
we let $K_y$ (resp. $\wh{K}_y$) denote the field of fraction of
$\sO^h_{X,y}$ (resp. $\wh{\sO_{X,y}}$).

We let $q \in \N$ and $n \in \N_0$. If $K$ is a henselian discrete valuation field
(hdvf) of characteristic $p$ with the ring of integers $\sO_K$ and the maximal
ideal $\fm_K$, we let $\Fil_nH^q(K)$ be the subgroup of $H^q(K)$ consisting of
elements $\chi$ such that the cup product $\{\chi, 1 + \fm^{n+1}_K\sO_L\}$ is
zero in $H^3(L)$ for every hdvf $L$ over $K$ such that $\sO_K \subset \sO_L$
and $\fm_K\sO_L = \fm_L$ (cf. \cite[Prop.~6.3]{Kato-89}).
This defines an increasing filtration on $H^q(K)$ such that
$H^q(K) = \bigcup_n \Fil_nH^q(K)$. If $m \in \N$, we
let $\Fil_nH^q_{p^m}(K) := H^q_{p^m}(K) \bigcap \Fil_nH^q(K)$. For $q \in J_2$,
we let $\Fil_nH^q_{m}(K) := H^q_{m}(K) \bigcap \Fil_nH^q(K)$. This definition
is meaningful in view of \cite[Lem.~7.1]{KM-1}.
If $\chi \in H^q(K)$, we let $\Sw(\chi)$ denote the least integer
$n \in \N_0$ such that $\chi \in \Fil_nH^q(K)$ and call it the Swan conductor of
$\chi$. 

We now let $(X,E)$ be an snc-pair such that $X$ is an $\F_p$-scheme. Let
$E_1, \ldots , E_r$ denote the irreducible components of $E$, and let
$j \colon U \inj X$ be the inclusion of the complement of $E$ in $X$.
Let $K$ denote the function field of $X$. Let $y_i$ denote the generic
point of $E_i$ and let $K_i$ (resp. $\wh{K}_i$) be the quotient field of
$\sO^h_{X, y_i}$ (resp. $\wh{\sO_{X, y_i}}$). Let
$\ov{h}_i \colon \Spec({\sO^h_{X, y_i}}) \to X$ and
${h}_i \colon \Spec(K_i) \to U$ denote the canonical maps.
If $\chi \in H^q(U)$ for some $q \ge 1$, we define the Swan conductor of $\chi$ along $E_i$, denoted by $\Sw_{E_i}(\chi)$, to be the Swan conductor of the
image of $\chi$ under the restriction map $H^q(U) \to H^q(K_i)$. 

We fix integers $m, q \in \N$ and let $D = \sum_i n_iE_i \in \Div^{\eff}(X)$.
For $i \in J_r$, let $j_i \colon H^{q}_{m}(U)
\to H^{q}_{m}(K_i)$ be the canonical restriction map. 
The Kato filtrations of $H^{q}_{m}(U)$ and $H^{q}(U)$ (as defined by Kato
\cite[\S~7,8]{Kato-89}) are defined as follows.

\begin{defn}(cf. \cite[\S~7,8]{Kato-89}, \cite[Defn.~2.7]{Kerz-Saito-ANT})
  \label{defn:Log-fil-D} 
  We  let
 \[
  \Fil_DH^{q}_{m}(U) :=
  \Ker \left(H^{q}_{m}(U) \xrightarrow{\bigoplus j_i} \ 
  \stackrel{r}{\underset{i =1}\bigoplus} 
  \frac{H^{q}_{m}(K_i)}{\Fil_{n_i} H^{q}_m(K_i)}\right); \ \ 
  \Fil_DH^{q}(U) := {\varinjlim}_m \Fil_DH^{q}_{m}(U).
\]
\end{defn}

If $D = 0$ (i.e., $n_i = 0$ for every $i$), we shall write
$\Fil_DH^{q}_{m}(U)$ (resp. $\Fil_DH^{q}(U)$) as
$\Fil_0H^{q}_{m}(U)$ (resp. $\Fil_0H^{q}(U)$).

\begin{remks}\label{remks:Log-fil-D-0}
  (1) \ We note that the above  definition of  $\Fil_DH^{q}_{m}(U)$ is not affected
  if we replace any $K_i$ by $\wh{K}_i$ (cf. \cite[Cor.~7.16]{KM-1}).

  (2) \ Another point to note concerning the above definition is that
  $\Fil_DH^{q}_{m}(U)$ depends both on the support of $D$ and the multiplicities of
  the components of $D$. For instance, if we let $1 \le r' < r, \ 
  E' = {\sum}^{r'}_{i=1} E_i, \ D = {\sum}^{r'}_{i=1} n_iE_i$
  (i.e., $n_i = 0 \ \forall \ i > r'$) and $U' = X \setminus E'$, then
  $\Fil_{D}H^{q}_{m}(U') \neq \Fil_DH^{q}_{m}(U)$.

 (3) \ \ Suppose $n_i \ge 1$. It follows from \defref{defn:Log-fil-D} that there is an injective map 
  $$\frac{\Fil_DH^q(U)}{\Fil_{D-E_i}H^q(U)}\inj \frac{\Fil_{n_i}H^q(K_i)}{\Fil_{n_i-1}H^q(K_i)}.$$
  In particular, for any $\chi \in \Fil_DH^q(U)$, $\Sw_{E_i}(\chi)=n_i$ iff $\chi$ has non zero image in $\frac{\Fil_DH^q(U)}{\Fil_{D-E_i}H^q(U)}$.
 
 (4) \ Finally, note that in \cite{KM-1}, $\Fil_DH^{q}_{m}(U)$ is denoted by
  $\Fil^\log_DH^{q}_{m}(U)$.
\end{remks}

The following results describe some properties of $\Fil_DH^{q}_{m}(U)$ which
will be used throughout this paper.

\begin{lem}\label{lem:Log-fil-D-1} 
For $q\in \N$, we have the following.
  \begin{enumerate}
  \item
  If $0 \le D \le D'$, then $\Fil_DH^{q}(U) \subset \Fil_{D'}H^{q}(U)$.   
\item
  $j^*(H^q(X)) + H^{q}(U)\{p'\} \subset \Fil_0H^{q}(U)$. In particular,
  $\frac{\Fil_{D'}H^{q}(U)}{\Fil_{D}H^{q}(U)}$ is a $p$-primary torsion group if
  $0 \le D \le D'$.
\item
  $H^{q}(U) = {\varinjlim}_{|D| \subseteq E} \Fil_DH^{q}(U)$.
\end{enumerate}
\end{lem}
\begin{proof}
See \cite[Lem.~3.4]{KM-2}.
\end{proof}

\begin {prop}\label{prop:Fil-functorial}
Let $f \colon (X',E') \to (X,E)$ be a morphism of snc-pairs and let
$U' = X'\setminus E'$. Let $D \in \Div^{\eff}_E(X)$ and 
$D' \in \Div^{\eff}_{E'}(X')$ such that $D' \ge f^*(D)$. Then $f^* \colon
H^q(U) \to H^q(U')$ restricts to a homomorphism
$f^* \colon \Fil_D H^{q}(U) \to \Fil_{D'} H^{q}(U')$ for every $q \in \N$.
\end{prop}
\begin{proof}
 See \cite[Cor.~8.9]{KM-1}
\end{proof}

If we let $q =2$ in  Definition~\ref{defn:Log-fil-D}, then
the canonical isomorphism $H^2(K_i) \xrightarrow{\cong} \Br(K_i)$ shows that
the map $j_i \colon H^{2}(U) \to H^2(K_i)$ factors through $\Br(U)$
(cf. ~\eqref{eqn:Kummer}). The following definition therefore is meaningful.

\begin{defn}\label{defn:Log-Br}
  We let
  \[
  \Fil_D\Br(U):=
  \Ker \left(\Br(U) \xrightarrow{\bigoplus j_i} \
  \stackrel{r}{\underset{i =1}\bigoplus} 
  \frac{H^2(K_i)}{\Fil_{n_i} H^{2}(K_i)}\right).
  \]
\end{defn}
If $D = 0$, we shall write $\Fil_D\Br(U)$ as $\Fil_0 \Br(U)$.
One has inclusions
$\Br(X) \subset \Fil_0 \Br(U) \subset \Fil_D\Br(U) \subset \Fil_{D'}\Br(U)$ if
$D' \ge D \ge 0$.
The family $\{\Fil_D\Br(U)\}_{D \in \Div^\eff_E(X)}$ will be referred to as the
`Kato filtration' of $\Br(U)$.

It follows (cf. the paragraph following Definition~\ref{defn:Coh-sheaf})
that for  $m \ge 1$, we have
\begin{equation}\label{eqn:Fil-Br-m}
 \Fil_D\Br(U)[m]  = \Ker \left(\Br(U)[m] \xrightarrow{\bigoplus j_i} \
  \stackrel{r}{\underset{i =1}\bigoplus} 
  \frac{H^2_m(K_i)}{\Fil_{n_i} H^{2}_m(K_i)}\right).
\end{equation}
Furthermore, we have the following (cf. \cite[Cor.~3.8, Lem.~3.9]{KM-2}).
\begin{lem}\label{lem:Kato-exhaust}
  Let $D \in \Div^\eff_E(X)$ and let $m = p^tr$ with
  $t \in \N_0$ and $r \in I_p$. We then have the following.
  \begin{enumerate}
    \item
      $\Fil_D\Br(U)[m] = \Br(U)[r] \bigoplus \Fil_D\Br(U)[p^t]$.
   \item
     $\Br(U)[m] = {\varinjlim}_{|D| \subseteq E} \Fil_D\Br(U)[m]$.
   \item
  There is a short exact sequence
  \[
  0 \to \Pic(U) \otimes \Q/\Z \to \Fil_D H^2(U) \xrightarrow{\kappa_U}
  \Fil_D \Br(U) \to 0
  \]
  which is natural in the snc-pair $(X,E)$. In particular, the map
  $\frac{\Fil_D H^2(U)}{\Fil_{D'} H^2(U)}
  \xrightarrow{\kappa_U} \frac{\Fil_D \Br(U)}{\Fil_{D'} \Br(U)}$ is an
  isomorphism for every $0 \le D' \le D$. 
\end{enumerate}
   \end{lem}

The last part of the lemma says that any given 
$\omega \in \Br(U)$ can be lifted to a class $\chi \in H^2(U)$. Moreover,
any such lift $\chi$ has the property that for any $D \in \Div_E^\eff (X)$, one has
$\chi \in \Fil_D H^2(U)$ if and only if $\omega \in \Fil_D \Br(U)$.
These facts will be implicitly used every time we need to prove (or disprove) that
certain Brauer class on $U$ lies in a given subgroup of the form
$\Fil_D \Br(U)$.

We shall use the following construction later in this paper.
Let $f \colon (X',E') \to (X,E)$ be a morphism of snc-pairs of $\F_p$-schemes.
We let $U' = X' \setminus E'$. If $U' = f^{-1}(U)$, we let
$g \colon E' \to E$ denote the restriction of $f$ to $E'$.
We let $X^o = X \setminus E_\sing$ and $X'^o = X' \setminus E'_\sing$. We let
$\{E_1, \ldots , E_r\}$ (resp. $\{E'_1, \ldots , E'_s\}$) be the set of irreducible
components of $E$ (resp. $E'$) and let $E^o_i = E_i \bigcap X^o$ (resp.
$E'^o_i = E'_i \bigcap X'^o$). If $f^{-1}(E_\sing) \subset E'_\sing$ (this includes the
case when $f^{-1}(E_\sing) = \emptyset$), then
$f \colon (X'^o, E'^o) \to (X^o, E^o)$ is a morphism of snc-pairs,
where we let $E^o = E_\reg$ and $E'^o = E'_\reg$.

For $i \in J_r$, we let $f^*(E_i) = {\sum}^s_{j=1} n_{i j} E'_j
\in \Div(X')$. If $U' = f^{-1}(U)$, we define the map
\begin{equation}\label{eqn:Kato-Br-0*}
\wt{g}^* \colon \stackrel{r}{\underset{i =1}\bigoplus} H^1_\et(E_i) \to \
\stackrel{s}{\underset{j =1}\bigoplus} H^1_\et(E'_j); \ \
(a_i) \mapsto ((n_{ij}g^*_{ij}(a_i)),
\end{equation}
which takes $a \in H^1_\et(E_i)$ to
$(n_{i 1} g^*_{i 1}(a), \ldots , n_{i s} g^*_{i s}(a))$, where $
g_{ij} \colon E'_j \to E_i$ is the restriction of $f$ if $E'_j \subset f^{-1}(E_i)$.
If $E'_j \nsubset f^{-1}(E_i)$, we let $g^*_{i j}(a) = 0$. If
$f^{-1}(E_\sing) \subset E'_\sing$, then this map restricts to a similar map
$\wt{g}^* \colon \stackrel{r}{\underset{i =1}\bigoplus} H^1_\et(E^o_i) \to
\stackrel{s}{\underset{j =1}\bigoplus} H^1_\et(E'^o_j)$.

\subsection{The refined Swan conductor}\label{sec:RSC}
Let $(X,E)$ be the snc-pair of \S~\ref{sec:K-fil}. 
Let
$\un{n} = (n_1, \ldots , n_r), \n' = (n'_1, \ldots , n'_r) \in \N^r_0$ be such that
${\n}/p \le \n' \le \n$. We let $F = E_\n - E_{\n'} \in \Div^{\eff}_E(X)$.
One of the main results of \cite{KM-1} is the following
generalization of Kato's refined Swan conductor (cf. \cite[\S~5]{Kato-89}).

\begin{thm}\label{thm:RSW-gen}
For $q \in \N$, we have the following.
  
$(1)$ There exists a monomorphism of abelian groups 
  \begin{equation}\label{eqn:RSW-gen-0}
 \Rsw^{q}_{X|(\n,\n')} \colon \frac{\Fil_{E_\n} H^{q}(U)}{\Fil_{E_{\n'}} H^{q}(U)}
      \to 
H^0_\zar\left(F, \Omega^{q}_X(\log E)(E_\n) \otimes_{\sO_X} \sO_F\right).
  \end{equation}

  $(2)$ Let $f \colon (X',E') \to (X,E)$ be a morphism of snc-pairs with
  $U' = X'\setminus E'$. Then letting $F = E_\n - {E_\n}/p$ and
  $F' = f^*(E_\n) - {f^*(E_\n)}/p$,
  we have a commutative diagram 
\begin{equation}\label{eqn:RSW-gen-1-0}
  \xymatrix@C1pc{
  \frac{\Fil_{E_\n} H^{q}(U)}{\Fil_{{E_\n}/p} H^{q}(U)}
    \ar[r] \ar[d]_-{f^*} &
    H^0_\zar\left(F, \Omega^{q}_X(\log E)(E_\n) \otimes_{\sO_X} \sO_{F}\right)
    \ar[d]^-{f^*} \\
   \frac{\Fil_{f^*(E_\n)} H^{q}(U')}
            {\Fil_{{f^*(E_\n)}/p} H^{q}(U')} \ar[r] &
H^0_\zar\left(F', \Omega^{q}_{X'}(\log E')(f^*(E_\n)) \otimes_{\sO_{X'}} \sO_{F'}\right),}
\end{equation}
where the horizontal arrows are the refined Swan conductor maps of
~\eqref{eqn:RSW-gen-0}. In particular, they are injective.

$(3)$ If $f^*(E)$ is reduced, then we can replace ${E_\n}/p$
(resp. ${f^*(E_\n)}/p$) in
~\eqref{eqn:RSW-gen-1-0} by any $D'$ (resp. $f^*(D')$) such that
$E_\n \ge D' \ge {E_\n}/p \ge 0$.
\end{thm}
\begin{proof}
Follows directly from \cite[Thm.~9.4]{KM-1}.
\end{proof}

A special case of \thmref{thm:RSW-gen} that will be useful to us is the
following.

\begin{cor}\label{cor:RSW-gen-1}
  Assume in \thmref{thm:RSW-gen} that $0 \le n'_i \le n_i -1$ for some
  $1 \le i \le r$. 
Let $f \colon (X',E') \to (X,E)$ be a morphism of snc-pairs
and let $U' = X'\setminus E'$. Let $F = E_{\n} - E_{\n'}$.
Let $D_\n = f^*(E_\n), \ E^*_i = f^*(E_i)_\red, \  
D'_\n \in \{D_\n - E^*_i\} \bigcup \{D_\n - E'_j| E'_j \subset E^*_i\}$ and
$F' = D_\n - D'_\n$.
Then one has a commutative diagram of abelian groups
\begin{equation}\label{eqn:RSW-gen-1-1}
  \xymatrix@C1pc{
  \frac{\Fil_{E_\n} H^{q}(U)}{\Fil_{E_{\n'}} H^{q}(U)}
    \ar[r] \ar[d]_-{f^*} &
    H^0_\zar\left(F, \Omega^{q}_X(\log E)(E_\n) \otimes_{\sO_X} \sO_{F}\right)
    \ar[d]^-{f^*} \\
    \frac{\Fil_{D_\n} H^{q}(U')}
            {\Fil_{D'_\n} H^{q}(U')} \ar[r] &
H^0_\zar\left(F', \Omega^{q}_{X'}(\log E')(D_\n) \otimes_{\sO_{X'}} \sO_{F'}\right),}
\end{equation}
where the horizontal arrows are the refined Swan conductor maps of
\eqref{eqn:RSW-gen-0}. In particular, they are injective.
\end{cor}
\begin{proof}
Follows directly from  \cite[Cor.~4.2]{KM-2}.
  \end{proof}

\subsection{The Artin conductor}\label{sec:MAF}
We let $K$ be an $F$-finite hdvf of characteristic $p$ with the ring of integers
$\sO_K$ which is an excellent ring. Let $\pi$ be a uniformizer of $K$ and
let $\ff$ denote its residue field. Let $q \in \N$ and $\chi \in H^{q}(K)\{p\}$.
Suppose that $\Sw(\chi) = n \ge 1$.
\begin{defn}\label{defn:Type-I-local}
We shall say that $\chi$ is of type I if the image of $\chi$
is not zero under the composite map 
  \[
  \Fil_n H^q(K) \surj \frac{\Fil_n H^q(K)}{\Fil_{n-1} H^q(K)}
  \xrightarrow{\rsw_{K,n}^{q}} \pi^{-n}\Omega^q_{\sO_K}(\log \pi)\otimes_{\sO_K}\ff
  \xrightarrow{\nu}
  \pi^{-n} \Omega^{q-1}_\ff \dlog(\pi).
  \]
Otherwise, we shall say that $\chi$ is of II.
\end{defn}

Let us now assume that $(X, E)$ is the snc-pair of \S~\ref{sec:K-fil}. Let
$q \in \N$ and $\chi \in H^{q}(U)\{p\}$. Let $i \in J_r$ be such that
$\Sw_{E_i}(\chi) = n_i \ge 1$.
\begin{defn}\label{defn:Type-I-global}
  We shall say that $\chi$ is of type I (resp. type II) at $E_i$ if the
  restriction of $\chi$ to $\Spec(K_{i})$ is of  type I (resp. type II).
\end{defn}

Let $D = {\sum}_j n_j E_j \ge 0$
  and let $\chi \in \Fil_D H^{q}(U)\{p\}$. Suppose $i \in J_r$ is such that
$\Sw_{E_i}(\chi) = n_i \ge 1$.
  Let $F_i =  {\sum}_{j \neq i} (E_i \bigcap E_j) \in
  \Div^{\eff}(E_i)$ and $D_i = D \times_X E_i$.
The following result will be useful to describe the type of a
  cohomology class.
  \begin{lem}\label{lem:Type-I-global-0}
    We have the following.
    \begin{enumerate}
      \item
        There exists a natural exact sequence
        \[
        0 \to \Omega^{q}_{E_i}(\log F_i)({D}_i) \xrightarrow{\nu'_i}
  \Omega^{q}_X(\log E)(D)\otimes_{\sO_X} \sO_{E_i} \xrightarrow{\nu_i}
  \Omega^{q-1}_{E_i}(\log F_i)({D}_i) \to 0,
  \]
  where $\nu_i$ is induced by the Poincar{\'e} residue map
  $\Omega^{q}_X(\log E)\xrightarrow{\res} \Omega^{q-1}_{E_i}(\log F_i)$.
  \item
 $\chi$ is of type I (resp. type II) at $E_i$ if and only if
  $\nu^0_i \circ \Rsw_{X|(D, D - E_i)}^{q}(\chi) \neq 0$ (resp. $= 0$), where
  $\nu^0_i \colon H^0_\zar(X, \Omega^{q}_X(\log E)(D)\otimes_{\sO_X} \sO_{E_i}) \to
    H^0_\zar(E_i, \Omega^{q-1}_{E_i}(\log F_i)({D}_i))$
    is the map induced on the spaces
    of global sections by $\nu_i$.
    \end{enumerate}
  \end{lem}
  \begin{proof}
    See \cite[Lem.~9.8]{KM-1} and \cite[Cor.~4.7]{KM-2}.
    \end{proof}

\begin{defn}\label{defn:Matsuda-0}
  Let $D = \sum_i n_i E_i \ge 0$ and $m \in \N$. We denote by
  $\Fil'_D H^q_{p^m}(U)$, the subgroup of $\Fil_{D+E} H^q_{p^m}(U)$
  consisting of elements which die under the composite diagonal map
  \[
  \xymatrix@C1pc{
    \Fil_{D+E} H^q_{p^m}(U) \ar[r] \ar[drr] &
    \frac{\Fil_{D+E} H^q(U)}{\Fil_{D+E-E_i} H^q(U)} \ar[r] &
    H^0_\zar(E_i, \Omega^{q}_X(\log E)(D+ E)\otimes_{\sO_X} \sO_{E_i})
    \ar[d]^-{\nu_i} \\
    & & H^0_\zar(E_i, \Omega^{q-1}_{E_i}(\log F_i)({(D+E)}_i))}
\]
for every $i \in J_r$, where the right horizontal arrow on the top is the
refined Swan conductor map ${\Rsw^{q}_{X|(D+E,D+E-E_i)}}$.
We let $\Fil'_D H^q(U) = {\varinjlim}_{m}\Fil'_D H^q_{p^m}(U) \bigoplus
H^q(U)\{p'\}$.
\end{defn}

For an hdvf $K$ with residue field $\ff$ and $n \in \N_0$, it is clear that
\begin{equation}
  \Fil_n'H^q(K)=\{\chi \in \Fil_{n+1} H^q(K)|
  \rsw^{q}_{K,n+1}(\chi)=(\alpha, 0)\in \Omega^q_{\ff} \oplus \Omega^{q-1}_{\ff}\}.
\end{equation}

We refer the reader to \cite[\S~4.2]{KM-2} for various properties, including the functoriality of $\Fil'_D H^q(U)$.

\begin{defn}\label{def:artincon}
   For each $i \in J_r$, we define the Artin conductor of $\chi$ at $E_i$ by
\[
\Ar_{E_i}(\chi):=\inf\{n\mid
\chi|_{K_i}\in\Fil'_n H^q(K_i)\}.
\]
\end{defn}
It is clear from this definition that $\Ar_{E_i}(\chi) = \Sw_{E_i}(\chi)$ if
$\chi$ is of type I and $\Ar_{E_i}(\chi) = \Sw_{E_i}(\chi)-1$
if $\chi$ is of type II (cf. \cite[Defn.~3.2.10]{Matsuda}).

\section{Specialization of Swan conductor}\label{sec:Esp}
In this section, we prove \lemref{lem:Type-2-9}, which is an essential step for
establishing the results of \S~\ref{sec:BMP}. We then apply this lemma to prove a
general specialization theorem (cf. \thmref{thm:SC-change-main}) for the Swan
conductor under restriction to certain subschemes. The results of this section
apply to semistable schemes over an hdvr with an arbitrary $F$-finite residue
field, although we only need them in the case where the residue field is finite.

\subsection{The setting and basic results}\label{sec:Set-up}
Our setting and notation for \S~\ref{sec:Esp} are as follows.
We let $R$ be an $F$-finite hdvr containing $\F_p$. Let $k$ and $\F$ denote the
quotient field and residue field of $R$, respectively, and let $\fm=(\pi)$ be the
maximal ideal of $R$. We write $p_\F$ for the $p$-rank of $\F$, recalling that the
$p$-rank of a field $L$ of characteristic $p$ is the integer $n$ such that
$[L:L^p]=p^n$. We set
$S = \Spec(R), \ \eta = \Spec(k)$ and $s = \Spec(\F)$.

If $\iota \colon Z \inj X$ is a closed immersion of schemes and $\sF$
is a sheaf on $Z_\et$ (or $Z_\zar$), we shall abuse notation and
usually write $\iota_*(\sF)$ simply as $\sF$ when it is clear that the sheaves are
being considered on $X$ (and not on $Z$).
For any line bundle $\sL$ on $X$, we let $|\sL|$ denote
  the complete linear system of effective divisors on $X$ associated to $\sL$. 
 We begin by collecting some basic results.

\begin{lem}\label{lem:Coh-vanishing}
  Let $K$ be an $F$-finite field  and let $E$ be a projective
  $K$-scheme which is connected and regular of dimension $d_E \ge 2$. Let $F, H, F'
  \in \Div(E)$ such that $F$ is an snc divisor and $H$ is ample. Let $q \in \N_0$.
  Then there is $N \gg 0$ such that for every $m \ge N$ and
  $Z \in |\sO_E(mH)|(K)$, one has 
  $H^i_\zar(Z, \Omega^q_Z(\log F_Z)((F' - nZ)|_Z) = 0$ for all $i \le d_E -q-2$
  and $n \ge 1$ provided $Z$ is regular and $F_Z := Z \times_E F$ is an snc divisor
  on $Z$.
\end{lem}
\begin{proof}
By \cite[Lem.~5.1]{GK-Jussieu}, we choose $N \gg 0$ such that
  \begin{equation}\label{eqn:Coh-vanishing-0}
    H^i_\zar(E,
    \Omega^q_E(\log F)(F'- mH)) = 0 \ \ \mbox{for  all} \ q \ge 0, i \le d_E -1 \ \
    \mbox{and} \ m \ge N.
    \end{equation}
  We now fix $m \ge N$ and let $Z \in |\sO_E(mH)|(K)$ such that $Z$ is regular
  (note that $Z$ is connected because $E$ is and $d_E \ge 2$) and
  $F_Z$ is an snc divisor on $Z$. We shall prove by induction on
  $q \ge 0$ that
  $H^i_\zar(Z, \Omega^q_Z(\log F_Z)((F' - nZ)|_Z)) = 0$ for all $n \ge 1$
  and $i \le d_E-q-2$.

The long cohomology sequence associated to the exact sequence
  \[
  0 \to \sO_E(F'-(n+1)mH) \to \sO_E(F'- nmH) \to \sO_Z(F' - nZ) \to 0
  \]
  implies our claim for $q = 0$. For $q \ge 1$, we let $\iota \colon Z \inj E$ be
  the inclusion and use the long cohomology
  sequence associated to the exact sequence
  \[
  0 \to \Omega^q_E(\log F)(F' -(n+1)mH) \to  \Omega^q_E(\log F)(F' - nmH) \to
  \iota^* \Omega^q_E(\log F)(F' - nmH) \to 0
  \]
  and ~\eqref{eqn:Coh-vanishing-0} to get
  $H^i_\zar(Z,  \iota^* \Omega^q_E(\log F)(F' - nmH)) = 0$ for all $i \le d_E-2$
  and $n \ge 1$.
 We combine this with the long cohomology sequence associated to the exact sequence (cf. \lemref{lem:Kahler-seq}(3))
  \[
  0 \to \Omega^{q-1}_Z(\log F_Z)(F' - (n+1)mH) \to \iota^* \Omega^q_E(\log F)(F' - nmH)
  \to \Omega^q_Z(\log F_Z)(F' - nmH) \to 0
  \]
and induction on $q$ to conclude the proof of the lemma. 
\end{proof}

\begin{cor}\label{cor:Coh-vanishing-1}
  Let $K$ be an $F$-finite field. Let
  $\{(E_1, F_1, D_1), \ldots , (E_r, F_r, D_r)\}$ be a collection of triples, where
  $E_j$ is a connected and regular closed subscheme of $\P^N_K$ of dimension at
  least two, $F_j \subset E_j$ is an snc divisor and $D_j \in \Div(E_j)$.
  Then there is $m_0 \gg 0$ such that for every
  $m \ge m_0$ and $H \in |\sO_{\P^N_K}(m))|(K)$, one has 
  \[
  H^i_\zar(E^H_j, \Omega^q_{E^H_j}(\log F^H_j)((D_j - nE^H_j)|_{E^H_j}) = 0
  \]
  for all $q \in \N_0$,  $n \in \N$, $j \in J_r$ and $i \le \dim(E_j) -q-2$ provided
  $E^H_j :=  E_j \bigcap H$ is regular and ${F^H_j} := F_j \bigcap E^H_j$ is an snc
  divisor on $E^H_j$.
\end{cor}
\begin{proof}
Let $W$ be set of ordered pairs $(j,q)$ such that $j \in J_r$ and
  $q \in J^0_{N+ p_K}$, where $p_K$ is the $p$-rank of $K$.
Then, for a given pair $a = (j,q) \in W$, \lemref{lem:Coh-vanishing} says that
  there exists an integer $m(a) \gg 0$ such that for every
  $m \ge m(a)$ and $H \in |\sO_{\P^N_K}(m)|(K)$, one has 
  $H^i_\zar(E^H_j, \Omega^q_{E^H_j}(\log F^H_j)(\iota^*_j(D_j - nE^H_j)) = 0$ for all
  $n \ge 1$ and $i \le \dim(E_j) -q-2$ provided $E^H_j$ is
  regular and ${F^H_i}$ is an snc divisor on $E^H_j$.
 Letting $m =
  {\rm max}\{m(a)| a \in W\}$ and noting that $\Omega^q_{E^H_j}(\log F^H_j) = 0$
  for $q > N+ p_K$, we arrive at the desired conclusion.
\end{proof}

\begin{lem}\label{lem:Kahler-seq}
  Let $(X,E)$ be an snc-pair of $\F_p$-schemes and let $u \colon X' \inj X$ be the
  inclusion of a regular divisor such that $E' := X' \bigcap E$ is an snc divisor
  on $X'$ with components $E'_1, \ldots , E'_r$, where $E'_i = X' \bigcap E_i$.
  Then we have the following exact sequences for $q \ge 0$.
  \begin{enumerate}
    \item
  $0 \to \Omega^q_X(\log E) \to \Omega^q_X(\log (E + X')) \xrightarrow{\res}
    \Omega^{q-1}_{X'}(\log E') \to 0$;
    \item
 $0 \to \Omega^q_X(\log (E + X'))(-X') \to \Omega^q_X(\log E) \xrightarrow{\theta}
      \Omega^q_{X'}(\log E') \to 0$,
      \item
    $0 \to \Omega^{q-1}_{X'}(\log E')(-X') \xrightarrow{\ov{d}}
    u^* \Omega^q_X(\log E)
    \to \Omega^q_{X'}(\log E') \to 0$;
  \end{enumerate}
  where $\theta$ is the canonical pull-back map induced by $u$.
\end{lem}
\begin{proof}
See \cite[Lem.~9.8]{KM-1} (and (2.9) in its proof).
\end{proof}

We let $\sX$ be a projective $S$-scheme of dimension $d_\sX \ge 1$.
Let $f \colon \sX \to S$ denote the structure map.
Given an irreducible subscheme $Z \subset \sX$, we  shall let $Z_\eta$ (resp. $Z_s$)
denote the generic (resp. special) fiber of $Z$.

\begin{defn}\label{defn:QSS}
  We shall say that $\sX$ is a semistable $R$-scheme if every connected
  component $\sX'$ of $\sX$ is regular and flat over $S$, the reduced
  special fiber $(\sX'_s)_\red$ is an snc divisor on $\sX'$, and the
  generic fiber $\sX_\eta$ is smooth over $\Spec(k)$. 
  \end{defn}

By a morphism of semistable schemes
  $\phi \colon (T', S') \to (T, S)$, we shall mean a commutative diagram
  \begin{equation}\label{eqn:SS-map}
    \xymatrix@C1.2pc{
      T' \ar[r]^-{\phi} \ar[d]_-{f'} & T \ar[d]^-{f} \\
      S' \ar[r] & S,}
  \end{equation}
  where the bottom horizontal arrow is the morphism between the spectra induced by
  a dominant local ring homomorphism of henselian discrete valuation rings and the
  vertical arrows are
  the structure maps of semistable schemes over them. Note that
  $\phi$ preserves the generic and special fibers, and moreover,
  $\phi \colon (T', Y') \to (T, Y)$ is a morphism of snc-pairs.

  \vskip .2cm
  
For the rest of \S~\ref{sec:Esp}, we fix
a semistable $R$-scheme $\sX$ which is connected of dimension
$d_\sX \ge 2$ and let $f \colon \sX \to S$ be the structure map.
We let $Y=(\sX_s)_\red$ and let $Y_1, \ldots , Y_r$ denote the
irreducible components of $Y$. We let $Y^o$ denote the regular locus of
$Y$ and let $Y^o_i = Y^o \bigcap Y_i$. We let $j \colon \sX_\eta \inj \sX$ and
$j' \colon \sX_s \inj \sX$ be the inclusions. We shall write $X = \sX_\eta$. 
We shall say that $\sX$ is a relative curve over $S$ if $d_\sX = 2$.
By a {\sl subscheme} of $\sX$, we shall mean a closed subscheme of $\sX$.

\begin{defn}\label{defn:good-sub}
$(1)$ Let $\sX' \subset \sX$ be a subscheme. We shall say that $\sX'$ is
  an `admissible' subscheme of $\sX$ if it satisfies the following conditions.
\begin{listabc}
\item
  $\sX'$ is connected, regular and flat over $S$.
\item
  $\sX' \times_\sX Y$ is an snc divisor in $\sX'$.
  \item
    $\sX' \times_{\sX} Y_i$ is regular and connected for every $i \in J_r$.
  \item
    $\sX'_\eta$ is smooth over $k$.
  \item
    $\sX'_\eta$ is geometrically integral over $k$ if $\sX_\eta$ is
    geometrically integral over $k$.
 \end{listabc}

$(2)$ If there is an embedding $\sX \inj \P^N_R$, we shall say that a hypersurface
$H \in |\sO_{\P^N_R}(n)|(R)$ is admissible relative to $\sX$ if
$\sX' := \sX \bigcap H$ is an admissible subscheme of $\sX$. In this case, we
shall say that $\sX'$ is an admissible hypersurface section of $\sX$
(of degree $n$).

$(3)$ If $\sX' \subset \sX$ is an admissible subscheme, we shall let
  $X' = \sX'_\eta$,
  $\sX'_s = \sX' \bigcap \sX_s, \ Y' = \sX' \bigcap Y, \ Y'_i =  \sX' \bigcap Y_i$
  and $Y'^o = Y'_\reg$.
\end{defn}

\begin{remk}\label{remk:Quasi-SS}
  We note that a semistable $R$-scheme $\sX$ is quasi-semistable in the sense of \cite[Defn.~6.3]{KM-2} and an admissible subscheme of $\sX$ is quasi-admissible in the sense of \cite[Defn.~6.4]{KM-2}. In particular, all results of op. cit.
  concerning  quasi-semistable schemes are applicable for semistable $R$-schemes and their admissible subschemes, and we shall freely use them.
\end{remk}

\subsection{The key lemma}\label{sec:Key-lem}
We continue with the setup and notation introduced in \S~\ref{sec:Set-up}.
In this subsection, we prove \lemref{lem:Type-2-9}, a key result we shall use
in the next section to study the specialization of Swan conductor.

Let $\Sigma = \{x_1, \ldots , x_r\}$ be a set of closed points on $Y$ such that
$x_i \in Y^o_i$ for each $i \in J_r$. We let $B_\Sigma = \sO_{\sX, \Sigma}$. We let
$Y_i$ be locally defined at the points of $\Sigma$ by $\pi_i \in B_\Sigma$, and let
$\pi_0 = \stackrel{r}{\underset{i =1}\prod} \pi_i$. Recall that $B_\Sigma$ is
a ufd (cf. \cite[Exc.~20.5]{Matsumura}).

\begin{lem}\label{lem:Type-2-10}
    For every $n \in \N$, there exists $m \ge n$ and
    $L \in |\sO_{\P^N_R}(m)|(R)$ such
    that a local defining equation of $L \bigcap \sX$ in $\Spec(B_\Sigma)$ is
    $u\pi_0 = 0$ for
    some $u \in B^\times_\Sigma$.
  \end{lem}
\begin{proof}
  We first apply \cite[Thm.~3.4, Lem.~4.1, 4.2, 6.2]{GK-JLMS} to find for all
  $n \gg 0$, an element $H \in |\sO_{\P^N_R}(n)|(R)$ such that $H \bigcap \Sigma =
  \emptyset$. We pick any $m \gg 0$ and $f \in H^0_\zar(\P^N_R, \sO_{\P^N_R}(m))$
  such  that $H = Z(f)$ has the property that $H \bigcap \Sigma = \emptyset$ and let
    $\Spec(\wt{B}) = \P^N_R \setminus H$.
    We let $\wt{B}_\Sigma = \sO_{\P^N_R, \Sigma}$ and let $\wt{\pi}_0$ be a pre-image of
    $\pi_0$ under the canonical surjection $\wt{B}_\Sigma \surj B_\Sigma$.
    We can then write $\wt{\pi}_0 = as^{-1}$, where $a, s \in \wt{B}$ and
    $s \in (\wt{B}_\Sigma)^\times$.

Using \cite[Lem.~II.5.14]{Hartshorne-AG} (with $\sF = \sO_{\P^N_R}$), we get that for
    all $n \gg 0$, there exists $g \in H^0_\zar(\P^N_R, \sO_{\P^N_R}(nm))$ whose
    restriction to $\Spec(\wt{B})$ is $af^n$. In particular, $a = gf^{-n}$
    and hence $\wt{\pi}_0 = gf^{-n}s^{-1}$. Letting $L = Z(g)$, it follows that a
    local defining equation of $L$ in $\Spec(\wt{B}_\Sigma)$ is $s\wt{\pi}_0 = 0$.
    The lemma now follows if we let $u$ be the image of $s$ under the canonical
    surjection $\wt{B}_\Sigma \surj B_\Sigma$.
\end{proof}

\begin{cor}\label{cor:Type-2-10-0}
  If $L$ is as obtained in \lemref{lem:Type-2-10} and $i \in J_r$, then
  $L \bigcap \sX$ is locally defined at $x_i$ by $u_i\pi_i$ for some
    $u_i \in \sO^\times_{\sX,x_i}$. Furthermore, there is a scheme-theoretic inclusion
    $Y \subset L \bigcap \sX$.
  \end{cor}
  \begin{proof}
    The first claim is clear. To prove the second claim, one first checks easily
    that each $Y_i$ is a closed subscheme of $L \bigcap \sX$ since $Y_i$ is
    integral.  From this it follows that if $y \in Y_{(0)}$ is any point at which 
    $L \bigcap \sX$ is locally defined by $f$ and $Y$ is defined at $y$ by
    $t_{i_1} \cdots t_{i_q}$ (where $q \le r$), then $t_{i_j} \mid f$ for each $i_j$.
    But this implies that $t_{i_1} \cdots t_{i_q} \mid f$ as $\sO_{\sX,y}$ is a
    ufd. This proves the second claim.
\end{proof}

Before we prove the key lemma, we recall from \cite[Thm.~10.5.1]{CTS} and
  \cite[Prop.~2.1]{Conrad-adic} that for every separated and finite type
  $k$-scheme $V$, the set $V(k)$ is endowed with the adic topology which is induced
  by the adic topology of $k$, given by its absolute value. This assignment
  defines a
  functor from the category of finite type and separated $k$-schemes with regular
  morphisms to the category of Hausdorff topological spaces with continuous maps.
  This functor takes open (resp. closed) immersions to open (resp. closed)
  inclusions of topological spaces. If $k$ is locally compact, then $V(k)$ is
  locally compact, and is compact if $V$ is projective over $k$.

If we let $|a| = 2^{-v(a)}$ (where $v$ is the normalized
    valuation of $k$) denote the absolute value on $k$, then
    the adic topology of $\A^q_k(k) = k^q$ is induced by latter's normed linear
    space structure with respect to the sup-norm  given by
    $\left\|{\un{a}}\right\| = {\underset{1 \le i \le q}{\rm max}} \{|a_i|\}$.
     We let 
     \[
     D^{q}_k(1) = \{\un{a} \in k^q|
    \left\|{\un{a}}\right\| \le 1\} \text{ and } U^{q}_k(1) =  \{\un{a} \in k^q|
    \left\|{\un{a}}\right\| < 1\}
    \]
    denote the closed and open unit disks,
    respectively, in $k^q$ in the adic topology. Let
    \[
    S^{q}_k(1) = \{\un{a} \in k^q| \left\|{\un{a}}\right\| = 1\}
    \]
    denote the
    unit sphere. We note that $D^q_k(1), U^q_k(1)$ (hence $S^q_k(1)$) are
    both open and closed in $k^q$ with respect to the adic topology,
    and they are all contained in $R^q$.

\begin{lem}\label{lem:Type-2-9}
  Let $x \in Y^o$ be any closed point and let $Y$ be locally defined at $x$
  by $\pi_0 \in \sO_{\sX,x}$. Let $n \in \N$. Then
      there exists $m \ge n$ and admissible
    hypersurfaces $H_1, H_2 \in |\sO_{\P^N_R}(m)|(R)$ containing $x$
    such that letting  $\sX_i = \sX \bigcap H_i$,
    one has that if $\sX_1$ is locally defined by $t \in \sO_{\sX,x}$ at $x$,
    then $\sX_2$ is locally defined by $t+ u\pi_0$ at $x$ for some
    $u \in \sO^\times_{\sX,x}$.
\end{lem}
\begin{proof}
  We may assume that $x \in Y^o_1$ and let $\Sigma = \{x=x_1,x_2,\ldots, x_r\}$.
  We choose a finite set of closed points $\Sigma' \subset Y$
 such that $\Sigma' \bigcap Y_i  \neq \emptyset$ for every $i$
 and $\Sigma \bigcap \Sigma' = \emptyset$ (this is always possible).

It is shown in the first paragraph of the proof of
  \thmref{thm:Bertini-dvr} that
    there exists $d \gg 0$ such that for every $m \ge d$, we can find a
    Zariski dense open subscheme $U_{m,k}$ of $|\sO_{\P^N_k}(m)|$ such
    that for every $\un{a} := (a_0, \cdots , a_{m'-1}) \in U_{m,k}(k)$
    (where $m'$ is the rank of the free $R$-module $H^0_\zar(\P^N_R, \sO_{\P^N_R}(m))$),
    one has that $H_{\un{a}} \bigcap X$ is a smooth and connected $k$-scheme and
    the restriction map
    $H^0_\zar(X, \sO_X) \to H^0_\zar(H_{\un{a}} \bigcap X, \sO_{H_{\un{a}} \bigcap X})$
    is an isomorphism, where $H_{\un{a}}$ is the hypersurface corresponding to the
    point $\un{a}$. By \thmref{thm:Bertini-dvr} (where we take $T = \Sigma', \
    Z_1 = \Spec(k(x))$ and $Z_2 = \emptyset$), we can take $d$ large enough so
    that for all $m \ge d$, there exists an admissible hypersurface
    $T \in |\sO_{\P^N_R}(m)|(R)$ which contains $x$. We now fix 
    $n \in \N$ and choose $m \ge {\rm max}\{n,d\}$ for which the conclusion of
    \lemref{lem:Type-2-10} is also satisfied.

We let 
\[
\phi \colon \A^{m'}_k \setminus \{0\} \to \P^{m'-1}_k
\]
    denote the canonical quotient map by the $\G_m$-action (through scalar
    multiplication). Then $U'_{m,k}:= \phi^{-1}(U_{m,k})$  is Zariski dense in
    $\A^{m'}_k \setminus \{0\}$. It follows from \cite[Thm.~10.5.1]{CTS}
    (this requires semistability of $\sX$)
    that $U'_{m,k}(k)$ is dense open in $k^{m'} \setminus \{0\}$
    (hence in $k^{m'}$) in the adic topology. 

We let $L$ be as in \lemref{lem:Type-2-10} and choose
    an admissible hypersurface $T  \in |\sO_{\P^N_R}(m)|(R)$ containing $x$. Write
    $L = Z(F)$ and  $T = Z(G)$ with
    $F = {\sum}^{m'-1}_{i=0} c_i F_i$
and $G = {\sum}^{m'-1}_{i=0} d_i F_i$, where
$c_i, d_i \in R$ and not all $d_i$ die in $\F$. Here, $\{F_i\}_{i=0}^{m'-1}$ is a 
basis of the free $R$ module $H^0_\zar(\P^N_R, \sO_{\P^N_R}(m))$. For
$\un{a} = (a_0, \ldots , a_{m'-1}) \in R^{m'}$, we let
${\un{a}}_\F$ be the canonical image of $\un{a}$ in $\F^{m'}$.
We shall prove the lemma by first assuming that
$\un{c} = (c_0, \ldots , c_{m'-1}) \in S^{m'}_k(1)$. Equivalently, $c_i \in R^\times$ for
some $i$.

We let $\psi_{\un{c}} \colon D^{m'}_k(1) \to D^{m'}_k(1)$ denote the map
$\psi_{\un{c}}(\un{a}) = \un{a} + \un{c} = (a_0 + c_0, \ldots , a_{m'-1} + c_{m'-1})$.
Using the fact that $| \cdot |$ is an ultrametric on $k$, one easily checks that
$\psi_{\un{c}}$ is well-defined and is a homeomorphism whose inverse is
$\psi_{-\un{c}}$. If we let $V_{m,k} = U'_{m,k} \bigcap D^{m'}_k(1)$, then
$V_{m,k}$ is an adic dense open subset of $D^{m'}_k(1)$. In particular,
$\psi_{\un{c}}(V_{m,k})$ is also dense open in $D^{m'}_k(1)$.
As $S^{m'}_k(1) \subset D^{m'}_k(1)$ open, it follows that
$V_{m,k} \bigcap \psi_{\un{c}}(V_{m,k}) \bigcap S^{m'}_k(1)$ is dense open in
$S^{m'}_k(1)$.

We let ${\rm sp} \colon D^{m'}_k(1) =  R^{m'} = \A^{m'}_R(R) \to \A^{m'}_\F(\F) =
\F^{m'}$ denote the restriction map
which takes an $R$-point of $\A^{m'}_k$ to $\A^{m'}_\F$ by reducing the
coordinates modulo $(\pi)$. As it is easy to see that this map is
continuous with respect to the discrete topology of $\F^{m'}$
(cf. \cite[Rem.~2.4]{Ochiai-Shimomoto}), ${\rm sp}^{-1}({\un{d}}_\F)$ is open
in $R^{m'}$ whence in $k^{m'}$, where
$\un{d} = (d_0, \ldots , d_{m'-1}) \in R^{m'}$ is the point
corresponding to the coefficients of $G$. It follows that
\[
Q={\rm sp}^{-1}({\un{d}}_\F) \bigcap \psi_{\un{c}}(V_{m,k}) \bigcap \left(V_{m,k} \bigcap
S^{m'}_k(1)\right) \subset R^{m'}
\]
is open dense in ${\rm sp}^{-1}({\un{d}}_\F) \bigcap S^{m'}_k(1)$. Since
$\un{d} \in {\rm sp}^{-1}({\un{d}}_\F) \bigcap S^{m'}_k(1)$ by our assumption, we
conclude that $Q$ is non-empty. We choose a point $\un{a} \in Q$. We then have the
following.

\begin{enumerate}
  \item $H_{\un{a}} \in |\sO_{\P^N_R}(m)|(R)$.
  \item
    $H_{\un{a}} \bigcap X$ is a smooth $k$-scheme which is connected and the
    map $H^0_\zar(X, \sO_X) \to
    H^0_\zar(H_{\un{a}} \bigcap X, \sO_{H_{\un{a}} \bigcap X})$ is an isomorphism
    (since $\un{a} \in V_{m,k}$).
  \item
    The closure of $H_{\un{a}} \bigcap X$ in $\sX$ is $H_{\un{a}} \bigcap \sX$ (since
    $\un{a} \in S^{m'}_k(1)$).
  \item
    $H_{\un{a}} \bigcap \sX_s = T \bigcap \sX_s$
    (since ${\rm sp}(\un{a}) = \un{d}_\F$).
\end{enumerate}

The property (4) implies that $x \in H_{\un{a}}$ and the
closed subscheme $H_{\un{a}} \bigcap Y_i$
(resp. $H_{\un{a}} \bigcap Y$) of $\sX$ coincides with $T \bigcap Y_i$
(resp. $T \bigcap Y$) for each $i \in J_r$. In particular, the admissibility of $T$
implies that
$H_{\un{a}} \bigcap Y$ is an snc scheme (cf. \S~\ref{sec:NCS}) and
each $H_{\un{a}} \bigcap Y_i$ is a regular closed subscheme of $\sX$ of codimension
two. Given this, an argument identical to that of the proof of item (1) of
\thmref{thm:Bertini-dvr} implies that $H_{\un{a}} \bigcap \sX$ must be regular.
Furthermore, \lemref{lem:SNC-0}(1) implies that $H_{\un{a}} \bigcap Y =
(H_{\un{a}} \bigcap \sX_s)_\red$ is an snc divisor on $H_{\un{a}} \bigcap \sX$.
The property (2) above implies that $H_{\un{a}} \bigcap X$ is geometrically integral
over $k$ if $X$ is so. It follows that $H_{\un{a}}$ is admissible and
$x \in H_{\un{a}}$.

Since $\un{a} \in \psi_{\un{c}}(V_{m,k})$, we can write $\un{a} = \un{a}' + \un{c}$
  for some $\un{a}' \in V_{m,k} \subset D^{m'}_k(1)$. We let $G' = \sum_i a'_i F_i$ so
  that $H_{\un{a}'} = Z(G')$. Then $H_{\un{a}'} \bigcap X$ is a smooth $k$-scheme. 
  We claim that $\un{a}' \in S^{m'}_k(1)$. To prove this, suppose $\un{a}' \notin
  S^{m'}_k(1)$.
The latter condition implies that $\pi \mid a'_i$ for all $i$.
  In particular, $\un{a}' + \un{c} \in S^{m'}_k(1)$ (because $\un{c} \in S^{m'}_k(1)$)
  and ${\rm sp}(\un{a}' + \un{c}) = {\rm sp}(\un{c}) = \un{c}_\F$.
On the other hand, $\un{a} = \un{a}' + \un{c}$ implies that
  ${\rm sp}(\un{a}' + \un{c}) = {\rm sp}(\un{a}) = \un{d}_\F$. But this a
contradiction since we can not have ${\rm sp}(\un{c}) = {\rm sp}(\un{d})$
because $L \bigcap \sX$ contains $Y$ while $T \bigcap Y$ has codimension one
in $T \bigcap \sX$ at $x$.
   This proves the claim, from which we conclude that the
  closure of $H_{\un{a}'} \bigcap X$ in $\sX$ is $H_{\un{a}'} \bigcap \sX$.

We next claim that $H_{\un{a}'} \bigcap Y = H_{\un{a}} \bigcap Y$. To prove this, we
  choose a closed point $y \in Y$ and let $\alpha = \pi_{i_1} \cdots \pi_{i_s} \in
  \sO_{\sX,y}$ define $Y$ at $y$, where $1 \le i_1 < \cdots  < i_s \le r$.
 We let $\beta, \beta' \in \sO_{\sX,y}$ be elements which define
  $H_{\un{a}} \bigcap \sX$ and $H_{\un{a}'} \bigcap \sX$,
  respectively, at $y$. We can then write $\beta = \beta' + \gamma$, where $\gamma
  \in \sO_{\sX,y}$ defines $L$ at $y$. Letting $W = H_{\un{a}} \bigcap Y$ and
  $W' = H_{\un{a}'} \bigcap Y$, we then get
  \begin{equation}\label{eqn:Type-2-9-0}
    \sO_{W,y} = \frac{\sO_{\sX,y}}{(\alpha, \beta'+ \gamma)}; \ \
    \sO_{W',y} = \frac{\sO_{\sX,y}}{(\alpha, \beta')}.
    \end{equation}
On the other hand, \corref{cor:Type-2-10-0} implies that $Y \subset L \bigcap \sX$,
  and this in turn implies that $\alpha \mid
  \gamma$. In particular, $(\alpha, \beta'+ \gamma) = (\alpha, \beta')$. 
  This implies the claim, as one easily checks.
  
From the above claims and property (4) of $H_{\un{a}}$, we get the following. \\
   \hspace*{.5cm} (1') \ $H_{\un{a'}}  \in |\sO_{\P^N_R}(m)|(R)$. \\
   \hspace*{.5cm} (2') \ $H_{\un{a'}} \bigcap X$ is a smooth $k$-scheme which is
   connected and the map $H^0_\zar(X, \sO_X) \to
    H^0_\zar(H_{\un{a'}} \bigcap X, \sO_{H_{\un{a'}} \bigcap X})$ is an isomorphism
    (since $\un{a'} \in V_{m,k}$). \\
  \hspace*{.5cm} (3') \ The closure of $H_{\un{a'}} \bigcap X$ in $\sX$ is
  $H_{\un{a'}} \bigcap \sX$. \\
  \hspace*{.5cm} (4') \ $H_{\un{a'}} \bigcap Y = T \bigcap Y$.
  In particular, $(H_{\un{a'}} \bigcap \sX)_\red =  H_{\un{a'}} \bigcap Y$. \\
These properties imply (as we showed for $H_{\un{a}}$)
  that $H_{\un{a}'}$ is admissible and $x \in H_{\un{a'}}$. 
 Moreover, it follows from the choice of $L$ (cf. \lemref{lem:Type-2-10}) that if
  $t \in \sO_{\sX,x}$ defines
  $H_{\un{a}'} \bigcap \sX$ at $x$, then $t + u\pi_1$ defines $H_{\un{a}} \bigcap \sX$
  at $x$ for some $u \in \sO^\times_{\sX,x}$. Letting $H_1 = H_{\un{a}'}$ and
  $H_2 = H_{\un{a}}$, we see that the assertion of the lemma is satisfied.

It remains to prove the lemma when $\un{c} \notin S^{m'}_k(1)$. Equivalently,
$\pi \mid c_i$ for all $i$. In this case, we let
$\psi_{\un{c}} \colon S^{m'}_k(1) \to S^{m'}_k(1)$ be the map which takes $\un{a}$ to
$\un{a} + \un{c}$. One checks as before that this is well-defined
and a topological homeomorphism. Letting $V'_{m,k} = U'_{m,k} \bigcap S^{m'}_k(1)$ and
repeating the argument of the previous case, we get again that
$Q' := {\rm sp}^{-1}(\un{d}_\F) \bigcap V'_{m,k} \bigcap \psi_{\un{c}}(V'_{m,k})$ is open
dense in ${\rm sp}^{-1}(\un{d}_\F) \bigcap S^{m'}_k(1)$. In particular, it is
non-empty. We now let  $\un{a} \in Q'$ be any point and write
$\un{a} = \un{a}' + \un{c}$ with $\un{a}' \in V'_{m,k}$.  Noting that
$a' \in S^{m'}_k(1)$, an argument identical to that in the previous case shows that
$H_1 = H_{\un{a}'}$ and $H_2 = H_{\un{a}}$ satisfy the assertion of the lemma.
This completes the proof.
\end{proof}

\subsection{The specialization theorem}\label{sec:SP-3}
In this subsection, we apply \lemref{lem:Type-2-9} to establish a specialization theorem for the Swan conductor (see \thmref{thm:SC-change-main}).
This result holds when the residue field $\F$ is an arbitrary $F$-finite field.
Although we do not directly use \thmref{thm:SC-change-main} elsewhere in this
paper, the
result is of independent interest and we expect it to be useful in the study of the
ramification of $p$-adic cohomology classes on semistable schemes. In particular,
it extends \cite[Thm.~6.20]{KM-2} to the projective $R$-schemes.
In \S~\ref{sec:BMP}, we shall use \lemref{lem:Type-2-9} to prove
stronger results (where we can make hypersurface sections independent of
a cohomology class $\chi$)
than \thmref{thm:SC-change-main} when $\F$ is assumed to be finite and $q =1$.

We continue to work with the setup and notation of \S~\ref{sec:Set-up}. 
Let $\sX$ be the semistable $R$-scheme fixed in \S~\ref{sec:Set-up}.
We choose a closed embedding $\sX \inj \P^N_R$ of $R$-schemes.
We let $q \in \N_0$ and $\chi \in H^{q+1}(X)$.
If $Z \subset X$ is a subscheme,
then $\chi|_Z$ will denote the restriction of $\chi$ to $H^{q+1}(Z)$.
For $j \in J_r$, we let $n_j = \Sw_{Y_j}(\chi) \ge 0$.
We let $D_\chi = {\sum}^r_{j =1} n_j Y_j$, and call it
the `Swan divisor' of $\chi$.

We now fix $i \in J_r$ and assume that $n_i \in \N$.
If $D = {\sum}^r_{j =1} m_j Y_j \in \Div_Y(\sX)$, 
we shall say that $D$ is $(\chi, i)$-admissible if $m_j \ge n_j$ for
every $j$ and $m_i = n_i$. We let $D^{\<i\>}_n = D - nY_i$ for any $n \in \N_0$. Write
$F_i = {\sum}_{j \neq i} (Y_j \cap Y_i) \in \Div(Y_i)$ and
$Y^o_i = Y_i \setminus F_i$.
We first prove the following lemma.

\begin{lem}\label{lem:SC-change}
 Let $x \in Y^o_{(0)}$ and assume that one of the following conditions holds.
 \begin{enumerate}
 \item
   $\chi$ is of type I at $Y_i$ and $q \le d_\sX -2$.
 \item
   $\chi$ is of type II at $Y_i$ and $q \le d_\sX -3$.
 \end{enumerate}
Then for all $n \gg 0$, there exists an admissible hypersurface section $\sX' \subset \sX$ of degree $n$ containing $x$
such that $\Sw_{Y'_i}(\chi|_{X'}) = n_i$ and $\chi|_{X'}$ is of the same type at $Y'_i$
as $\chi$ is at $Y_i$. 
\end{lem}
\begin{proof}
We can assume without loss of generality that $i =1$.
We let $D = {\sum}^r_{j =1} m_j Y_j$ be any
$(\chi, 1)$-admissible divisor so that $\chi \in \Fil_D H^{q+1}(X)$.
Let $D_1 = D|_{Y_1}$. 

It follows from \thmref{thm:Bertini-dvr} that there exists an admissible
hypersurface section $\sX' \subset \sX$ of degree $n$ containing $x$
for all $n \gg 0$.
To prove $\Sw_{Y'_1}(\chi|_{X'}) = n_1$,
we assume first that  $\chi$ is of type I at $Y_1$ and $q \le d_\sX -2$. 
By \lemref{lem:Type-I-global-0}, \corref{cor:RSW-gen-1} and the commutative diagram
\begin{equation}\label{eqn:SC-change-6-2}
  \xymatrix@C.8pc{
    \frac{\Fil_{D} H^{q+1}(X)}{\Fil_{D^{\<1\>}_1} H^{q+1}(X)} \ar[r]^-{\Rsw}
    \ar[d] &
H^0_\zar(Y_1, \Omega^{q+1}_{\sX}(\log Y)(D) \otimes_{\sO_{\sX}} \sO_{Y_1})
\ar[r]^-{\nu_1^0} \ar[d] & H^0_\zar(Y_1, \Omega^q_{Y_1}(\log F_1)(D_1))
\ar[d] \\
\frac{\Fil_{D'} H^{q+1}(X')}{\Fil_{D'^{\<1\>}_1} H^{q+1}(X')} \ar[r]^-{\Rsw} &
H^0_\zar(Y'_1, \Omega^{q+1}_{\sX'}(\log (Y'))(D') \otimes_{\sO_{\sX'}} \sO_{Y'_1})
\ar[r]^-{\nu_1^0}  & H^0_\zar(Y'_1, \Omega^q_{Y'_1}(\log F'_1)(D')),}
\end{equation}
it suffices to show that the map 
  \begin{equation}\label{eqn:SC-2}
      H^0_\zar(Y_1, \Omega^q_{Y_1} (\log F_1)(D_1)) \to
  H^0_\zar(Y'_1, \Omega^q_{Y'_1} (\log F'_1)(D'_1))
  \end{equation}
  is injective if we let
  $D'_1 = D_1 \times_{Y_1} Y'_1$ and $F'_1 = F_1 \times_{Y_1} Y'_1$. But this follows from \lemref{lem:SC-change-3}.

If $\chi$ is of type II at $Y_1$ and $q \le d_\sX -3$, then \lemref{lem:SC-change-3} again shows that the map
\begin{equation}\label{eqn:SC-2.1}
    H^0_\zar(Y_1, \Omega^{q+1}_{Y_1} (\log F_1)(D_1)) \to
H^0_\zar(Y'_1, \Omega^{q+1}_{Y'_1} (\log F'_1)(D'_1))
\end{equation}
is injective. Together with \lemref{lem:Type-I-global-0}, \corref{cor:RSW-gen-1} and the injectivity of the horizontal arrows in the commutative diagram
\begin{equation}\label{eqn:SC-change-6-3}
  \xymatrix@C.8pc{
    H^0_\zar(Y_1, \Omega^{q+1}_{Y_1}(\log F_1)(D)) \ar[r]^-{\nu'^0_1} \ar[d] &
    H^0_\zar(Y_1, \Omega^{q+1}_{\sX}(\log Y)(D) \otimes_{\sO_{\sX}} \sO_{Y_1})
    \ar[d] \\
     H^0_\zar(Y'_1, \Omega^{q+1}_{Y'_1}(\log F'_1)(D')) \ar[r]^-{\nu'^0_1} &
     H^0_\zar(Y'_1, \Omega^{q+1}_{\sX'}(\log Y')(D') \otimes_{\sO_{\sX'}} \sO_{Y'_1}),}
  \end{equation}
  \eqref{eqn:SC-2.1} yields $\Sw_{Y'_1}(\chi|_{X'}) = n_1$.
To conclude the proof of the lemma, we note that the proof above shows that
$\chi|_{X'}$ is of the same type at $Y'_1$ as $\chi$ is at $Y_1$.
\end{proof}

The specialization theorem is the following.

\begin{thm}\label{thm:SC-change-main}
  Let $q \in J_{d_{\sX}-2}, \ i \in J_r$ and let $\chi \in H^{q+1}(X)$ with
  $\Sw_{Y_i}(\chi)= n_i \ge 1$.
Then there exists a dense open $U_i \subset Y_i$ such that for every closed
point $x \in U_i$ and every $n \in \N$, the following hold.
\begin{enumerate}
  \item
    There exists an admissible hypersurface section $\sX'$ of $\sX$ of degree
    $m \ge n$ containing $x$ such that $n_i - 1 \le \Sw_{Y'_i}(\chi|_{X'}) \le n_i$.
\item
 Moreover, we have the following.
  \begin{enumerate}[label=(\Alph*)]
  \item If $\chi$ is of type I at $Y_i$, then $\Sw_{Y'_i}(\chi|_{X'})= n_i$ and
    $\chi|_{X'}$ is of type I at $Y'_i$.
    \item
      If $\chi$ is of type II at $Y_i$ and $q \le d_\sX -3$, then
      $\Sw_{Y'_i}(\chi|_{X'})= n_i$ and
  $\chi|_{X'}$ is of type II at $Y'_i$.
\item If $q=d_\sX -2$ and $\chi$ is of type II at $Y_i$, then $\chi|_{X'}$ is of
    type I (resp. II) at $Y'_i$ if $\Sw_{Y'_i}(\chi|_{X'}) = n_i-1$ (resp. $n_i$). 
  \end{enumerate} 
  \end{enumerate}
\end{thm}
\begin{proof}
  When $\chi$ is as in items (A) or (B) of part (2), then the theorem follows
  form \lemref{lem:SC-change}.
  We assume now that $\chi$ is as in item (C) of part (2). Let
  $D$ be a $(\chi, i)$-admissible divisor and let
  $\wt{\chi} = \Rsw^{q+1}_{\sX|(D,D^{\<i\>}_1)}({\chi})
  \in  H^0_\zar\left(\sX, \Omega^{q+1}_\sX(\log Y)(D)\otimes_{\sO_\sX} \sO_{Y_i}\right)$.
  Since $\chi$ is of type II at $Y_i$, we know by \lemref{lem:Type-I-global-0} and
  \corref{cor:RSW-gen-1} that 
  $\wt{\chi} \in H^0_\zar(Y_i, \Omega^{q+1}_{Y_i}(\log F_i)(D_i))$ and is nonzero. Since $\Omega^{q+1}_{Y_i}(\log F_i)(D_i)$ is a locally free sheaf of finite rank on $Y_i$, this implies that there is an affine  dense open $\sW \subset \sX \setminus F_i$ such that  $U_i := \sW \bigcap Y_i$
  is dense open in $Y_i$ and the image of $\wt{\chi} $ in
  $\Omega^{q+1}_{Y_i}(\log F_i)(D_i) \otimes_{\sO_{Y_i}} k(x)
  \cong \Omega^{q+1}_{Y_i} \otimes_{\sO_{Y_i}} k(x)$
is not zero for all points $x \in U_i$.

Let $x \in U_i$ be a closed point and let $n \in \N$. Let
  $m \ge n$ and $H_1, H_2 \in |\sO_{\P^N_R}(m)|(R)$ be admissible hypersurfaces
containing $x$ as in \lemref{lem:Type-2-9}.
Suppose that $\sX_1 = \sX \bigcap H_1$ is locally defined at $x$ by an element
$t \in \sO_{\sX,x}$.
By \lemref{lem:Type-2-9}, $\sX_2 = \sX \bigcap H_2$ is then locally defined at $x$
by $t + u \pi_i$ for some $u \in \sO^\times_{\sX,x}$. Since $\sX_1$ is
  admissible, we can write the maximal ideal of $\sO_{\sX,x}$ as
  $\fm_x = (\pi_i, t, t_3, \ldots , t_{d_\sX})$.
  If either $p \neq 2$ or $n_i \ge 3$, we now apply \cite[Prop. 6.15]{KM-2}, and if $p = n_i = 2$, we apply
  \cite[Lem.~6.17]{KM-2} to conclude that there exists $j \in J_2$ such that letting $\sX' := \sX_j$, one has that $\sX'$ satisfies part (1), and item (C) of part (2), of the theorem. 
  \end{proof}

\begin{cor}\label{cor:artincon}
  Let $\chi$ be as in \thmref{thm:SC-change-main}, and let $n \in \N, \ i \in J_r$.
  Then there exists a dense open $U_i \subset Y^o_i$ such that for every closed
  point $x \in U_i$, and every $m \in \N$, there exists an
  admissible hypersurface section $\sX'$ of $\sX$ of degree $m' \ge m$ containing
  $x$ such that $\Ar_{Y'_i}(\chi|_{X'})= \Ar_{Y_i}(\chi)$. Moreover,
  $\Ar_{Y_i}(\chi) \le n$ if and only if $\Ar_{Y'_i}(\chi|_{X'})\le n$ for every
  admissible hypersurface section $\sX' \subset \sX$.
\end{cor}
\begin{proof}
  The first part of the corollary is a reformulation of \thmref{thm:SC-change-main}
  using the comment (about the relation between Artin and Swan conductors)
  following Definition~\ref{def:artincon}. The forward implication of the second part follows from \cite[Prop.~4.14]{KM-2} while the backward implication follows from the first part of the corollary. 
\end{proof}

\section{Brauer--Manin pairing in higher dimension}\label{sec:BMP}
In this section, we assume that the residue field of $R$ is finite
and establish an injectivity result for a certain quotient of
the Brauer group of the generic fiber of a semistable $R$-scheme
with respect to the restriction to a finite collection of admissible hypersurface
sections. This result is a key step in the proof of \thmref{thm:Main-3} in
the next section.

\subsection{The Brauer--Manin pairing}\label{sec:MBP*}
Let $F$ be a field and $Z$ an $F$-scheme. Then every element $\sA \in \Br(Z)$
defines an evaluation map $\ev_\sA \colon Z_{(0)} \to \Br(F)$ which takes
a closed point $P \in Z$ to ${\rm Cores}_{{k(P)}/F}(\sA|_{k(P)})$, where
$\sA|_{k(P)}$ denotes the restriction of $\sA$ to $\Spec(k(P))$ and
${\rm Cores}_{{k(P)}/F} \colon \Br(k(P)) \to \Br(F)$ is the corestriction map.
Assume now that $Z$ is a complete $F$-scheme and let $\CH_0(Z)$ denote the Chow
group of zero-cycles on $Z$ (see \cite[\S~1.6]{Fulton}).
Let $A_0(Z)$ denote the kernel of the degree map $\deg \colon \CH_0(Z) \to \Z$.
By \cite[Prop.~6.4.2]{CTS}, taking the linear combinations of the evaluation maps
induces a bilinear pairing
\begin{equation}\label{eqn:BMP-0}
 \< \ , \> \colon \CH_0(Z) \times \Br(Z) \to \Br(F),
\end{equation}
which is functorial with respect to morphisms of complete $F$-schemes. We
shall refer to this pairing as the Brauer--Manin pairing for $Z$.

For the next two sections, we shall work in the following setting.
We let $k$ be an hdvf of characteristic $p$ with the 
ring of integers $R$, uniformizer $\pi$ and finite residue field $\F$.
We assume that $R$ is an excellent ring (e.g., $R$ is complete).
We let $S =\Spec(R), \ \eta = \Spec(k)$ and $s = \Spec(\F)$.
We let $\sX$ be a connected semistable
projective $S$-scheme of absolute dimension $d_\sX$ with generic fiber $X$ and
special fiber $\sX_s$. We let $Y = (\sX_s)_\red$ be the reduced special fiber.
Let $f \colon \sX \to S$ be the
structure map. We shall denote the map $X \to \Spec(k)$ also by $f$. We let
$g \colon Y \to \Spec(\F)$ denote the structure map for $Y$.
Let $K$ denote the function field of $\sX$. We let $i \colon \sX_s \inj \sX$ and
$j \colon X = \sX_\eta \inj \sX$ denote the inclusion maps.

We let $Y_1,\ldots,Y_r$ be the irreducible components of $Y$.
We let $\sX^o = \sX \setminus Y_\sing$ and $Y^o = Y_\reg = Y^o_1 \coprod \cdots
\coprod Y^o_r$, where $Y^o_i = Y_i \setminus Y_\sing$. Let $d_\sX = \dim(\sX) \ge 2$.
We let $\eta_X$ denote the generic point of $X$ (equivalently of $\sX$) and let
$y_i$ denote the generic point of $Y_i$.
Let $\iota' \colon \{\eta_X\} \inj \sX$ and $\iota \colon \{\eta_X\} \inj X$
denote the inclusion maps.
We write $\sX_s = {\sum}^r_{i=1} m_i Y_i$ as an element of $\Div_Y(\sX)$ with
$m_i \in \N$ for each $i$.
We fix a closed embedding $\sX \inj \P^N_R$.

\vskip.2cm

Since $k$ is an hdvf with finite residue field, one knows that there is a
Hasse invariant map $\inv_k \colon \Br(k) \to {\Q}/{\Z}$ which is an
isomorphism (cf. \cite[Exm.~2.10]{KM-2}).
In particular, we have $\ev_\sA \colon X_{(0)} \to {\Q}/{\Z}$ for every
$\sA \in \Br(X)$.
We let $X^o$ be the set of those points $P \in X_{(0)}$ whose 
scheme-theoretic closure $\ov{\{P\}}$ in $\sX$ is regular, and
is disjoint from $Y_\sing$.
For $P \in X_{(0)}$, we let $B(P,0) = \{Q\in X^o|[k(Q) : k] = [k(P) : k]\}$. Since $\sX$ is projective over $S$, the set $X^o$ coincides with the set $X^o_{\fin}$
(which additionally assumes that $\ov{\{P\}}$ is finite over $S$)
defined in \cite[\S~3.3]{KM-2}.  We let
\begin{equation}\label{eqn:SS-char-p-fin-1}
{\Ev}_{-1} \Br(X) = \left\{\sA \in \Br(X)| \ev_\sA \ \text{is constant on} \
  B(P,0) \ \text{ for all } P \in X^o \right\};
\end{equation}
\[
{\Ev}_{-2} \Br(X) = \left\{\sA \in \Br(X)|  \ev_\sA \ \text{is zero on} \
  X^o\right\}.
  \]

Using the Hasse invariant isomorphism for $k$ and
applying ~\eqref{eqn:BMP-0} to $X$, we get a pairing of abelian groups
$\CH_0(X) \times \Br(X) \to {\Q}/{\Z}$. Letting
$\Br_0(X) := f^*(\Br(k))$, the functoriality
of the Brauer--Manin pairing with respect to the structure map $X \to \Spec(k)$
implies that this pairing
induces a bilinear pairing $A_0(X) \times {\Br(X)}/{\Br_0(X)} \to {\Q}/{\Z}$.
If $x \in X_{(0)}$ and $\sA \in \Br(\sX)$, then
$\<\sA, [x]\> = \inv_{k(x)}(\sA|_{\sO_{k(x)}}) = 0$ since
$\Br(\sO_{k(x)}) = 0$ (cf. \cite[Exm.~2.10]{KM-2}).
It follows that the Brauer--Manin pairing for $X$
canonically induces the bilinear pairings
\begin{equation}\label{eqn:BMP-1}
   \CH_0(X) \times \frac{\Br(X)}{\Br(\sX)}  \xrightarrow{ \< , \>} {\Q}/{\Z}; \ \ \
  A_0(X) \times \frac{\Br(X)}{\Br(\sX) + \Br_0(X)} \xrightarrow{ \< , \>} {\Q}/{\Z}.
\end{equation}

It is known (cf. \cite{Parimala-Suresh}, \cite{CTSaito}) that these pairings in
general have non-trivial left and right kernels. 
Our main result is concerned with the study of their right kernels
when $\Char(k) = p$.
The characteristic zero version of this result was proven by
Colliot-Th{\'e}l{\`e}ne--Saito \cite{CTSaito} and Saito--Sato
\cite{Saito-Sato-ENS}.
In this section, we shall establish some intermediate steps which go into
the proof of this result. In particular, we shall prove an injectivity
result for ${\Br(X)}/{\Br(\sX) + \Br_0(X)}$ when we pass to admissible
hypersurfaces.

\subsection{Restriction of ${\Fil_0\Br(X)}/{\Br(\sX) + \Br_0(X)}$
  to hypersurfaces}\label{sec:Prelim-0}
We assume in this subsection that $d_\sX \ge 3$. We begin with some lemmas.

\begin{lem}\label{lem:SC-change-2}
Let $\{(Y_1, \sE_1), \ldots , (Y_r, \sE_t)\}$ be a set of ordered pairs,
where each $(Y_i, \sE_i)$ consists of the connected regular closed subscheme
$Y_i$ of $\sX_s$ of dimension $d_{\sX}-1$ and $\sE_i$ is
a coherent locally free sheaf on $Y_i$. Then we can find an integer $n \gg 0$
  such that for all hypersurface sections $\sX' \subset \sX$ of degree at least
  $n$, we have $H^i_\zar(E_j, \sE_j(-\sX')) = 0$ for all $i \in J^0_{d_{\sX}-2}$ and
  $j \in J_r$.
\end{lem}
\begin{proof}
See the proof of \cite[Lem.~5.1]{GK-Jussieu}.
\end{proof}

\begin{lem}\label{lem:SC-change-3}
  Let $\{D_1, \ldots , D_t\}$ be a collection of
  effective divisors on $\sX$. Let $\Sigma$ be a finite set of closed points in
  $Y^o$. Then there exists an integer $n \gg 0$ such that for every $d \ge n$, 
  there are infinitely many admissible
  hypersurface sections $\sX' \subset \sX$ of degree $d$ containing $\Sigma$
  such that the restriction map
  $\alpha^q_{i,j} \colon H^0_\zar(Y_i, \Omega^q_{Y_i}(\log F_i)(D_j)) \to
  H^0_\zar(Y'_i, \Omega^q_{Y'_i}(\log F'_i)(D_j))$ is injective for all
  $i \in J_r$, $j \in J_t$ and $q \in J^0_{d_{\sX}-2}$.
\end{lem}
\begin{proof}
By the second exact sequence of \lemref{lem:Kahler-seq}, proving the injectivity of
  $\alpha^q_{i,j}$ is equivalent
  to showing that $H^0_\zar(Y_i, \sF^q_{i,j}) = 0$ for all $q \in J^0_{d_{\sX}-2}$, where
  $\sF^q_{i,j} = \Omega^q_{Y_i}(\log (F_i + Y'_i))(D_{j} - Y'_i)$.
  To prove the latter statement,
  we  use the first exact sequence of
  \lemref{lem:Kahler-seq} which yields an exact sequence
\begin{equation}\label{eqn:SC-change-3-0}
  0 \to \Omega^q_{Y_i}(\log F_i)(D_{j} - Y'_i) \to \sF^q_{i,j} \xrightarrow{\res}
  \Omega^{q-1}_{Y'_i}(\log F'_i)(D'_{j} - Y'_i) \to 0.
\end{equation}

Let $\iota_i \colon Y_i \inj \sX$ be the inclusion for $i \in J_r$.
By applying \lemref{lem:SC-change-2} to the set of pairs
$\{(Y_i, \Omega^q_{Y_i}(\log F_i)(D_{j}))| \ i \in J_r, j \in J_t, q \in J^0_{d_{\sX}-2}\}$,
we get that there exists $n \gg 0$
such that for all hypersurface sections $\sX' \subset \sX$ of degree at least
$n$, we have $H^m_\zar(Y_i, \Omega^q_{Y_i}(\log F_i)(D_{j} - Y'_i) =0$ for all
$m \in J^0_{d_{\sX}-2}$, $i \in J_r$ and $j \in J_t$. By choosing
$n$ even larger and applying \corref{cor:Coh-vanishing-1} to the set of triples
$\{(Y_i, F_i, \sD_{i,j})| i \in J_r, j \in J_t\}$ (where
$\sD_{i,j}$ is the line bundle $\iota^*_i(\sL(D_j)$), we get that
for all hypersurface sections $\sX' \subset \sX$ of degree at least
$n$, we have $H^m_\zar(Y'_i, \Omega^{q-1}_{Y'_i}(\log F'_i)(D'_{j} - Y'_i)) =0$ for all
$m \in J^0_{ d_\sX-q-2}$, $i \in J_r$ and $j \in J_t$.

Thus, taking $m=0$, the long exact cohomology sequence corresponding to ~\eqref{eqn:SC-change-3-0}
shows that $H^0_\zar(Y_i, \sF^q_{i,j}) =0$ for all hypersurface sections $\sX' \subset \sX$ of degree at least $n$, all $i \in J_r$, $j \in J_t$ and $q \in J^0_{d_{\sX}-2}$. 
We combine this with \thmref{thm:Bertini-dvr} to complete the
proof of the lemma.
\end{proof}

We let $g_i \colon Y_i \to \Spec(\F)$ denote the projection map
for $i \in J_r$ and let $\wt{g}^*(\alpha) = {\sum}^{r}_{i=1} m_i g^*_i(\alpha)$,
defined in ~\eqref{eqn:Kato-Br-0*}.
Let $H^1_\et(Y^N)_c$ denote the image of this map and let
$H^1_\et(Y^o)_c$ denote the image of the composite map
$H^1_\et(\F) \xrightarrow{\wt{g}^*} H^1_\et(Y^N) \to H^1_\et(Y^o)$, where the
last arrow is the restriction map. We let
$\Phi = \left\{{\sum}^r_{i=1} n_i Y_i|\ n_i \in J^0_{m_i-1} \ \forall \ i
\in J_r\right\} \subset \Div_Y(\sX)$.

\begin{cor}\label{cor:SC-change-4}
  Let $\Sigma$ be a finite set of closed points in $Y^o$. Then there
  exists an integer $n \gg 0$ such that for every $d \ge n$, there are infinitely
  many admissible hypersurface sections $\sX' \subset \sX$ of degree $d$ containing
  $\Sigma$ such that letting $Y'$ denote the reduced special fiber of $\sX'$,
  we have the following.
  \begin{enumerate}
  \item
  The restriction map
  \[
  H^0_\zar(Y_i, \Omega^q_{Y_i}(\log F_i)(D)) \to
  H^0_\zar(Y'_i, \Omega^q_{Y'_i}(\log F'_i)(D))
  \]
  is injective for every $D \in \Phi$, $i \in J_r$ and $q \in J^0_ 1$
  (resp. $q \in J^0_2$) if $d_\sX \ge 3$ (resp. $d_\sX \ge 4$).
 \item
  The restriction map
  \[
  \frac{H^1_\et(Y^N)}{H^1_\et(Y^N)_c} \{p\} \bigoplus
    \frac{H^1_\et(Y^o)}{H^1_\et(Y^o)_c}\{p'\} \to 
\frac{H^1_\et(Y')}{H^1_\et(Y'^N)_c} \{p\} \bigoplus
  \frac{H^1_\et(Y'^o)}{H^1_\et(Y'^o)_c}\{p'\}
  \]
  is injective.
  \end{enumerate}
  \end{cor}
  \begin{proof}
The first part of the corollary is a direct consequence of
    \lemref{lem:SC-change-3}. To prove the second part, we first note that the
    injectivity of the map $H^1_\et(Y^N) \to H^1_\et(Y'^N)$ is classical
    (cf. \cite[Exp.~X, Cor.~2.5]{SGA2}) for any admissible
    hypersurface section $\sX'$ of
    $\sX$. One can also deduce it  directly from \cite[Thm.~12.6, 12.8]{KM-1}.
    The injectivity of the map $H^1_\et(Y^o)\{p'\} \to H^1_\et(Y'^o)\{p'\}$ for any
    admissible hypersurface section $\sX'$ of $\sX$ follows from
    \cite[Thm.~12.8]{KM-1}.

We now look at the diagram
    \begin{equation}\label{eqn:SC-change-4-0}
      \xymatrix@C1.2pc{
        H^1_\et(\F)\{p\} \ar[r]^-{\wt{g}^*} \ar[d]_-{\id} &
        H^1_\et(Y^N)\{p\} \ar[r] \ar[d] &
        \frac{H^1_\et(Y^N)}{H^1_\et(Y^N)_c} \{p\} \ar[d] \ar[r] & 0 \\
       H^1_\et(\F)\{p\} \ar[r]^-{\wt{g'}^*} &  H^1_\et(Y'^N)\{p\} \ar[r] &
       \frac{H^1_\et(Y'^N)}{H^1_\et(Y'^N)_c} \{p\}  \ar[r] & 0,}
    \end{equation}
    where $g' \colon Y' \to \Spec(\F)$ is the structure map and the middle vertical
    arrow is the pull-back map.
    The left (and hence the right) square commutes because $\sX'$ is
    admissible (cf. Definition~\ref{defn:good-sub}).
    Since the rows are exact, it follows that the right vertical arrow is injective.
    An identical argument shows that $\frac{H^1_\et(Y^o)}{H^1_\et(Y^o)_c}\{p'\} \to
    \frac{H^1_\et(Y'^o)}{H^1_\et(Y'^o)_c}\{p'\}$ is injective.
\end{proof}

For $n \in \N_0$ and $m, q \in \N$, we let $\Fil_n H^q_m(X) = \Fil_{nY}H^q_m(X)$
and $\Fil_n H^q(X) = \Fil_{nY}H^q(X)$. We similarly write
$\Fil_n \Br(X) = \Fil_{nY} \Br(X)$. For $D' \le D \in \Div_Y(\sX)$ and $\chi \in \Fil_D H^q(X)$,
we shall denote the image of $\chi$ in
$\frac{\Fil_D H^q(X)}{\Fil_{D'} H^q(X)}$ by $\ov{\chi}$.
We shall adopt a similar notation for Brauer classes.
For any $\chi \in \Fil_{n} \Br(X)$, we shall write
$\Rsw^{2}_{\sX|(nY, nY-Y_i)}(\ov{\chi})$ simply as $\Rsw(\ov{\chi})$.
Recall here from \S~\ref{sec:MAF} that all refined Swan conductor maps for
$q = 2$ are defined on the graded quotients of the
Brauer groups because of the isomorphism
$\frac{\Fil_D H^2(X)}{\Fil_{D'} H^2(X)} \xrightarrow{\cong}
\frac{\Fil_D \Br(X)}{\Fil_{D'} \Br(X)}$ (cf. \lemref{lem:Kato-exhaust}).

Suppose that $\sX'$ is another connected semistable $S$-scheme and
there is a morphism of semistable $S$-schemes $\phi \colon \sX' \to \sX$
such that $\phi^{-1}(X) = X'$. Let $\psi \colon Y' \to Y$ denote the
induced map.
We then have the following result, which we shall apply when $\sX'$ is an
admissible hypersurface section of $\sX$ in $\P^N_R$ (and also to the
structure map $\sX \to S$).

\begin{prop}\label{prop:Kato-Br-0}
There exists an exact sequence
  \begin{equation}\label{eqn:K-Ev-0-0}
  0 \to \Br(\sX) \to \Fil_0 \Br(X) \xrightarrow{\partial_X} H^1_\et(Y^o)
  \end{equation}
  such that $\partial_X(\Fil_0 \Br(X)\{p\}) \subset \ \stackrel{r}{\underset{i =1}
    \bigoplus} H^1_\et(Y_i) \subset H^1_\et(Y^o)$. Furthermore, there is a 
  commutative diagram
  \begin{equation}\label{eqn:Kato-Br-0-1}
    \xymatrix@C1.7pc{
      \Fil_0\Br(X)\{p\} \ar[d]_-{\phi^*} \ar[r]^-{\partial_X} &
      \stackrel{r}{\underset{i =1}\bigoplus} H^1_\et(Y_i)\{p\}
      \ar[d]^-{\wt{\psi}^*} \ar@{^{(}->}[r] &
      \stackrel{r}{\underset{j =1} \bigoplus} H^1_\et(Y^o_i) \ar[d]^-{\wt{\psi}^*} &
      \Fil_0\Br(X)\{p'\} \ar[d]^-{\phi^*} \ar[l]_-{\partial_U} & \\
      \Fil_0\Br(X')\{p\} \ar[r]^-{\partial_{X'}} & \stackrel{s}{\underset{j =1}
        \bigoplus} H^1_\et(Y'_j)\{p\} \ar@{^{(}->}[r] &
      \stackrel{s}{\underset{j =1} \bigoplus} H^1_\et(Y'^o_j)
     & \Fil_0\Br(X')\{p'\} \ar[l]_-{\partial_{X'}}.}
    \end{equation}
   \end{prop}   
\begin{proof}
  See \cite[Prop.~3.14]{KM-2}. For the definition of $\wt{\psi}^*$,
  see ~\eqref{eqn:Kato-Br-0*}.
  \end{proof}

We let
\begin{equation}\label{eqn:Fil-neg}
  \Fil_{-1} \Br(X) = \{\sA \in \Fil_0 \Br(X)| \partial_X(\sA) \in
  H^1_\et(Y^o)_c\}.
\end{equation}
Applying \propref{prop:Kato-Br-0} to the map of semistable $S$-schemes
($\sX, Y)  \to (S,s)$, and using the isomorphism
$\partial_k \colon \Br(k) = \Fil_0 \Br(k) \xrightarrow{\cong} H^1_\et(\F)$,
we see that
\begin{equation}\label{eqn:Fil-Br-spl}
  \Fil_{-1} \Br(X) = \Br(\sX) + \Br_0(X).
\end{equation}
We remark that $\Fil_{-1} \Br(X)$ is denoted by $\Fil'_{-1} \Br(X)$ in \cite{KM-2}.

\begin{lem}\label{lem:SC-change-5}
   Let $\sX' \subset \sX$ be any hypersurface section
    for which item (2) of \corref{cor:SC-change-4} holds. Then the
    restriction map
    \[
    \frac{\Fil_0 \Br(X)}{\Fil_{-1} \Br(X)} \to
    \frac{\Fil_0 \Br(X')}{\Fil_{-1} \Br(X')}
  \]
  is injective.
  \end{lem}
  \begin{proof}
We look at the diagram
     \begin{equation}\label{eqn:SC-change-5-0}
      \xymatrix@C1.2pc{
        \frac{\Fil_0 \Br(X)}{\Fil_{-1} \Br(X)}\{p\} \ar[r]^-{\partial_X} \ar[d] &
        \frac{H^1_\et(Y^N)}{H^1_\et(Y^N)_c} \{p\} \ar[d]  \\
       \frac{\Fil_0 \Br(X')}{\Fil_{-1} \Br(X')}\{p\} \ar[r]^-{\partial_{X'}}  &
    \frac{H^1_\et(Y'^N)}{H^1_\et(Y'^N)_c} \{p\},}
     \end{equation}
     which clearly commutes by the functoriality of $\Fil_\bullet \Br(X)$ and
     \propref{prop:Kato-Br-0}. The horizontal arrows in the diagram are
     injective by the definition of $\Fil_{-1} \Br(X)$.
We now apply \corref{cor:SC-change-4} to conclude that the left vertical
     arrow in ~\eqref{eqn:SC-change-5-0} is injective.
 A similar argument shows that $\frac{\Fil_0 \Br(X)}{\Fil_{-1} \Br(X)}\{p'\}
     \to \frac{\Fil_0 \Br(X')}{\Fil_{-1} \Br(X')}\{p'\}$ is injective. This
     completes the proof.
\end{proof}

In the proofs of \corref{cor:SC-change-4} and \lemref{lem:SC-change-5}
  (especially, in ~\eqref{eqn:SC-change-4-0} and ~\eqref{eqn:SC-change-5-0}), we
  implicitly used the following elementary group theory lemma.

  \begin{lem}\label{lem:Elem-lem}
    Let $\phi \colon A \to B$ be a homomorphism of torsion abelian groups.
    Then the sequences
    \[
    A\{p\} \xrightarrow{\phi} B\{p\} \to \coker(\phi)\{p\} \to 0; \ \
    A\{p'\} \xrightarrow{\phi} B\{p'\} \to \coker(\phi)\{p'\} \to 0
    \]
    are exact.
  \end{lem}
  \begin{proof}
    This is easily checked using that ${\rm Tor}^1({\Q_\ell}/{\Z_\ell}, -)$ is a right
      exact functor and ${\rm Tor}^2({\Q_\ell}/{\Z_\ell}, -) = 0$ in the category of
        torsion abelian groups, for every prime $\ell$.
        \end{proof}

\subsection{Restriction of ${\Br(X)}/{\Br(\sX) + \Br_0(X)}$ to hypersurfaces}
\label{sec:Prelim-1}
We continue to assume that $d_\sX \ge 3$. Since $\F$ is a finite field and
each $Y_i$ is projective over $\F$, it follows that 
  ${\underset{D \in \Phi, i \le r, q \le 2}\bigcup}
  H^0_\zar(Y_i, \Omega^q_{Y_i}(\log F_i)(D))$ is a finite set.
  We can therefore find a dense open $U_i \subset Y^o_i$ for each $i$ 
  such that the restriction map
  \begin{equation}\label{eqn:SC-change-5-1}
    H^0_\zar(Y_i, \Omega^q_{Y_i}(\log F_i)(D)) \to \Omega^q_{Y_i}(\log F_i)(D)
    \otimes_{\sO_{Y_i}} k(x)
  \end{equation}
  is injective for all $x \in U_i$, $D \in \Phi$, $i \in J_r$ and $q \in J^0_2$.

For each $i \in J_r$, we fix a closed point $x_i \in U_i$ and
  apply \lemref{lem:Type-2-9} to find admissible hypersurface sections
  $\sX_i, \sW_i$ of $\sX$ of degrees at least $n$ (where
  $n$ is given by \corref{cor:SC-change-4}) containing $x_i$
  and elements $t_i, \pi_i \in \sO_{\sX,x_i}$
such that $Y_i$ is locally defined at $x_i$ by $\pi_i$ and
$\sX_i$ (resp. $\sW_i$) is defined by $t_i$ (resp. $t_i + \pi_i$).
Let $X_i$ (resp. $W_i$) denote the generic fiber of $\sX_i$
  (resp. $\sW_i$).
  Let $\sX' \subset \sX$ be any hypersurface section
  for which items (1) and (2) of \corref{cor:SC-change-4} hold.

  Before we prove the general result \lemref{lem:SC-change-6}, we consider
a special case.  Assume that $d_{\sX} =3$.
    Let $w \in H^2(X)$ and let $i \in J_r$ such that $\Sw_{Y_i}(w) \ge 1$.
    Let $D$ be a $(w, i)$-admissible divisor and
    let $\wt{w} := \Rsw(w)$ denote the image of $w$ under the composite map
    $H^2(X) \surj \frac{\Fil_D H^2(X)}{\Fil_{D^{\<i\>}_1}H^2(X)}
    \xrightarrow{\Rsw} H^0_\zar(Y_i, \Omega^2_{\sX}(\log Y)(D) \otimes_{\sX} \sO_{Y_i})$.
    Assume further that $w$ is of type II at $Y_i$ so that $\wt{w}
    \in H^0_\zar(Y_i, \Omega^2_{Y_i}(\log F_i)(D))$.
     Assume that the image of $\wt{w}$ under the restriction
    map $H^0_\zar(Y_i, \Omega^2_{Y_i}(\log F_i)(D)) \to 
    \Omega^2_{Y_i}(\log F_i)(D) \otimes_{\sO_{Y_i}} k(x_i)$ is not zero.

\begin{lem}\label{lem:SC-change-8}
In the above situation,  there exists $Z \in \{X_i, W_i\}$
such that $\Sw_{Y'_i}(w|_{Z}) \in \{\Sw_{Y_i}(w)-1, \Sw_{Y_i}(w)\}$.
\end{lem}
\begin{proof}
 This follows from \cite[Prop. 6.15, Lem.6.17]{KM-2}.
  \end{proof}

We now return back to the general situation of \S~\ref{sec:Prelim-1}, and
prove the following result.

\begin{lem}\label{lem:SC-change-6}
The restriction map
    \begin{equation}\label{eqn:SC-change-6-0}
    \frac{\Br(X)}{\Fil_{0} \Br(X)} \to \
    \frac{\Br(X')}{\Fil_{0} \Br(X')} \bigoplus
    \left(\stackrel{r}{\underset{i =1}\bigoplus}
    \frac{\Br(X_i)}{\Fil_{0} \Br(X_i)}\right) \bigoplus
    \left(\stackrel{r}{\underset{i =1}\bigoplus}
    \frac{\Br(W_i)}{\Fil_{0} \Br(W_i)}\right)
  \end{equation}
  is injective.
  \end{lem}
 \begin{proof}

 Let $\chi \in \Br(X)$ such that
  $\chi \notin \Fil_0 \Br(X)$.   We shall show 
 that $\chi|_Z$ does not lie in $\Fil_0 \Br(Z)$ for some
  $Z \in \sS$, where we let $\sS = \{X', X_i, W_i| i \in J_r\}$.
  This will prove the lemma.

By \lemref{lem:Kato-exhaust}, we choose $\omega \in H^2(X)$ such that
  $\kappa_X(\omega) = \chi$ and let $n_i = \Sw_{Y_i}(\omega)$. We let
  $D_\chi = {\sum}^r_{i=1} n_i Y_i$ be the Swan divisor of
  $\omega$ so that $\omega \in \Fil_{D_\chi} H^2(X)$.
   We let $\ov{\omega}$ (resp. $\ov{\chi}$) denote the image of $\omega$
   (resp. $\chi$) in  $\frac{\Fil_{D_\chi} H^2(X)}{\Fil_{0} H^2(X)}$
   (resp. $\frac{\Fil_{D_\chi} \Br(X)}{\Fil_{0} \Br(X)}$).
   Our assumption implies that $\ov{\omega} \neq 0$.

\vskip.2cm

We write $n_i = q_i m_i + s_i$ with
$s_i \in J^0_{m_i-1}$ for $i \in J_r$, where recall that
$\sX_s = {\sum}^{r}_{i=1} m_i Y_i$.
    We let $q = {\rm max}\{q_1, \ldots , q_r\}$.
We can assume (after a permutation) that $q = q_1$. We let
  $D^o_{\omega} = \stackrel{r}{\underset{i =1}\sum} s_i Y_i$ and
 $D^\dagger_\omega = \stackrel{r}{\underset{i =1}\sum} (q_1m_i + s_i) Y_i =
q_1 \sX_s + D^o_{\omega}$. We then have that
$D^\dagger_\omega$ is $(\omega,1)$-admissible and $D^o_{\omega} \in \Phi$.
In particular, $\omega \in \Fil_{D^\dagger_\omega} H^2(X)$.
We let $D^{\heartsuit}_\omega = D^\dagger_\omega - Y_1$.
We denote the image of $\omega$ in  $\frac{\Fil_{D^\dagger_\omega} H^2(X)}{\Fil_{D^{\heartsuit}_\omega} H^2(X)}$ also by
$\ov{\omega}$.
 We now divide the proof into several cases and subcases.

\vskip.2cm

     {\bf{Case~1:}} Suppose that $q_1 \ge 1$.

 In this case, we have $n_1 \ge 1$.
  In particular, $\omega \notin \Fil_{D^{\heartsuit}_\omega} H^2(X)$
  (as $\Sw_{Y_1}(\omega) > n_1 -1 \ge 0$). In particular, 
  $\ov{\omega} \in \frac{\Fil_{D^\dagger_\omega} H^2(X)}{\Fil_{D^{\heartsuit}_\omega}H^2(X)}$
  is not zero. 

\vskip.2cm

{\bf{Subcase~1:}} Assume in Case~1 that $\omega$ is of type I at $Y_1$.

  In this case,  $\ov{\omega}$ does not die under the composite map
  (cf. \lemref{lem:Type-I-global-0})
  \[
  \frac{\Fil_{D^\dagger_\omega} H^2(X)}{\Fil_{D^{\heartsuit}_\omega} H^2(X)} \xrightarrow{\Rsw}
  H^0_\zar(Y_1, \Omega^2_{\sX}(\log Y)(D^\dagger_\omega) \otimes_{\sO_{\sX}} \sO_{Y_1})
  \xrightarrow{\nu_1} H^0_\zar(Y_1, \Omega^1_{Y_1}(\log F_1)(D^\dagger_\omega)).
  \]

We now look at the diagram
\begin{equation}\label{eqn:SC-change-6-1}
  \xymatrix@C1.2pc{
    H^0_\zar(Y_1, \Omega^1_{Y_1}(\log F_1)(D^\dagger_\omega))
    \ar[r]^-{\theta_{Y_1}}_-{\cong} \ar[d] &
    H^0_\zar(Y_1, \Omega^1_{Y_1}(\log F_1)(D^o_{\omega})) \ar[d] \\
    H^0_\zar(Y'_1, \Omega^1_{Y'_1}(\log F'_{1})(D^\dagger_\omega))
    \ar[r]^-{\theta_{Y'_1}}_-{\cong}  &
    H^0_\zar(Y'_1, \Omega^1_{Y'_1}(\log F'_1)(D^o_{\omega})),}
\end{equation}
where $Y'_1=\sX'\times_{\sX} Y_1$ and the horizontal arrows are induced by the canonical isomorphism
$\theta_{\sX} \colon \sO_{\sX} \xrightarrow{\cong} \sO_{\sX}(q_1\sX_s)$ which sends
the identity element to $\pi^{-q_1}$. It is then clear that this diagram is
commutative and its horizontal arrows are bijective.
As the right vertical arrow is injective by \corref{cor:SC-change-4},
it follows that the left vertical arrow is also injective. It then follows from \lemref{lem:Type-I-global-0}(2) and \corref{cor:RSW-gen-1} that $\ov{\omega}$ does not vanish in $\frac{\Fil_{D'_\omega} H^2(X')}{\Fil_{D'^{\heartsuit}_\omega} H^2(X')}$, where $D'_\omega = D^\dagger_\omega|_{\sX'}$ and $D'^{\heartsuit}_\omega = D'_\omega - Y'_1$ (cf. the proof of \lemref{lem:SC-change}).

Since $\Fil_0 H^2(X') \subset \Fil_{D'^{\heartsuit}_\omega} H^2(X')$
(note that $D'^{\heartsuit}_\omega$ is effective on $\sX'$), it follows that
  ${\omega}|_{X'}$ does not die in $\frac{\Fil_{D'_\omega} H^2(X')}{\Fil_0H^2(X')}$.
  In particular, it does not die in $\frac{H^2(X')}{\Fil_0H^2(X')}$.
Equivalently, $\chi|_{X'} \notin \Fil_0 \Br(X')$.

\vskip.2cm

{\bf{Subcase~2:}} Assume in Case~1 that $\omega$ is of type II at $Y_1$ and
$d_{\sX} \ge 4$.

In this case, $\Rsw(\ov{\omega})$ lies in
$H^0_\zar(Y_1, \Omega^2_{Y_1}(\log F_1)(D^\dagger_\omega))
\subset
H^0_\zar(Y_1, \Omega^2_{\sX}(\log Y)(D^\dagger_\omega) \otimes_{\sO_{\sX}} \sO_{Y_1})$
  (cf. \lemref{lem:Type-I-global-0}). 
 The same argument as in Subcase~1 shows that the map
  $H^0_\zar(Y_1, \Omega^2_{Y_1}(\log F_1)(D^\dagger_\omega)) \to
 H^0_\zar(Y'_1, \Omega^2_{Y'_1}(\log F'_{1})(D'_\omega))$ is injective. Consequently, ${\omega}|_{X'}$ does not die in
$\frac{\Fil_{D'_\omega} H^2(X')}{\Fil_{D'^{\heartsuit}_\omega} H^2(X')}$. As in Subcase~1,
this implies that  $\chi|_{X'} \notin \Fil_0 \Br(X')$. 

 \vskip.2cm

{\bf{Subcase~3:}} Assume in Case~1 that $\omega$ is of type II at $Y_1$ and
 $d_\sX = 3$.
  
In this case, we have $n_1 \ge 2$ by \cite[Thm.~3.2(3)]{Kato-89} and
  $\Rsw(\ov{\omega})$ lies in the subgroup
  $H^0_\zar(Y_1, \Omega^2_{Y_1}(\log F_1)(D^\dagger_\omega))$  of
  $H^0_\zar(Y_1, \Omega^2_{\sX}(\log Y)(D^\dagger_\omega) \otimes_{\sO_{\sX}} \sO_{Y_1})$,
  as in Subcase~2. In particular, $\Rsw(\ov{\omega})$ defines a nonzero element of
  $H^0_\zar(Y_1, \Omega^2_{Y_1}(\log F_1)(D^o_\omega))$ via the isomorphism
  $\theta_{Y_1} \colon H^0_\zar(Y_1, \Omega^2_{Y_1}(\log F_1)(D^\dagger_\omega))
  \xrightarrow{\cong} H^0_\zar(Y_1, \Omega^2_{Y_1}(\log F_1)(D^o_\omega))$, induced by
  $\theta_{\sX}$.

Using the commutative diagram
  \begin{equation}\label{eqn:SC-change-6-4}
  \xymatrix@C.8pc{
    H^0_\zar(Y_1, \Omega^2_{Y_1}(\log F_1)(D^\dagger_\omega)) \ar[r]
    \ar[d]_-{\theta_{Y_1}} &
    \Omega^2_{Y_1}(\log F_1)(D^\dagger_\omega) \otimes_{\sO_{Y_1}} k(x_1)
    \ar[d]^-{\theta_{Y_1}} \\
    H^0_\zar(Y_1, \Omega^2_{Y_1}(\log F_1)(D^o_\omega)) \ar[r] &
    \Omega^2_{Y_1}(\log F_1)(D^o_\omega) \otimes_{\sO_{Y_1}} k(x_1)}
  \end{equation}
  (where the horizontal arrows are the canonical restrictions)
  and ~\eqref{eqn:SC-change-5-1}, it follows that the image of $\Rsw(\ov{\omega})$
in $\Omega^2_{Y_1}(\log F_1)(D^\dagger_\omega) \otimes_{\sO_{Y_1}} k(x_1)$ is not zero.
We now apply \lemref{lem:SC-change-8} to conclude that
$\omega|_{Z}$ does not die in $\frac{H^2(Z)}{\Fil_{0} H^2(Z)}$ for
some $Z \in \{X_1, W_1\}$. Equivalently,  $\chi|_{Z}$ does not lie in
$\Fil_0 \Br(Z)$.

\vskip.2cm

{\bf{Case~2:}} Suppose that $q_1 = 0$.
In this case, we have $n_i=s_i$  for all $i \in J_r$. Since
$\omega \notin \Fil_{0} H^2(X)$, we must have $n_i \ge 1$ for some $i \in J_r$.
We may assume that $n_1 \ge 1$ after a permutation. Now, the proof is identical
to the that of Case~1, the only difference being that we take
$\theta_\sX$ to be the identity map of $\sO_\sX$. This completes the proof of the
lemma.
\end{proof}

We let $\wt{\Br}(X) := \frac{\Br(X)}{\Br(\sX) + \Br_0(X)} =
\frac{\Br(X)}{\Fil_{-1} \Br(X)}$ (cf. ~\eqref{eqn:Fil-Br-spl}).
We shall use this notation for the remainder of this paper.
The main result of \S~\ref{sec:BMP} is the following.

\begin{thm}\label{thm:SC-change-7}
  There are admissible hypersurface sections $\sX', \{\sX_i, \sW_i\}_{i \in J_r}$
  of $\sX$ such that the restriction map
  \begin{equation}\label{eqn:SC-change-7-0}
   \wt{\Br}(X) \to \
    \wt{\Br}(X') \bigoplus
    \left(\stackrel{r}{\underset{i =1}\bigoplus}
    \wt{\Br}(X_i)\right) \bigoplus
    \left(\stackrel{r}{\underset{i =1}\bigoplus} \wt{\Br}(W_i)\right)
  \end{equation}
  is injective.
  \end{thm}
\begin{proof}
We let
  \[
    A = \frac{\Fil_{0} \Br(X')}{\Fil_{-1} \Br(X')} \bigoplus
    \left(\stackrel{r}{\underset{i =1}\bigoplus}
    \frac{\Fil_{0} \Br(X_i)}{\Fil_{-1} \Br(X_i)}\right) \bigoplus
    \left(\stackrel{r}{\underset{i =1}\bigoplus}
    \frac{\Fil_{0} \Br(W_i)}{\Fil_{-1} \Br(W_i)}\right); 
    \]
    \[
B = \wt{\Br}(X') \bigoplus
    \left(\stackrel{r}{\underset{i =1}\bigoplus}
    \wt{\Br}(X_i)\right) \bigoplus
    \left(\stackrel{r}{\underset{i =1}\bigoplus} \wt{\Br}(W_i)\right);
    \ \ \mbox{and}
    \]
    \[
  C = \frac{\Br(X')}{\Fil_{0} \Br(X')} \bigoplus
    \left(\stackrel{r}{\underset{i =1}\bigoplus}
    \frac{\Br(X_i)}{\Fil_{0} \Br(X_i)}\right) \bigoplus
    \left(\stackrel{r}{\underset{i =1}\bigoplus}
    \frac{\Br(W_i)}{\Fil_{0} \Br(W_i)}\right).
    \]
    
We now look at the commutative diagram 
    \begin{equation}\label{eqn:SC-change-7-1}
      \xymatrix@C1pc{
        0 \ar[r] & \frac{\Fil_0 \Br(X)}{\Fil_{-1} \Br(X)} \ar[d] \ar[r] &
        \wt{\Br}(X)  \ar[r] \ar[d] & 
        \frac{\Br(X)}{\Fil_{0} \Br(X)} \ar[r] \ar[d] & 0 \\
        0 \ar[r] & A \ar[r] & B \ar[r] & C \ar[r] & 0,}
    \end{equation}
    where the vertical arrows are the restriction maps
    (cf. \propref{prop:Fil-functorial}).
    The left vertical arrow is injective by \lemref{lem:SC-change-5} while
    the right vertical arrow is injective by \lemref{lem:SC-change-6}.
    It follows that the middle vertical arrow is injective.
\end{proof}

We record the following, which is clear from \thmref{thm:SC-change-7}
using induction on $d_{\sX}$.

\begin{cor}\label{cor:SC-change-9}
  There are admissible relative curves $\sC_1, \ldots , \sC_n$
  inside $\sX$ such that the restriction map
 $\wt{\Br}(X) \to \ \stackrel{n}{\underset{i =1}\bigoplus}\wt{\Br}(C_i)$
is injective.
  \end{cor}

\section{Brauer--Manin pairing II}\label{sec:BMP-2}
In this section, we continue to work in the setting of \S~\ref{sec:BMP} and
complete the proof of \thmref{thm:Main-3}. We then prove Theorems~\ref{thm:Main-2}
and~\ref{thm:Main-6}. For an abelian group $A$, we write 
$A^\star = \Hom(A,  {\Q}/{\Z})$. For a topological abelian group $A$, we let
$A^\vee = \Hom_\cont(A, {\Q}/{\Z})$, where ${\Q}/{\Z}$ has the discrete topology.

\subsection{Extension of a theorem of Saito--Sato}\label{sec:M3-prf}
In this subsection, we state and prove our main result concerning the
Brauer--Manin pairing. The analogous result over
characteristic zero local fields was conjectured by Colliot-Th{\'e}l{\`e}ne
\cite[Conj.~1.4]{CT-Bordeaux}, and proven by Colliot-Th{\'e}l{\`e}ne--Saito
\cite{CTSaito} (prime-to-$p$ part) and Saito--Sato \cite{Saito-Sato-ENS}
(in general).

\begin{thm}\label{thm:SS-char-p}
  Let $R$ be a complete discrete valuation ring of characteristic $p$ with finite
  residue field and let $\sX$ be a connected and projective semistable $R$-scheme
  with generic fiber $X$.  
  Then the Brauer--Manin pairing for $X$ induces an injective homomorphism
  $\frac{\Br(X)}{\Br(\sX)} \to \Hom(\CH_0(X), {\Q}/{\Z})$ and a surjective
  homomorphism
  $A_0(X) \to \wt{\Br}(X)^\star$.
  \end{thm}
\begin{proof}
  We let $k$ (resp. $\F$) denote the quotient (resp. residue) field of $R$.
  Throughout this proof, we shall follow the setting and notation of \S~\ref{sec:MBP*}.

   To show that the map $\frac{\Br(X)}{\Br(\sX)} \to \Hom(\CH_0(X), {\Q}/{\Z})$ is injective, we let $\sA \in \Br(X)$ be such that $\<\sA, \alpha\> = 0$ for every $\alpha \in \CH_0(X)$. This implies in particular that $\ev_{\sA}(P) = 0$ for every $P \in X^o$. Equivalently, $\sA \in \Ev_{-2} \Br(X)$. We conclude from \cite[Thm.~1.1(4)]{KM-2} that $\sA \in \Br(\sX)$. This proves the desired injectivity, and hence the first claim of the theorem.

   To prove the surjectivity of the map $A_0(X) \to \wt{\Br}(X)^\star$, we first
   assume that $X$ is geometrically integral over $k$, and prove by induction on
   $d_{\sX} = \dim(\sX)$. The case $d_{\sX} = 2$ follows from \cite[Thm.~9.2]{Saito-Invent}. To prove the general case, we choose admissible hypersurface sections $\{\sX', \sX_i, \sW_i\}_{i \in J_r}$ of $\sX$ as in \thmref{thm:SC-change-7} and look at the diagram

\begin{equation}\label{eqn:SS-char-p-2}
  \xymatrix@C1pc{
    A_0(X') \bigoplus \left(\stackrel{r}{\underset{i =1}\bigoplus} A_0(X_i)\right)
    \bigoplus \left(\stackrel{r}{\underset{i =1}\bigoplus}
    A_0(W_i)\right) \ar[r] \ar[d] & A_0(X) \ar[d] \\
   \wt{\Br}(X')^\star \bigoplus
   \left(\stackrel{r}{\underset{i =1}\bigoplus}
    \wt{\Br}(X_i)\right)^\star \bigoplus
    \left(\stackrel{r}{\underset{i =1}\bigoplus}
    \wt{\Br}(W_i)\right)^\star \ar[r] & \wt{\Br}(X)^\star.}
\end{equation}
The top horizontal arrow is the sum of the push-forward
maps and the bottom horizontal arrow is the sum of the duals of the pull-back maps.

The above diagram is commutative by the functoriality of Brauer--Manin pairing with respect to proper maps. The left vertical arrow of this diagram is surjective by induction on $d_\sX$ since taking the discrete dual commutes with finite direct sums. The bottom horizontal arrow is surjective by \thmref{thm:SC-change-7}. A diagram chase shows that the right vertical arrow is surjective.

Now we consider the case when $X$ is not geometrically integral over $k$. We shall reduce the proof of the theorem to the case when $X$ is geometrically integral over $k$. To do this, we use the Stein factorization theorem which tells us that the structure map $f \colon \sX \to S$ has a canonical factorization $\sX \xrightarrow{f'} \Spec(A) \xrightarrow{g} S$, where $A = H^0_\zar(\sX, \sO_\sX)$ and $f'$ has geometrically connected fibers. Since $S$ is excellent, $\sX$ is integral and normal,
and $f$ is projective and flat, it follows that $\sO_k \to A$ is a finite local ring homomorphism of henselian discrete valuation rings.
We let $k' = Q(A)$ so that $A = \sO_{k'}$.
We next note that if $\pi'$ is a uniformizer of
$k'$, then $\pi = \pi'^e$, where $e = e({k'}/k)$ is the ramification index of
the field extension ${k'}/k$. This implies that the generic
fiber (resp. reduced special fiber) of $f$ coincides with the
generic fiber (resp. reduced special fiber) of $f'$.

Using the flat base change property
for the Zariski cohomology of the structure sheaves, we get
that $H^0_\zar(X, \sO_X) = k'$. In other words, $X \to \Spec(k')$ is the Stein
factorization of $X \to \Spec(k)$.
We finally note that as $X$ is a smooth $k$-scheme,
it is geometrically reduced over $k$. This forces ${k'}/k$ to be a finite separable
field extension (cf. \cite[Tag~0366]{SP}) and $X/{k'}$ to be smooth (since
this is an irreducible component of $X_{k'}$ which is smooth over $k'$).
Since $X$ is geometrically connected over $k'$, it is actually geometrically
integral over $k'$. Putting everything together and letting
$S' = \Spec(\sO_{k'})$, we deduce that $\sO_{k'}$ is complete, $\sX$ is a semistable
$S'$-scheme with geometrically integral generic fiber $X$ and geometrically
connected reduced special fiber $Y$. 

To prove the second claim of the theorem, we let
$A'_0(X) = \Ker(f'_* \colon \CH_0(X) \to \CH_0(k'))$ and
look at the diagram
\begin{equation}\label{eqn:SS-char-p-0}
  \xymatrix@C1.2pc{
    A'_0(X) \ar[r] \ar[d]_-{g_*}^-{\cong} &
    \left(\frac{\Br(X)}{\Br(\sX) + \Br'_0(X)}\right)^\star
    \ar[d]^-{(g^*)^\vee}
    \\
    A_0(X) \ar[r] & \wt{\Br}(X)^\star,}
\end{equation}
where $\Br'_0(X)$ is the image of the pull-back map $\Br(k') \to \Br(X)$.
One checks easily that the left vertical arrow is actually the identity map
of $A_0(X)$.

The diagram ~\eqref{eqn:SS-char-p-0} is commutative by the functoriality of the
Brauer--Manin pairing with
respect to proper maps. Since the theorem holds for $f'$, the top horizontal
arrow in this diagram is surjective. To show that the same holds for $f$, it
remains to show that the right vertical arrow is surjective. We shall show
that this is in fact bijective.

Indeed, in the commutative diagram 
\begin{equation}\label{eqn:SS-char-p-1}
  \xymatrix@C1.2pc{
    \Br(\sX) + \Br(k) \ar[r] \ar[d]_-{g^*} & \Br(X) \ar[r] \ar[d]^-{\id} &
     \wt{\Br}(X) \ar[d]^-{g^*} \ar[r] & 0 \\
    \Br(\sX) + \Br(k') \ar[r] & \Br(X) \ar[r] &
    \frac{\Br(X)}{\Br(\sX) + \Br'_0(X)} \ar[r] & 0}
\end{equation}
with exact rows, $g^* \colon\Br(k) \to \Br(k')$ is identified with the
map ${\Q}/{\Z} \xrightarrow{[k':k]} {\Q}/{\Z}$. In
 particular, it is surjective. It follows that the
 left vertical arrow in ~\eqref{eqn:SS-char-p-1} is surjective.
 A diagram chase shows that the right vertical
arrow is bijective. This completes the proof of the theorem.
\end{proof}

The following is clear from \thmref{thm:SS-char-p}.

\begin{cor}\label{cor:SS-char-p-3}
  If $X$ is an in \thmref{thm:SS-char-p}, then the Brauer--Manin pairing for $X$
  induces an injective homomorphism $\wt{\Br}(X) \to \Hom(A_0(X), {\Q}/{\Z})$,
  and an exact sequence
  \[
  \CH_0(X) \to \Hom\left(\frac{\Br(X)}{\Br(\sX)}, {\Q}/{\Z}\right) \to
     {\wh{\Z}}/{\Z} \to 0.
     \]
    \end{cor}

\vskip .2cm

\subsection{Application to the structure of $\wt{\Br}(X)$}
\label{sec:Br-Structure}
In the course of proving \thmref{thm:SS-char-p}, we have established 
the following result. The analogous result over characteristic zero local fields
was
proven by Colliot-Th{\'e}l{\`e}ne--Saito \cite{CTSaito} (prime-to-$p$ case) and
Saito--Sato \cite{Saito-Sato-ENS} (general case).

\begin{thm}\label{thm}\label{thm:SS-char-p-fin}
  Let $X$ be as in \thmref{thm:SS-char-p}. There is an inclusion of abelian groups
  \begin{equation}\label{eqn:SS-char-p-fin-0}
    \wt{\Br}(X) \inj \left(\stackrel{\infty}{\underset{i =1}\bigoplus}
       {\Q_p}/{\Z_p}\right) \bigoplus T,
  \end{equation}
  where $T$ is finite. In particular, one has the following.
  \begin{enumerate}
 \item
    $\wt{\Br}(X)\{p'\}$ is finite.
  \item
    $\wt{\Br}(X) \otimes_\Z {\Z}/n$ is finite for every
    integer $n$ prime to $p$.
    \end{enumerate}
\end{thm}

\begin{proof}
To prove ~\eqref{eqn:SS-char-p-fin-0}, we let $\sX \xrightarrow{f'} S' \to S$ be
  the Stein factorization of
  $\sX \xrightarrow{f} S$ as in the proof of \thmref{thm:SS-char-p}. We showed in
  the proof of the theorem that
  the canonical map $\wt{\Br}(X) \to
  \frac{\Br(X)}{\Br(\sX) + \Br'_0(X)}$ is bijective if we let
  $\Br'_0(X)$ be the image of the map $\Br(k') \to \Br(X)$. We can therefore assume
  that $X$ is geometrically integral over $k$.
  We shall now prove ~\eqref{eqn:SS-char-p-fin-0} by first considering
  a special case.

  Suppose that $\dim(X) = 1$. In this case,
  we have an inclusion $A_0(X) \inj J_X(k)$, and hence a
  surjection $J_X(k)^\vee  \surj A_0(X)^\vee$
  by the Pontryagin duality. 
  By \cite[Thm.~21]{Clark-Lacy} and \cite[Prop.~4.9]{Folland}, one has
  either $J_X(k)^\vee = 0$ or 
  $J_X(k)^\vee \cong \left(\stackrel{\infty}{\underset{i =1}\bigoplus}
  {\Q_p}/{\Z_p}\right) \bigoplus T'$, where $T'$ is finite.
  Combining this with \cite[Thm.~23.1]{Fuchs}, we get  $A_0(X)^\vee \inj
  \left(\stackrel{\infty}{\underset{i =1}\bigoplus} {\Q_p}/{\Z_p}\right)
  \bigoplus T$, where $T$ is finite. 
  We now apply \thmref{thm:SS-char-p} to conclude  the proof of
  ~\eqref{eqn:SS-char-p-fin-0} when $\dim(X) = 1$.  The general case
follows by \corref{cor:SC-change-9}.

Item (1) of the second part of the theorem follows directly from
~\eqref{eqn:SS-char-p-fin-0}.
To prove item (2), we let $A(X) = \left(\stackrel{\infty}{\underset{i =1}\bigoplus}
{\Q_p}/{\Z_p}\right) \bigoplus T$ and consider the exact sequence
\begin{equation}\label{eqn:SS-char-p-fin-4}
  0 \to \wt{\Br}(X) \to A(X) \xrightarrow{\alpha} B(X) \to 0.
\end{equation}
It follows from \cite[Thm.~23.1]{Fuchs} that $B(X) \cong T_1 \bigoplus T_2$,
where
$T_1 = \alpha \left(\stackrel{\infty}{\underset{i =1}\bigoplus} {\Q_p}/{\Z_p}\right)$
has the form $\stackrel{N}{\underset{i =1}\bigoplus} {\Q_p}/{\Z_p}$ with
$0 \le N \le \infty$ and $T_2$ is a finite group. For any integer $n \ge 1$
prime to $p$, we now consider the exact sequence
\begin{equation}\label{eqn:SS-char-p-fin-5}
  A(X)[n] \xrightarrow{\alpha} B(X)[n] \to {\wt{\Br}(X)}/n \to {A(X)}/n \to
  {B(X)}/n \to 0.
  \end{equation}
Since $\coker(\alpha)$ and ${A(X)}/n$ are finite, we are done.
\end{proof}

\begin{remk}\label{remk:SS-char-p-fin-6}
  The proof of \thmref{thm:SS-char-p-fin} shows that ~\eqref{eqn:SS-char-p-fin-0}
  is a bijection when $X$ is a curve of positive genus. It follows that item (1) of
  the theorem fails for the $p$-primary torsion subgroup. We however expect
  that item (2) holds for every $n \in \N$.
\end{remk}

\vskip.2cm

\begin{exm}\label{exm:Trivial-Br-p}
  Using \cite[Exm.~4.3]{Lazda-Skorobogatov}, one can show that the inclusion of
  abelian groups given in ~\eqref{eqn:SS-char-p-fin-0} may not be a bijection if
  $\dim(X) \ge 2$. To see this, we let $\F$ be a finite field of
  characteristic $p \neq 2$ and let $Y$ be a Kummer surface over $\F$
  described in \cite[Exm.~4.3 (iii)]{Lazda-Skorobogatov}. We let
  $k = \F((\pi))$ and let $\sX = Y \times_{\Spec(\F)} S$, where $S = \Spec(\sO_k)$.
  Then $\sX$ is a smooth projective $S$-scheme of relative dimension two whose
  fibers are geometrically integral. We let $X$ denote the generic fiber of $\sX$.

  We let $\ov{k}$ be an
  algebraic closure of $k$ and let $k_s \subset \ov{k}$ be the separable
  closure of $k$ inside $\ov{k}$. It follows from
  \cite[Prop.~4.2]{Lazda-Skorobogatov} and \cite[Thm.~5.2.5 (ii)]{CTS}
  that $\Br(X^s)\{p\} = 0$.
  In particular, $\Br_1(X) := \Ker\left(\Br(X) \to \Br(X^s)\right)$ has the
  property that $\Br_1(X)\{p\} = \Br(X)\{p\}$. In particular,
  \propref{prop:CTS-Trans*} implies that
  $\wt{\Br}(X)\{p\} = \frac{\Br(X)\{p\}}{(\Br_0(X) + \Br(\sX))\{p\}} = 0$.
  By \thmref{thm:SS-char-p-fin}, we conclude that $\wt{\Br}(X)$ is a finite
  $p$-torsion-free group.
  \end{exm}

\vskip.2cm

In light of \thmref{thm:SS-char-p-fin} and Example~\ref{exm:Trivial-Br-p},
we pose the following question.

\begin{ques}\label{ques:Br-inf}
  Let $X$ be as in \thmref{thm:SS-char-p}. Suppose that $H^1_\zar(X, \sO_X) \neq 0$.
  Is it true that $\wt{\Br}(X) \cong
  \left(\stackrel{\infty}{\underset{i =1}\bigoplus} {\Q_p}/{\Z_p}\right)
  \bigoplus T$ for some finite group $T$?
  \end{ques}

\vskip.2cm

\begin{prop}\label{prop:CTS-Trans*}
  Let $X$ be as in \thmref{thm:SS-char-p}. Assume that the reduced special fiber $Y$ is smooth and geometrically connected over $\F$, $H^1_\zar(X, \sO_X) = 0$
  and $\NS(\ov{X})$ is torsion-free. Then we have
  $\Br_1(X) \subset \Fil_{-1}\Br(X)$.
\end{prop}
\begin{proof}
Since $\NS(X^s) \subset \NS(\ov{X})$, we see that $\NS(X^s)$ is torsion-free.
In this case, the proof of \cite[Lem.~2,2, Prop.~2.3]{CTS-Trans} carries over verbatim
in positive characteristic to show that the natural inclusion
$\Br^{\nr}_1(X) := \Ker\left(\Br(X) \to \Br(X^{\nr})\right) \inj \Br_1(X)$
is an isomorphism,
where $X^{\nr}$ is the base change of $X$ by the maximal unramified extension
$k_{\nr} \subset k_s$ of $k$. It remains to show that
$\Br^{\nr}_1(X) \subset \Fil_{-1}\Br(X)$. This can be proven by
mimicking the proof of \cite[Lem.~2.2]{CTS-Trans}. Alternatively, one
can argue as follows.

If $\chi \in \Br^{\nr}_1(X)$, then \thmref{thm:RSW-gen}
implies that $\chi \in \Fil_0 \Br(X)$. Meanwhile, it follows from
the definition of $\Fil_{-1}\Br(X)$, \propref{prop:Kato-Br-0} and the exact sequence
\begin{equation}\label{eqn::K-Ev-8-0}
    0 \to H^1_\et(\F) \to H^1_\et(Y) \to
    H^1_\et(\ov Y),
  \end{equation}
(obtained from the Hochschild–Serre spectral sequence) that $\Br^{\nr}_1(X) \bigcap \Fil_0 \Br(X)\subset \Fil_{-1}\Br(X)$. Here, $\ov{Y}$ denote the base change of $Y$ to an algebraic closure of ${\F}$. This completes the proof.
\end{proof}

\vskip.2cm

\subsection{Application to the index of $X$}\label{sec:Index-Structure}
We record another application of \thmref{thm:SS-char-p}.
  Let $\sX$ be as in \thmref{thm:SS-char-p}. Let
  $\sX_s = {\sum}^r_{i=1} e_iY_i \in \Div(\sX)$. For each $i \in J_r$, we let
  $f_i = [\F_i:\F]$, where $\F_i$ is the algebraic closure of $\F$ in $k(Y_i)$.
We consider the following numbers. \\
(1) $I_{\Br}$ is the order of $\Ker\left(\Br(k) \to \frac{\Br(X)}{\Br(\sX)}\right)$.
\\
(2) $I_X$ is the index of $X$ as a $k$-scheme, i.e., it is the g.c.d. of the
degrees of the closed points of $X$. \\
(3) $I_0$ is the g.c.d. of the $e_if_i$. \\
The following is a special case of the
more general result \cite[Thm.~5.4.1]{Saito-Sato-ENS}.\footnote[1]{Saito--Sato
  prove the result in characteristic zero but we believe that their
proof remains valid in positive characteristic.}

\begin{cor}\label{cor:Index-degree}
One has $I_{\Br} = I_X = I_0$.
\end{cor}
\begin{proof}
  With \propref{prop:Kato-Br-0} and \thmref{thm:SS-char-p} in hand, the proof of
  the prime-to-$p$ part of the corollary, established by
  Colliot-Th{\'e}l{\`e}ne--Saito in characteristic zero
  (cf. \cite[Thm.~3.1]{CTSaito}), carries over verbatim.
  \end{proof}

\subsection{Extension of two theorems of Ieronymou}\label{M2-prf}
Let $k$ be an hdvf of characteristic $p$ with the finite residue field $\F$
and the excellent ring of integers $\sO_k$. We let $S = \Spec(\sO_k)$ and
let $\sX$ be a smooth and projective $S$-scheme of absolute dimension $d_\sX \ge 1$.
We let $X$ (resp. $Y$) denote the generic (resp. special) fiber of $\sX$.
In this subsection, we shall extend two theorems of Ieronymou \cite{Ieronymou}
from characteristic zero to positive characteristic.
We refer the reader to \cite[Defn.~1]{Kollar-Szabo} for the definition of a
separably rationally connected (SRC) variety over a field.
The following is an application of Theorem~\ref{thm:Main-3}.
In characteristic zero, this was proven by Ieronymou (cf. \cite[Thm.~A]{Ieronymou}).

\begin{thm}\label{thm:Ier-0}
  Assume that the special fiber $Y$ is an SRC variety over $\F$. Then
we have $\Br(X) = {\Ev}_{-1} \Br(X)$. In particular, the evaluation
  map ${\ev}_{\sA} \colon X(k) \to {\Q}/{\Z}$ is constant for every $\sA \in \Br(X)$.
\end{thm}
\begin{proof}
  We can assume that $X$ is connected. Let $\wh{X}$ be the base change of $X$ by the
  completion map $\Spec(\wh{k}) \to \Spec(k)$, and let $w \colon \wh{X} \to X$
  denote the projection.
If $P \in X_{(0)}$, then $w^{-1}(P)$ is the unique point
$\wh{P} \in \wh{X}_{(0)}$ such that $k(\wh{P}) = \wh{k(P)} \cong
k(P) \otimes_k \wh{k}$. Furthermore, 
$\Spec(k(P)) \times_X \wh{X} = \Spec(k(\wh{P}))$ and
\begin{equation}\label{eqn:SS-char-p-fin-2}
 \ev_{\sA}(P) = \inv_{k(P)}(\sA|_{k(P)}) = \inv_{k(\wh{P})}(\sA|_{k(\wh{P})}) =
 \ev_{w^*(\sA)}(\wh{P}) \ \ \forall \ \sA \in \Br(X).
\end{equation}
Using this, we can assume that $k$ is complete.

In the latter case, it follows from \cite[Thm.~5]{Kollar-Szabo} and
  \thmref{thm:Main-3} that $\Br(X) = \Fil_{-1} \Br(X)$. We now apply
  \cite[Lem.~7.11]{KM-2} to conclude that $\Br(X) = {\Ev}_{-1} \Br(X)$, which
implies the theorem.
  \end{proof}

Recall that a smooth projective geometrically integral surface over a field
$K$ is called an Enriques surface if its base change to $\ov{K}$ is an
Enriques surface over $\ov{K}$ in the sense of \cite[Defn.~1.1.6]{CDL}.
The following result was proven by Ieronymou (cf. \cite[Prop.~11]{Ieronymou})
in characteristic zero. Although the proof does not directly invoke
\thmref{thm:SS-char-p}, it relies on similar techniques (in particular,
the main result of \cite{KM-2}).

\begin{thm}\label{thm:Ier-1}
  Suppose that $\sX$ is a smooth and projective $S$-scheme whose generic fiber $X$
  is an Enriques surface over $k$. Let $\sA \in \Br(X)$ have odd order. Then the
  evaluation map ${\ev}_{\sA} \colon X(k) \to {\Q}/{\Z}$ is constant.
\end{thm}
\begin{proof}
 It suffices to show that $\sA \in {\Ev}_{-1} \Br(X)$.
  Let $\ov{Y}$ denote the base change of $Y$ to an algebraic closure of ${\F}$.
  Then $\ov{Y}$ is a Enriques surface over $\ov{\F}$ by \cite[Cor.~1.2.11]{CDL}.
  In particular, $Y$ is geometrically integral.
  Suppose first that $p =2$. Then our assumption implies that all refined
  Swan conductors of $\sA$ are zero because their targets are $\F$-vector spaces
  (cf. \corref{cor:RSW-gen-1}). It follows by \thmref{thm:RSW-gen}
  that $\sA \in \Fil_0 \Br(X)$.
  Since $\partial_X \colon \frac{\Fil_0 \Br(X)}{\Fil_{-1} \Br(X)}
  \to H^1_\et(\ov{Y})$ is injective  and
  $\Fil_{-1} \Br(X) = {\Ev}_{-1} \Br(X)$ by \eqref{eqn::K-Ev-8-0} and \cite[Thm.~1.1(3)]{KM-2},
  it suffices to show that $\partial_X(\sA) = 0$.
  But this follows from \cite[Cor.~1.4.5, ~1.3.7]{CDL}, which together
  imply that $H^1_\et(\ov{Y})$ is either trivial or a
  group of order two.

If $p \neq 2$, we have
  $H^0_\zar(Y, \Omega^i_Y(nY)) = 0$ for $i \in J_2$ and $n \in \N_0$ by
  \cite[Thm.~1.1.8, Cor.~1.4.5]{CDL}. Hence, all refined
  Swan conductors of $\sA$ are zero (cf. \lemref{lem:Type-I-global-0}(1)).  
  It follows from \thmref{thm:RSW-gen} that $\sA \in \Fil_0 \Br(X)$. Since
  $H^1_\et(\ov{Y}) \cong {\Z}/2$ by
  Cor.~1.4.5 of op. cit., we conclude, as above, that $\sA \in {\Ev}_{-1} \Br(X)$.
  \end{proof}

\section{Albanese cokernel in positive characteristic}\label{sec:Kai}
As we mentioned in \S~\ref{sec:Intro}, the Albanese map for smooth projective
varieties over a field may not be surjective, and describing its
cokernel is, in general, a difficult problem.
In this section and the next, we apply \thmref{thm:Main-3} to
study this problem for higher-dimensional smooth
projective varieties over local fields of positive characteristic. 
In characteristic zero, this problem was solved by Lichtenbaum \cite{Lichtenbaum}
for curves, and by Kai \cite{Kai} in higher dimensions under the
smoothness condition on the Picard schemes of a smooth model of the given
variety (note that this condition is automatic for curves).
For curves in positive characteristic, this was solved by Saito
\cite{Saito-Invent}.

Our setting for Sections~\ref{sec:Kai} and ~\ref{sec:Kai-2} is the following.
We fix a complete discrete valuation field $k$ of characteristic $p$ with
the ring of integers $\sO_k$, uniformizer $\pi$ and finite residue field $\F$.
A choice of the uniformizer $\pi$ determines isomorphisms
$\F[[t]] \xrightarrow{\cong} \sO_k$ and $\F((t)) \xrightarrow{\cong} k$.
We let $S =\Spec(\sO_k)$ and $\eta = \Spec(k)$.
We fix a separable closure $k_s$ of $k$ and algebraic closure $\ov{\F}$ of $\F$.
We let $\sO_{k_s}$ denote the integral closure of $\sO_k$ in $k_s$. One knows
that $\sO_{k_s}$ is a one-dimensional
valuation ring with value group $\Q$ and residue field
$\ov{\F}$. We let $S_s = \Spec(\sO_{k_s})$ and let $\eta_s$ denote the generic
point of $S_s$. We let $\Sigma^s_k$ denote the set of isomorphism classes of finite
separable field extensions of $k$. We let $\Gamma$ denote the absolute Galois group
of $k$.

We let $\sX$ be a smooth projective connected
$S$-scheme of absolute dimension $d_\sX$ with the generic fiber $X$ and
special fiber $Y$. Let $j \colon X \inj \sX$ and
$\iota \colon Y \inj \sX$ denote the inclusions.
Let $\sX^s = \sX \times_S S_s, \ \ X^s = X \times_{\Spec(k)} \Spec(k_s)$ and
$\ov{Y} = Y \times_{\Spec(\F)} \Spec(\ov{\F})$.
It is then clear that $\sX^s$ is a smooth projective $S_s$-scheme with generic
fiber $X^s$ and special fiber $\ov{Y}$.  We let $j_s \colon X^s \inj \sX^s$ and
$\iota_s \colon \ov{Y} \inj \sX^s$ denote the inclusions.
We assume that $X$ is geometrically integral over $k$.

An easy application of the
Stein factorization implies that $\sX$ is integral and $Y$ is 
geometrically integral over $\F$. The same argument also shows that $\sX^s$ and
$\ov{Y}$ are integral. By \cite[Thm.~9.4.8]{Kleiman}, the Picard scheme
$\Picc(\sX)$ exists as an $S$-scheme which is separated and locally of finite type
over $S$. In particular, all local properties (e.g., smoothness)
of Noetherian $S$-schemes are defined for $\Picc(\sX)$.
 
The main result that we shall prove is the following.

\begin{thm}\label{thm:Kai-Main}
  Assume that $\Picc(\sX)$ is a smooth $S$-scheme. Then the cokernel of the
  Albanese map
  \[
  \alb_X \colon A_0(X) \to \Alb_X(k)
  \]
  is canonically Pontryagin dual to the cokernel of the canonical map
  \[
  \Pic({X}^s)^\Gamma \to \NS({X}^s)^\Gamma.
  \]
\end{thm}

An application of \thmref{thm:Kai-Main} (and its proof)
is the following finiteness result.
Over $p$-adic fields, finiteness of the Albanese cokernel was proven
unconditionally by Saito--Sujatha \cite{Saito-Sujatha}.
But their proof does not extend to positive characteristic.

\begin{cor}\label{cor:Kai-Main-0}
  Let $X$ be as in \thmref{thm:Kai-Main}. Then
  $\coker(\Pic({X}^s)^\Gamma \to \NS({X}^s)^\Gamma)$ and $\coker(\alb_X)$
  are finite $p$-groups.
  \end{cor}

We shall prove \thmref{thm:Kai-Main} in \S~\ref{sec:Kai-2}. In this section, we
establish the existence of the Albanese map $\alb_X$ in \thmref{thm:Kai-Main} and
prove several preliminary results. We also recall Milne's extension of Tate's
duality theorem for abelian varieties to local fields of positive characteristic
and establish some results concerning this duality theorem.

\subsection{Albanese map for Chow group of 0-cycles over imperfect fields}
\label{sec:Prelim-Kai-1}
We recall from \cite[p.~45-46]{Lang} that for any smooth projective variety
$Y$ over a field $F$, there exists an abelian variety $\Alb_Y$,
together with a morphism $\phi \colon Y \times_F Y \to
\Alb_Y$ having a universal property with respect to maps from $Y \times_F Y$ to
abelian varieties over $F$ (cf. \cite[\S~2.1]{Kai}). Using this universal property,
one obtains a group homomorphism $\phi_* \colon Z_0(Y)_0 \to \Alb_Y(F)$, where
$Z_0(Y)_0$ is the group of 0-cycles on $Y$ of degree zero.
$\Alb_Y$ is called the Albanese variety of $Y$.

If $F$ is a perfect field, it is known that $\phi_*$ induces a
map $\alb_Y \colon A_0(Y) \to \Alb_Y(F)$ (e.g., see \cite[\S~7, 8]{Kahn-Sujatha}
or \cite{Ramachandran}). But it is not clear (at least to the authors)
how to define such a map over imperfect fields (such as $k = \F((t))$).
In this subsection, we show that the map
$\alb_X$ in \thmref{thm:Kai-Main} indeed exists (cf. \propref{prop:Alb-8})
with expected functorial properties. 

For the remainder of \S~\ref{sec:Prelim-Kai-1}, we fix a field $K$
and a geometrically integral smooth projective variety $Y$ over $K$.
For a field extension ${K'}/K$, we let $S_{K'} = \Spec(K')$.
Let $A_Y = \coprod_{i \in \Z} \Alb^i_Y$  denote the Albanese scheme of $Y$ and let
 $\alb^1_Y \colon Y \to \Alb^1_Y \subset A_Y$ denote the universal Albanese map.
Recall from \cite[\S~2.1]{Kai} (see also \cite[\S~1]{vanHamel} and
\cite[\S~7, 8]{Kahn-Sujatha}) that $A_Y$ is a group scheme over $S_K$ which is
separated and locally of finite type. Furthermore, $\Alb^0_Y = \Alb_Y$ and $\Alb^1_Y$
is an $\Alb_Y$-torsor over $S_K$ such that $x \mapsto x - \alb^1_{Y_F}(x_0)$ defines
an isomorphism of $F$-schemes $\Alb^1_{Y_{F}} \xrightarrow{\cong} \Alb_{Y_F}$ if
$x_0 \in Y$ and $F = k(x_0)$.
 From the universal property of $\alb^1_Y$, it follows that $A_Y$ commutes with the
 base change of $Y$ by all algebraic field extensions of $K$
 (cf. \cite[Thm.~3.3]{Grothendieck} and \cite[Remark after Cor.~A.5]{Wittenberg}).

There exists a commutative diagram of $K$-schemes
\begin{equation}\label{eqn:Alb-0}
  \xymatrix@C1.8pc{
    Y^n \ar[r]^-{(\alb^1_Y)^n} \ar[d] & (\Alb_Y^1)^n \ar[d] \\
    S^n_K(Y) \ar[r]^-{\alb^n_Y} & \Alb^n_Y}
\end{equation}
for every $n \in \N$, where $S^n_K(-)$ denotes the $n$-th symmetric power functor on
$\Sch_K$, the left vertical arrow is the quotient map, and the right vertical arrow
is the summation map of $A_Y$ with respect to its addition operation.
There is a functorial morphism
of presheaves with transfer $\deg \colon A_Y \to \Z$ on $\Sch_K$ which sends
$\Alb^n_Y$ onto $n$ for all $n \in \Z$. This map is surjective whose kernel is
$\Alb_Y$.

As shown in \cite[\S~6, p.~81]{Suslin-Voevodsky} (see also \cite[\S~6.3]{Deligne}),
there exists a canonical
section $\sigma^{T'}_{T} \colon T \to S^d_T(T')$ of the projection map
$S^d_T(T') \to T$ of the $T$-scheme $S^d_T(T')$ associated to a morphism of
$K$-schemes $T' \to T$, which is finite and flat of constant degree $d$.
For $d \ge 1$, let $Y^d_{(0)}$ denote the set of closed points on $Y$ of degree
$d$ over $K$. Then the maps $\sigma^{x}_{S}$ for $x \in Y_{(0)}$ induce
a canonical map $\alpha^Y_d \colon Y^d_{(0)} \to S^d_K(Y)(K)$
(cf. \cite[\S~6, p.~81]{Suslin-Voevodsky}).
For $x \in Y^d_{(0)}$, we let
\begin{equation}\label{eqn:Alb-0-0}
  \alb_Y([x]) = \alb^d_Y(\alpha^Y_d(x)) \in \Alb^d_Y(K) \subset A_Y(K).
\end{equation}
Extending linearly, we get a homomorphism $\alb_Y \colon Z_0(Y) \to A_Y(K)$.

Suppose now that ${K'}/K$ is a finite field extension (ffe) and there is a
commutative diagram of $K$-schemes
 \begin{equation}\label{eqn:Alb-1}
   \xymatrix@C1pc{
     S_{K'} \ar[r]^-{\iota'} \ar[d]_-{\phi} & Y' \ar[d]^-{\phi_Y} \\
     S_K \ar[r]^-{\iota} & Y,}
 \end{equation}
 where $\iota'$ is a map of $K'$-schemes, $Y' = Y \times_{S_K, \phi} S_{K'}$ and
 $\phi_Y$ is the projection.

This gives rise to the diagram of corresponding Albanese group schemes
 and Albanese maps
 \begin{equation}\label{eqn:Alb-2-0}
   \xymatrix@C4pc{
     S_{K'} \ar[rr]^-{\iota'} \ar[dr]^->>>>{\alb^1_{{K'}}} \ar[dd]_-{\phi} & & Y'
     \ar[dd]^->>>>>{\phi_Y}
\ar[dr]^-{\alb^1_{Y'}} & \\
& \Alb^1_{{K'}} \ar[rr]^->>>>>>>{\alb_{\iota'}} \ar[dd]^->>>>>{\alb_{\phi}} & &
\Alb^1_{Y'} \ar[dd]^-{\alb_{\phi_Y}} \\
S_K \ar[dr]_-{\alb^1_{K}} \ar[rr]^->>>>>>>>>>{\iota} & & Y \ar[dr]_-{\alb^1_Y} & \\
& \Alb^1_{K} \ar[rr]_-{\alb_{\iota}} & & \Alb^1_Y,}
\end{equation}
 where $\alb_{\phi}$ (resp. $\alb_{\iota}, \ \alb_{\iota'}$) is the unique map
 between the Albanese torsors induced by $\phi$ (resp. $\iota, \ \iota'$).
In particular, the left, top and bottom faces of ~\eqref{eqn:Alb-2-0} commute.

The right face of ~\eqref{eqn:Alb-2-0} commutes because $\alb^1_{Y'}$
is the base change of $\alb^1_Y$
by $\phi$ and its vertical arrows are the canonical projections induced by $\phi$. 
The back face is the commutative diagram ~\eqref{eqn:Alb-1}.
Since $\alb^1_K$ and $\alb^1_{K'}$ are isomorphisms, a diagram chase shows that the
front face of ~\eqref{eqn:Alb-2-0} also commutes.
We have thus shown the following.
 \begin{lem}\label{lem:Alb-2}
   All faces of ~\eqref{eqn:Alb-2-0} commute.
 \end{lem}

 \vskip.2cm

We next consider the diagram
\begin{equation}\label{eqn:Alb-3}
   \xymatrix@C4pc{ 
     Z_0(S_{K'}) \ar[rr]^-{\alb_{K'}} \ar[dr]_-{\iota'_*} \ar[dd]_-{\phi_*} & &
     A_{K}(K') \ar[dr]^-{\iota'_*}
     \ar[dd]^->>>>>{\phi_{A_K *}} & \\
     & Z_0(Y') \ar[rr] \ar[dd]^->>>>>>{\phi_{Y *}} \ar[rr]^->>>>>>>>>>>>>{\alb_{Y'}}
     & & A_Y(K') \ar[dd]^-{\phi_{A_Y *}} \\
     Z_0(S_K) \ar[rr]^->>>>>>>>>>>{\alb_K} \ar[dr]_-{\iota_*} & &
     A_K(K) \ar[dr]^-{\iota_*} & \\
     & Z_0(Y) \ar[rr]^-{\alb_Y} & & A_Y(K).}
   \end{equation}
Here, $\alb_{K}$ and $\alb_{K'}$ are isomorphisms because $A_K \cong \Z_K$ and
$A_{K'} \cong \Z_{K'}$ as group schemes. The arrows $\phi_{A_K *}$ and $\phi_{A_Y *}$ are
the transfer maps (cf. \cite[\S~6, p.~81]{Suslin-Voevodsky}).

\begin{lem}\label{lem:Alb-4}
 Except for the front face, all other faces of ~\eqref{eqn:Alb-3} commute.
  The front face commutes when restricted to the subgroup $\iota'_*(Z_0(S_{K'}))$.
\end{lem}
\begin{proof}
The left face of ~\eqref{eqn:Alb-3} commutes by the functoriality of proper
push-forward on the cycle groups. The top (resp. bottom) face commutes by
the universal property of Albanese schemes over $K'$ (resp. $K$).  
To show the commutativity of the back face, we let $[S_{K'}] \in Z_0(S_{K'})$
be one of the two generators of $Z_0(S_{K'})$.
By definition of $\alb_{K'}$, and the transfer maps for the Albanese group schemes,
we see that  $\phi_{A_K *} \circ \alb_{K'}([S_{K'}]) \in A_K(K)$ is the composite map
  \begin{equation}\label{eqn:Alb-4-0}
   S_K \xrightarrow{\sigma^{K'}_K}
    S^d_K(S_{K'}) \xrightarrow{S^d(\alb^1_{K'})} S^d_K(\Alb^1_{K'})
    \xrightarrow{S^d(\alb_{\phi})}
      S^d_K(\Alb^1_K) \xrightarrow{\Sigma_K} \Alb^d_{K} \inj A_K,
  \end{equation}
  where $\Sigma_K$ is the summation map of $A_K$ and
  $d = [K':K]$ (cf. \cite[Proof of Lem.~3.2]{Spiess-Szamuely}).

Since $\alb^1_{K'}$ and  $\alb^1_{K}$ are isomorphisms, the above
  composite map is the same as the composite map
  \[
  S_K \xrightarrow{\sigma^{K'}_K} S^d_K(S_{K'}) \xrightarrow{S^d(\phi)} S^d_K(S_K)
  \xrightarrow{\alb^d_{K}} \Alb^d_K \inj A_K.
  \]
  But the latter map is the same as the map which represents the element
  $\alb_K \circ \phi_*([S_{K'}])$ of $A_K(K)$. This shows that
  the back face of ~\eqref{eqn:Alb-3} commutes.
Since $\alb_{K'}$ is an isomorphism,
  the commutativity of the right face of ~\eqref{eqn:Alb-3} would now follow if we
  show that its front face commutes when restricted to the subgroup
  $\iota'_*(Z_0(S_{K'}))$ of $Z_0(Y')$.

To show the  commutativity of the front face, we look at the diagram
  \begin{equation}\label{eqn:Alb-4-1}
    \xymatrix@C3pc{
      S_K \ar[r]^-{\sigma^{K'}_K} & S^d_K(S_{K'}) \ar[r]^-{S^d(\alb^1_{K'})} &
      S^d_K(\Alb^1_{K'}) \ar[r]^-{S^d(\alb_{\phi})} \ar[d]_-{S^d(\alb_{\iota'})} &
      S^d_K(\Alb^1_K) \ar[d]^-{S^d(\alb_{\iota})} \ar[r]^-{\Sigma_K} &
      \Alb^d_K \ar[d]^-{\alb^d_{\iota}} \\
      & & S^d_K(\Alb^1_{Y'}) \ar[r]^-{S^d(\alb_{\phi_Y})} &
      S^d_K(\Alb^1_Y) \ar[r]^-{\Sigma_Y} & \Alb^d_Y,}
\end{equation}
  where the horizontal arrows in the right-end square are the summation maps
  of the Albanese group schemes.

We now note that as an element of $A_Y(K)$,
  $(\phi_{A_Y *} \circ \alb_{Y'} \circ \iota'_*)([S_{K'}])$ is the composite map
  $\Sigma_Y \circ S^d(\alb_{\phi_Y}) \circ S^d(\alb_{\iota'}) \circ S^d(\alb^1_{K'})
  \circ \sigma^{K'}_K$.
On the other hand, using the commutativity of the top, left and the bottom faces of
  ~\eqref{eqn:Alb-3}, we get that 
$(\alb_Y \circ \phi_{Y *} \circ \iota'_*)([S_{K'}])$ is the
  composite map
  $\alb^d_{\iota} \circ \Sigma_K \circ S^d(\alb_{\phi}) \circ S^d(\alb^1_{K'})
  \circ \sigma^{K'}_K$. 
It suffices therefore to show that the two squares of ~\eqref{eqn:Alb-4-1} commute.
But the right-end square of  ~\eqref{eqn:Alb-4-1}
  commutes by the universality of Albanese group schemes over $K$, and the
  left square commutes because it is obtained by applying the functor
  $S^d_K(-)$ to the front face of ~\eqref{eqn:Alb-2-0}, which commutes by
  \lemref{lem:Alb-2}.  This completes the proof.
\end{proof}

We let $\ov{K}$ denote an algebraic closure of $K$
  and let $K' \subset \ov{K}$ denote the perfect closure of $K$ in $\ov{K}$ so
  that $K'$ is a perfect field (cf. \cite[Lem.~3.16]{Karpilovsky}). 
Let $Y'$ (resp. $\ov{Y}$) denote the base change of $Y$ by $K'$ (resp. $\ov{K}$).
Let $\pi \colon S_{K'} \to S_K$ and $\phi \colon S_{\ov{K}} \to S_{K'}$ denote the
  projections. We shall denote the projections
  $\pi_Y \colon Y' \to Y$ and $\alb_{\pi_Y} \colon \Alb^n_{Y'} \to \Alb^n_Y$
  also by $\pi$. We shall similarly denote the projections
  $\phi_{Y'} \colon \ov{Y} \to Y'$ and
  $\alb_{\phi_{Y'}} \colon \Alb^n_{\ov{Y}} \to \Alb^n_{Y'}$ by $\phi$.

\begin{lem}\label{lem:Alb-5}
  The diagrams
\begin{equation}\label{eqn:Alb-5-5} 
   \xymatrix@C2pc{
     Z_0(Y) \ar[r]^-{\alb_Y} \ar[d]_-{\pi^*} & A_Y(K) \ar[d]^-{\pi^*} & &
     Z_0(Y') \ar[r]^-{\alb_{Y'}} \ar[d]_-{\phi^*} & A_{Y}(K') \ar[d]^-{\phi^*} \\
     Z_0(Y') \ar[r]^-{\alb_{Y'}} & A_Y(K') & & Z_0(\ov{Y}) \ar[r]^-{\alb_{\ov{Y}}} &
     A_Y(\ov{K})}
    \end{equation}
are commutative.
\end{lem}
\begin{proof}
To show the commutativity of the left square,
we let $d \ge 1, \ x \in Y^d_{(0)}$ and  $F = k(x)$. We let
  $T' = S_F \times_{S_K} S_{K'}$.
  Let $\iota \colon S_F \inj Y$ and $\iota' \colon {T'} \inj {Y'}$ be the
  inclusions.
By definition, $(\pi^* \circ \alb_{Y})([x])$ is the composite map of $S_{K'}$-schemes
 \begin{equation}\label{eqn:Alb-5-6} 
   {S_{K'}} \xrightarrow{\sigma^F_K} S^d_K(S_F) \times_{S_K} {S_{K'}}
   \xrightarrow{S^d(\iota)}
   S^d_K(Y) \times_{S_K} {S_{K'}}
   \xrightarrow{(\alb^d_{Y})_{K'}} \Alb^d_{Y'} \inj A_{Y'}.
 \end{equation}
 By \cite[Exp.~V, Prop.~1.9]{SGA1} (see also \cite[Cor.~5.4]{Rydh}), this map 
 agrees with the composition of the following maps of $S_{K'}$-schemes:
 \begin{equation}\label{eqn:Alb-5-7} 
   {S_{K'}} \xrightarrow{\sigma^{T'}_{{K'}}} S^d_{K'}(T')
   \xrightarrow{S^d(\iota')}
   S^d_{K'}(Y') \xrightarrow{\alb^d_{Y'}} \Alb^d_{Y'} \inj A_{Y'}.
 \end{equation}

We now note that $Z := T'_\red$ is the spectrum of a finite field extension $F'$ of
 $K'$ because $K'$ is purely inseparable over $K$. We let $d_1 = [F':K']$ and
let $d_2$ be the multiplicity of $Z$ in the cycle $[T'] \in Z_0(Y')$ so that
$[T'] = d_2[Z]$ and $d = d_1 d_2$. We let $u \colon Z \inj T'$ and
$v \colon Z \inj Y'$ be the inclusions. 
We then get a diagram
\begin{equation}\label{eqn:Alb-5-8} 
  \xymatrix@C1.5pc{
    & \stackrel{d_2}{\underset{i =1}\prod} S^{d_1}_{K'}(Z) \ar[r] \ar@{->>}[d] &
    \stackrel{d_2}{\underset{i =1}\prod} S^{d_1}_{K'}(Y') \ar@{->>}[d] \ar[r] & 
    \stackrel{d_2}{\underset{i =1}\prod} S^{d_1}_{K'}(\Alb^1_{Y'}) \ar@{->>}[d]
    \ar[r]^-{\Sigma_{A_{Y'}}} &  \stackrel{d_2}{\underset{i =1}\prod} \Alb^{d_1}_{Y'}
    \ar[d]^-{\Sigma_{A_{Y'}}} \\
    S_{K'} \ar[ur]^-{\Delta_{\sigma^{F'}_{K'}}} \ar[r]^-{\theta}
    \ar[dr]_-{\sigma^{T'}_{K'}} &
    S^d_{K'}(Z) \ar[r]^-{S^d(v)} \ar@{^{(}->}[d]^-{S^d(u)} & S^d_{K'}(Y')
    \ar[r]^-{S^{d}(\alb^1_{Y'})} &
    S^{d}_{K'}(\Alb^1_{Y'}) \ar[r]^-{\Sigma_{A_{Y'}}}  & \Alb^d_{Y'} \\
    &  S^d_{K'}(T'). \ar[ur]_-{S^d(\iota')} & & &}
\end{equation}

In the above diagram, $\Delta_{\sigma^{F'}_{K'}}$ is the unique map whose composition
with each of the projections $\stackrel{d_2}{\underset{i =1}\prod} S^{d_1}_{K'}(Z)
\to S^{d_1}_{K'}(Z)$ is $\sigma^{F'}_{K'}$. The horizontal arrows on the top row are
obtained by taking the $d_2$-fold product of each of the maps
\[
S^{d_1}_{K'}(Z) \xrightarrow{S^{d_1}(v)} S^{d_1}_{K'}(Y')
\xrightarrow{S^{d_1}(\alb^1_{Y'})}
S^{d_1}_{K'}(\Alb^1_{Y'}) \xrightarrow{\Sigma_{A_{Y'}}} \Alb^{d_1}_{Y'}.
\]
If we let $\psi$ denote the $d_2$-fold product of this composite map, then
one checks that $\Sigma_{A_{Y'}} \circ \psi \circ \Delta_{\sigma^{F'}_{K'}} \colon
S_{K'} \to \Alb^d_{Y'}$ is $(\alb_{Y'} \circ \pi^*)([x]) \in \Alb_Y(K')$.
Since the composite map
$\Sigma_{A_{Y'}} \circ S^{d}(\alb^1_{Y'}) \circ S^d(\iota') \circ \sigma^{T'}_{K'}
\colon S_{K'} \to \Alb^d_{Y'}$ is $(\pi^* \circ \alb_Y)([x])$
(cf. \eqref{eqn:Alb-5-7}), it suffices to
show that all squares and triangles in ~\eqref{eqn:Alb-5-8} commute.

Now, the surjective vertical arrows in \eqref{eqn:Alb-5-8} are the canonical maps
induced by the factorization of the quotient maps from products to
symmetric products. Indeed, for any $W \in \Sch_{K'}$ and
$d = d_1 + \cdots + d_r$, the quotient map $W^d \to S^d_{K'}(W)$ factors through
$S^{d_1}_{K'}(W) \times \cdots \times S^{d_r}_{K'}(W) \to S^d_{K'}(W)$.
The vertical arrows are these latter maps.
In particular, the left and the middle squares
on the top commute. The commutativity of the right square is clear as
$\Sigma_{A_{Y'}}$ is the summation map of $A_{Y'}$. 
It is also clear that $S^d(\iota') \circ S^d(u) = S^d(v)$.
Since $S^d(u)$ is a (split)  nilpotent extension, there is a unique inclusion
$\theta \colon S_{K'} \inj S^d_{K'}(Z)$ such that
$S^d(u) \circ \theta = \sigma^{T'}_{K'}$.
It remains to show that the top left triangle in  ~\eqref{eqn:Alb-5-8} commutes.
As the latter is a diagram in the category $\Sch_{K'}$, it is enough to show that
the structure map $q \colon  S^d_{K'}(Z) \to S_{K'}$ is an isomorphism.

To that end, we note that ${F'}/{K'}$ is a finite separable extension (since $K'$
is perfect) which implies that $\stackrel{d}{\underset{i =1}\prod} Z$
(where the product is taken in $\Sch_{K'}$)
is reduced. As $S^d_{K'}(Z)$ is a quotient of the latter scheme, it is reduced.
Thus, if $S^d_{K'}(Z)$ consists of a single point, then the fact that $\theta$ is a
section of $q$ implies that $q$ is an isomorphism.
It therefore suffices to show that the support of $S^d_{K'}(Z)$ consists of a single
point. But the latter claim follows from \lemref{lem:Alb-6} which proves the
stronger statement that $\Delta_{\sigma^{F'}_{K'}} \colon S_{K'} \to S^{d_1}_{K'}(Z)$ is
bijective. 

We now show that the right square in ~\eqref{eqn:Alb-5-5} commutes.
As in the previous case, we let $d \ge 1, \ x \in Y'^d_{(0)}$ and $F = k(x)$. We let
$\ov{T} = S_F \times_{S_{K'}} S_{\ov{K}}$. Let
$\iota \colon S_F \inj Y'$ and $\ov{\iota} \colon \ov{T} \inj \ov{Y}$
be the inclusions. As before,  $(\phi^* \circ \alb_{Y'})([x])$ is the composite
map of $S_{\ov{K}}$-schemes
\begin{equation}\label{eqn:Alb-5-9} 
   S_{\ov{K}} \xrightarrow{\sigma^{\ov{T}}_{\ov{K}}} S^d_{\ov{K}}(\ov{T})
   \xrightarrow{S^d(\ov{\iota})}
   S^d_{\ov{K}}(\ov{Y}) \xrightarrow{S^d(\alb^1_{\ov{Y}})} S^d_{\ov{K}}(\Alb^1_{\ov{Y}})
   \xrightarrow{\Sigma_{A_{\ov{Y}}}} \Alb^d_{\ov{Y}}.
 \end{equation}

Since $F/{K'}$ is separable of degree $d$, we have that $\ov{T} =
\stackrel{d}{\underset{i =1}\amalg} T_i$, where $T_i \to \Spec(\ov{K})$ is an
  isomorphism for each $i$.
  We now look at the diagram
  \begin{equation}\label{eqn:Alb-5-10} 
    \xymatrix@C3pc{
 & \stackrel{d}{\underset{i =1}\prod} T_i \ar[r] \ar@{^{(}->}[d]^-{u} &
    \ov{Y}^d \ar@{->>}[d] \ar[r] & 
    (\Alb^1_{\ov{Y}})^d \ar@{->>}[d]
    \ar[r]^-{\Sigma_{A_{\ov{Y}}}} &  \stackrel{d}{\underset{i =1}\prod} \Alb^{d}_{\ov{Y}}
    \ar[d]^-{\Sigma_{A_{\ov{Y}}}} \\
    {S}_{\ov{K}} \ar[ur]^-{\Delta} \ar[r]_-{\sigma^{\ov{T}}_{\ov{K}}} &
    S^d_{\ov{K}}(\ov{T}) \ar[r]^-{S^d(\iota')} & S^d_{\ov{K}}(\ov{Y})
    \ar[r]^-{S^{d}(\alb^1_{\ov{Y}})} &
    S^{d}_{\ov{K}}(\Alb^1_{\ov{Y}}) \ar[r]^-{\Sigma_{A_{\ov{Y}}}}  & \Alb^d_{\ov{Y}},} 
\end{equation}     
  where $\Delta$ is the diagonal (using the isomorphism $T_i \to \Spec(\ov{K})$)
  and $u$ is the canonical inclusion.
As in the previous case, the three squares in this diagram commute and
  we only need to show that the left triangle commutes. But this follows from
  \lemref{lem:Alb-7}. This completes the proof of the lemma.
\end{proof}

\begin{lem}\label{lem:Alb-6}
  Let ${E'}/E$ be a finite extension of perfect fields of degree $n$.
  Let $W = \Spec(E)$ and $W' = \Spec(E')$. Then the canonical map
  of $E$-schemes $\sigma^{E'}_E \colon W \to S^n_{E}(W')$ is an isomorphism.
\end{lem}
\begin{proof}
As in the proof of \lemref{lem:Alb-5}, it suffices to show that
$S^n_{E}(W')$ is a singleton set. We may assume that $n \ge 2$, since
there is nothing to prove otherwise. Let $\ov{E}$ be an algebraic closure of
$E$, and let $\Gamma$ denote the absolute Galois group of $E$. We can write
 $\ov{W} := \Spec(E' \otimes_E \ov{E}) =
  \stackrel{n}{\underset{i =1}\coprod} W_i$, where $W_i \to \Spec(\ov{E})$ is an
  isomorphism for each $i$. Let $\Phi = \{W_1, \ldots, W_n\}$. We then compute
  \[
  S^n_{E}(W')(E) =
  \left[\left((S^n_{E}(W')_{\ov{E}}\right)(\ov{E})\right]^{\Gamma} =
  \left[\left(S^n_{\ov{E}}(\ov{W})\right)(\ov{E})\right]^\Gamma =
  \left(S^n(\Phi)\right)^\Gamma = \left(\Phi^n/\Sigma_n\right)^\Gamma,
  \]
  where $\Sigma_n$ is the symmetric group on $n$ letters acting on $\Phi^n$ by
  permuting the coordinates, and the second equality holds by the flat base change
  property of the quotient by finite groups
  (cf. \cite[Lem.~2.2.2]{Abramovich-Vistoli}).

We claim that $\left(\Phi^n/\Sigma_n\right)^\Gamma = [(W_1, \ldots , W_n)]$,
  where we let $[(a_1, \ldots , a_n)]$ denote the $\Sigma_n$-orbit of the point
  $(a_1, \ldots , a_n) \in \Phi^n$. To prove the claim, we let
  $x = (a_1, \ldots , a_n) \in \Phi^n$ be such that $a_i = a_j$ for some $i \neq j$.
  We then have $[x] = [(W_l, W_l, a_3, \ldots , a_n)]$ for some $W_l \in \Phi$.
In this case, we can find $W_{l'} \in \Phi$ which does not lie in the set
  $\{W_l, a_3, \ldots , a_n\}$. Since ${E'}/E$ is finite separable,
  there exists $\sigma \in \Gamma$ such that $\sigma(W_l) = W_{l'}$.
We then get $\sigma([x]) = [(W_{l'}, W_{l'}, \sigma(a_3), \ldots , \sigma(a_n))]
  \neq [(W_{l}, W_{l}, a_3, \ldots , a_n)] = [x]$. That is,
  $[x] \notin \left(\Phi^n/\Sigma_n\right)^\Gamma$.
This proves the claim, and hence the lemma.
\end{proof}

\begin{lem}\label{lem:Alb-7}
  Let $E$ be any field and let $A$ denote the $n$-fold self
  product of $E$. We let $T^n(A) = (A\otimes_E \cdots \otimes_E A)^{\Sigma_n}$,
  where $\Sigma_n$ acts on the $n$-fold
  tensor product of $A$ by permuting the coordinates. Then the canonical map
  $\sigma^A_E \colon T^n(A) \to E$ of $E$-algebras
  has a unique factorization $T^n(A) \xrightarrow{\alpha}
  E \otimes_E \cdots \otimes_E E \xrightarrow{\beta} E$,
  where $\beta$ is the product map and
  $\alpha$ is obtained by precomposing the inclusion
  $T^n(A) \inj A\otimes_E \cdots \otimes_E A$ with the tensor product of the
  projections $p_i \colon A \surj E$.
\end{lem}
\begin{proof}
To prove the lemma, we write $A = Ee_1 \bigoplus \cdots \bigoplus Ee_n$ and let
  $\omega = e_1 \wedge \cdots \wedge e_n \in  \Wedge^n_E(A)$. We now recall from
  \cite[\S~6.3]{Deligne} that
  $\sigma^A_E \colon T^n(A) \to E$ is induced by letting
  $\sigma^A_E(a_1 \otimes \cdots \otimes a_n)$ be the endomorphism of
  the $E$-module $\Wedge^n_E(A) \cong E$, given by
  $(a_1 \otimes \cdots \otimes a_n)(\omega) = (a_1'e_1) \wedge
  \cdots \wedge (a_n'e_n)=(a_1'\cdots a_n')\omega$, where $a_i'=p_i(a_i)$.
 Since $\alpha$ and $\beta$ are given by 
  $\alpha(a_1 \otimes \cdots \otimes a_n) = a_1' \otimes \cdots \otimes a_n'$
  and $\beta(a_1' \otimes \cdots \otimes a_n') 
  = a_1' \cdots a_n'$, we get the desired factorization.
\end{proof}

We can now prove the existence of the Albanese morphism for the Chow group
of 0-cycles over $K$.

\begin{prop}\label{prop:Alb-8}
  The map $\alb_Y \colon Z_0(Y) \to A_Y(K)$ descends to a canonical homomorphism
  $\alb_Y \colon \CH_0(Y) \to A_Y(K)$ which induces a homomorphism
  $\alb_Y \colon A_0(Y) \to \Alb_Y(K)$.
\end{prop}
\begin{proof}
We let $R_0(Y) \subset Z_0(Y)$ be the subgroup of 0-cycles which are rationally
equivalent to zero. We let $\psi \colon \Spec(\ov{K}) \to \Spec(K)$ be the
projection map. Since $\psi^*_Y(R_0(Y)) \subset R_0(\ov{Y})$, and since the
map $\psi^* \colon A_Y(K) \to A_Y(\ov{K}) = A_{\ov{Y}}(\ov{K})$ is injective,
\lemref{lem:Alb-5} reduces the proof of the proposition
to the case when $K$ is algebraically closed.
But this case is well-known (e.g., see \cite[Lem.~3.1]{Spiess-Szamuely}).

The second part of the lemma follows by the commutativity of the diagram
  \begin{equation}\label{eqn:Alb-5-0}
    \xymatrix@C2pc{
      Z_0(Y) \ar[r]^-{\deg} \ar[d]_-{\alb_Y} & \Z \ar@{=}[d] \\
      A_Y(K) \ar[r]^-{\deg} & \Z,}
  \end{equation}
  which is immediate from ~\eqref{eqn:Alb-0-0}
  once we recall that the degree map on the bottom row is defined by letting
  all of $\Alb^n_Y$ map to $n$ for every $n \in \Z$. 
\end{proof}

\subsection{A result on Milne--Tate duality}\label{sec:Prelim-Kai-0}
We return back to our setting of schemes over the local field $k$.
We recall the duality theorem of Milne for abelian varieties over $k$
whose characteristic zero analogue is a classical result of Tate.
Let $A$ be an abelian variety over $k$ and let $A^t = \Picc^0(A)$ be the
corresponding dual abelian variety (which exists). A theorem
of Milne (cf. \cite[Thm.~7.8]{Milne-Duality}) says that there is a perfect
continuous pairing of topological abelian groups
\begin{equation}\label{eqn:MD-0}
  {\<,\>} \colon A(k) \times H^1_\et(k, A^t) \to H^2_\et(k, \G_m) \cong {\Q}/{\Z},
\end{equation}
where $A(k)$ is endowed with the adic topology (which is profinite) and
$H^1_\et(k, A^t)$ (and $H^2_\et(k, \G_m)$) with the discrete topology.
We shall need the following two naturality properties of this pairing.

\begin{prop}\label{prop:Milne-1}
  Let $f \colon A \to B$ be a morphism of abelian varieties over $k$. Then the
  diagram
  \begin{equation}\label{eqn:MD-1}
\xymatrix@C1pc{
B(k) \times H^1_\et(k, B^t)  \ar@<6ex>[d]^-{f^t_*}
\ar[r]^-{\<,\>} & \Br(k)  \ar@{=}[d] \\
 A(k) \times H^1_\et(k, A^t) \ar@<7ex>[u]^-{f_*}
 \ar[r]^-{\<,\>} & \Br(k)}
\end{equation}
  is commutative.
\end{prop}
\begin{proof}
This follows from a routine verification using the construction of the pairing
~\eqref{eqn:MD-0} and the universal property of the Poincar{\'e} sheaf for abelian
varieties. We recall the argument here. Let $\sP_A$ denote the Poincar{\'e}
sheaf on $A \times A^t$ (cf. \cite[Exc.~9.4.3]{Kleiman}).
 By definition, it defines a canonical map of fppf sheaves of abelian groups
  $\phi_{A} \colon A \to {\sE}xt^1(A^t, \G_m)$ on $\Spec(k)$. In particular,
 we get a map $\phi_A \colon A(k) \to \Hom_{\sD_\et(k)}(A^t, \G_m[1])$
 ($\sD_\et(k)$ is defined in \S~\ref{sec:p-adic-coh}).
We thus get canonical maps
  \begin{equation}\label{eqn:MD-2}
  \xymatrix@C1pc{  
   & A(k) \times H^1_\et(k, A^t) \ar[r]^-{\cong} \ar[dl]_-{\<,\>} & A(k) \times
   \Hom_{\sD_\et(k)}(\Z, A^t[1]) \ar[d]^-{\phi_A \times \id} \\
 H^2_\et(k, \G_m) & \Hom_{\sD_\et(k)}(\Z, \G_m[2]) \ar[l]_-{\cong} & 
   \Hom_{\sD_\et(k)}(A^t, \G_m[1]) \times  \Hom_{\sD_\et(k)}(\Z, A^t[1]) \ar[l],}
  \end{equation}
  where the unnamed bottom horizontal arrow takes a pair $(h,g)$ to
  $h[1] \circ g$.

We now let $u \colon \Spec(k) \to A$ be an element of $A(k)$ and let
  $v \colon \Z \to B^t[1]$ be an element of $H^1_\et(k, B^t)$. 
  From the universality of the  Poincar{\'e} sheaf, one knows that on $B^t$,
  we have $(u \times \id_{B^t})^* \circ (f \times \id_{B^t})^* (\sP_B) \cong
  (\id_{\Spec(k)} \times f^t)^* \circ (u \times \id_{A^t})^*(\sP_A) \cong
  (u \times f^t)^*(\sP_A)$.
  If we let $\phi_A(u) \colon A^t \to \G_m[1]$ be the map induced by $u$,
  then one checks using ~\eqref{eqn:MD-2} that $\<f_*(u), v\>$ is the composition
  $\Z \xrightarrow{v} B^t[1] \xrightarrow{(\phi_A(u) \circ f^t)[1]} \G_m[2]$.
  On the other hand, $\<u, f^t_*(v)\>$ is the composition
  $\Z \xrightarrow{v} B^t[1] \xrightarrow{f^t[1]} A^t[1] \xrightarrow{\phi_A(u)[1]}
  \G_m[2]$. It follows that $\<f_*(u), v\> = \<u, f^t_*(v)\>$.
\end{proof}

Let $K \subset K'$ be two finite field extensions of $k$.
As before, we let $S_K = \Spec(K), \ S_{K'} = \Spec(K')$ and 
  $\phi \colon S_{K'} \to S_K$ the projection map. Let $A$ be an abelian
  variety over $K$ and let $A^t$ denote the dual abelian variety.
  Let $A'$ denote the base change of $A$ by $\phi$. Using the universal property
  of the Picard variety, one knows that the base change of $A^t$ by $\phi$  is
  canonically identified with $A'^t$.
  In particular, the finite push-forward map on Picard groups
  induces a push-forward map $\phi_* \colon A^t(K') \to A^t(K)$. This can also be
  seen using the fact that a finite push-forward map preserves algebraic equivalence
  of codimension one cycles (cf. \cite[Prop.~10.3]{Fulton}).
  
\begin{lem}\label{lem:Milne-2}
 The diagram
  \begin{equation}\label{eqn:Milne-2-0}
    \xymatrix@C1pc{
      A^t(K) \times H^1_\et(K, A)  \ar@<6ex>[d]^-{\phi^*}
\ar[r]^-{\<,\>} & \Br(K)  \\
 A^t(K') \times H^1_\et(K', A) \ar@<7ex>[u]^-{\phi_*}
 \ar[r]^-{\<,\>} & \Br(K') \ar[u]_-{\phi_*}} 
\end{equation}
  is commutative.
\end{lem}
\begin{proof}
Let $u \in  H^1_\et(K, A)$ and $v \in A^t(K')$. Then $\phi_* (\<v, \phi^*(u)\>)$
  is described as follows: $u$ represents a morphism 
  $u \colon \Z_K \to A[1]$ in $\sD_\et(k)$ and $v$ represents a $\G_m$-torsor on
  $A' = A_{K'}$. The latter induces a unique morphism
  $v \colon \phi^*(A) \to {\G_m}_{K'}[1]$. Precomposing $v[1]$ with
  $\phi^*(u) \colon \Z_{K'} \cong \phi^*(\Z_K) \to \phi^*(A)[1]$,
  we get a morphism $\Z_{K'} \xrightarrow{v[1] \circ \phi^*(u)}  {\G_m}_{K'}[2]$.
  This morphism is represented by the element $\<v, \phi^*(u)\> \in \Br(K')$.

  Applying $\phi_*$ to $v[1] \circ \phi^*(u)$, it follows that
  $\phi_* (\<v, \phi^*(u)\>)$ is the composite morphism
  \begin{equation}\label{eqn:Milne-2-1}
    \Z_K \xrightarrow{1_{\Z}} \phi_* \phi^*(\Z_{K}) \xrightarrow{\phi_* \phi^*(u)}
  \phi_* \phi^*(A)[1]
  \xrightarrow{\phi_*(v)[1]} \phi_*({\G_m}_{K'})[2] \xrightarrow{N_{{K'}/K}[2]}
  {\G_m}_K[2],
  \end{equation}
  where $N_{{K'}/K} \colon \phi_*({\G_m}_{K'}) \to {\G_m}_K$ is the norm map and
  $1_\Z$ is the unit of adjunction.

A similar computation shows that $\phi_*(v)$ represents the composite 
  $A \xrightarrow{1_A} \phi_* \phi^*(A) \xrightarrow{\phi_*(v)} \phi_*({\G_m}_{K'})[1]
  \xrightarrow{N_{{K'}/K}[1]} {\G_m}_K[1]$ in which $1_A$ is the unit of
  adjunction for $A$. It follows that $\<\phi_*(v), u\>$ represents the composite
  morphism
  \begin{equation}\label{eqn:Milne-2-2}
    \Z_K \xrightarrow{u} A[1] \xrightarrow{1_A[1]}
    \phi_* \phi^*(A)[1] \xrightarrow{\phi_*(v)[1]}
    \phi_*({\G_m}_{K'})[2] \xrightarrow{N_{{K'}/K}} {\G_m}_K[2].
  \end{equation}
By comparing ~\eqref{eqn:Milne-2-1} and ~\eqref{eqn:Milne-2-2}, and using the
  commutative diagram
 \begin{equation}\label{eqn:Milne-2-3}
   \xymatrix@C2pc{
     \Z \ar[r]^-{1_\Z} \ar[d]_-{u} & \phi_*\phi^*(\Z) \ar[d]^-{\phi_*\phi^*(u)} \\
     A[1] \ar[r]^-{1_A[1]} & \phi_*\phi^*(A)[1],}
   \end{equation}
 we get $\<\phi_*(v), u\> = \phi_* (\<v, \phi^*(u)\>)$, as desired.
\end{proof}

\section{Albanese cokernel II}\label{sec:Kai-2}
In this section, we continue to work in the setting of \S~\ref{sec:Kai} and prove
\thmref{thm:Kai-Main}. Since our approach follows the strategy employed by Kai
\cite{Kai} to prove the analogous result in characteristic zero, we briefly
review the main steps of his proof and explain what we do about them in positive
characteristic.

In this section, we continue to work in the setting of \S~\ref{sec:Kai}
and prove \thmref{thm:Kai-Main}. Since we follow the strategy
employed by Kai \cite{Kai} to prove the analogous result in characteristic zero,
we briefly describe the main steps of his proof and explain
what we do about them in positive characteristic.

Kai's proof consisted of the following three main steps:
\begin{enumerate}
\item
Theorem~3.5 of op. cit., a result of Saito--Sato \cite{Saito-Sato-ENS}.
\item
  Proposition~3.4 of op. cit, which establishes the compatibility of the
  Brauer--Manin
pairing with the Tate--Milne pairing in characteristic zero.
\item
  Proposition~3.9 of op. cit., which gives an injectivity of the specialization
  map for the relative Brauer group.
\end{enumerate}

The proof of Step~3 in op. cit. remains valid in positive characteristic, whereas
the other two steps require new arguments. Step~1 in positive characteristic is
established by \thmref{thm:Main-3} of this paper. Kai's proof of Step~2 in
characteristic zero is quite intricate, and we have been unable to adapt it to
positive characteristic. We therefore provide an entirely different, shorter, and
characteristic-free proof of this step. This is the main technical result of this
section (cf. \thmref{thm:Milne-4}), after which we complete the proof of
\thmref{thm:Kai-Main}.

We begin with some results concerning the Picard scheme of $\sX$.
These results are necessary in order to adapt Step~3 above to positive
characteristic and to prove \thmref{thm:Milne-4}.

\subsection{Picard and Brauer groups}\label{sec:Prelim-Kai}
If $F$ is a field (resp. dvr) and $W$ is a smooth projective $F$-scheme which is
geometrically integral (resp., has  geometrically integral fibers),
then one knows that the Picard scheme $\Picc(W)$ exists as a group scheme over
$F$ which is separated and locally of finite type over $F$
(cf. \cite[Thm.~9.4.8]{Kleiman}). If $F$ is a field, we let $\Picc^0(W)$ denote
the identity component of $\Picc(W)$, called the Picard variety of $W$.
We begin with the following folklore result about the
Picard scheme.

\begin{lem}\label{lem:Pic-sch-0}
  Let $F$ be any field and let $W$ be a smooth projective geometrically integral
  $k$-scheme. Then each connected component of $\Picc(W)$ is an irreducible
  projective $F$-scheme.
  \end{lem}
  \begin{proof}
    We let $G$ be any connected component of $\Picc(W)$ and let $x \in G_{(0)}$.
    By \cite[Cor.~9.4.18.3]{Kleiman}, $G$ is a quasi-projective $F$-scheme.
    We let $F' = k(x)$ and let $G_{F'} = G_1 \coprod \cdots \coprod G_r \subset
    \Picc(W)_{F'} \cong \Picc(W_{F'})$. We let $x' \in G_{F'}(F')$  map to $x$
    under the projection $\Picc(W_{F'}) \to \Picc(W)$.
    We can assume without loss of generality that $x' \in G_1$. In this case,
    the translation map $\tau_{x'} \colon \Picc(W_{F'}) \to \Picc(W_{F'})$ defines
    an isomorphism $\Picc^0(W_{F'}) \xrightarrow{\cong} G_1$.

    Since $\Picc^0(W)$ is a geometrically irreducible projective $F$-scheme by
    \cite[Thm.~9.5.4]{Kleiman},
    it follows that the same is true for $G_1$ as an $F'$-scheme.
    In particular, $G_1$ is a geometrically irreducible projective $F'$-scheme.
    Since $G_{F'} \to G$ is a finite flat map, we get that $G_1 \to G$ is a finite
    flat map of $F$-schemes. In particular, it is surjective.
    Since $G$ is a separated $F$-scheme, it follows that
    $G$ is irreducible and a projective $F$-scheme. 
\end{proof}

 Recall that $\Picc(\sX)$ is a locally of finite type smooth $S$-scheme
  under the assumption of \thmref{thm:Kai-Main}.
  Since the identity section of $\Picc(\sX) \to S$ is connected and $\Picc(\sX)$
  is locally Noetherian (and hence locally connected, see \cite[Tag 04MF]{SP}),
there is a unique connected component
  $\Picc^0(\sX)$ of $\Picc(\sX)$ which is closed and open in $\Picc(\sX)$
  (cf. \cite[Cor.~6.1.9]{EGA1}) and contains latter's identity section.

\begin{prop}\label{prop:Pic-var}
  $\Picc^0(\sX)$ is a smooth projective $S$-group scheme whose generic and special
  fiber coincide with the Picard varieties $\Picc^0(X)$ and $\Picc^0(Y)$,
  respectively.
\end{prop}
\begin{proof}
  Since $\Picc^0(\sX)$ is a connected component $\Picc(\sX)$, it is locally of
  finite type smooth $S$-scheme. In particular, its local rings
are integral domains. It follows from \cite[Prop.~6.1.10]{EGA1} that
$\Picc^0(\sX)$ is irreducible. This implies that the generic fiber of
$\Picc^0(\sX)$ is
  irreducible. Since this generic fiber contains the identity section of
  $\Picc(X)$, it follows from \cite[Prop.~9.5.3]{Kleiman} that $\Picc^0(\sX)_\eta$
  coincides with $\Picc^0(X)$. If we let
  $\{G_i\}_{i \in I}$ be the collection of connected components of $\Picc^0(\sX)_s$,
  then each $G_i$ is also a connected component of $\Picc(Y)$ and one of these
  (say, $G_1$) contains latter's identity section. In particular,
  $G_1 = \Picc^0(Y)$. If we let $Z$ be the union of all
  other components of $\Picc^0(\sX)_s$, then $Z$ is closed in $\Picc^0(\sX)$.
  Letting $\Picc^0(\sX)' = \Picc^0(\sX) \setminus Z$, we get that $\Picc^0(\sX)'$
  is an open subscheme of $\Picc^0(\sX)$, and hence of $\Picc(\sX)$.

Since $\Picc^0(\sX)'_\eta = \Picc^0(X)$ and $\Picc^0(\sX)'_s = \Picc^0(Y)$ are
  quasi-compact, it follows that $\Picc^0(\sX)'$ is quasi-compact.
  Since it is locally of finite type
  over $S$, one deduces that $\Picc^0(\sX)'$ is an open subscheme of $\Picc(\sX)$
  which is of finite type over $S$. We conclude from \cite[Exc.~9.4.11]{Kleiman}
  that $\Picc^0(\sX)'$ is an irreducible and quasi-projective smooth $S$-scheme.
  In particular,
  \[
  \dim_k(\Picc^0(X)) = \dim_k(\Picc^0(\sX)'_\eta) =
  \dim_{\F}(\Picc^0(\sX)'_s) = \dim_{\F}(\Picc^0(Y)).
  \]

Since these Picard varieties
  are smooth over their respective base fields, we can apply
  \cite[Prop.~9.5.20]{Kleiman} to conclude that $\Picc^0(\sX)'$ is an open and
  closed group subscheme of $\Picc(\sX)$ which is proper (and hence projective)
  over $S$. Since this is also irreducible, it is  in fact a connected component
  of $\Picc(\sX)$.
  As $\Picc^0(\sX)$ is a connected component of $\Picc(\sX)$ which contains
  $\Picc^0(\sX)'$, we deduce that $\Picc^0(\sX)' = \Picc^0(\sX)$. This implies,
  in particular, that $\Picc^0(\sX)$ is a connected, smooth and projective
  group subscheme of $\Picc(\sX)$ whose generic and special fibers are the
  Picard varieties of the corresponding fibers of $\sX$.
  \end{proof}

Recall that if $W$ is a geometrically integral smooth projective variety over a
field $F$, then $\Pic(W) \subset \Picc(W)(F)$, and
one lets $\Pic^0(W) := \Pic(W) \bigcap \Picc^0(W)(F)$ and
the N{\'e}ron--Severi group $\NS(W) := {\Pic(W)}/{\Pic^0(W)}$.

\begin{defn}\label{defn:Pic-sch-1}
We let $\Pic^0(\sX) = \Pic(\sX) \bigcap \Picc^0(\sX)(S) = \Picc^0(\sX)(S)$,
  where the second equality holds because $\Pic(\sX) = \Picc(\sX)(S)$
  as $\Br(S) = 0 = \Pic(S)$ (cf. \cite[\S~2.5. p.~66]{CTS}).
  \end{defn}

\begin{lem}\label{lem:Pic-sch-3}
  The restriction map $\iota^* \colon \Pic(\sX^s) \to \Pic(\ov{Y})$ induces the
  specialization maps
  \begin{equation}\label{eqn:Pic-sch-3-0}
  \spc \colon \Pic(X^s) \to \Pic(\ov{Y}) \ \  \mbox{and} \ \ \spc \colon
  \NS(X^s) \to \NS(\ov{Y})
  \end{equation}
  which are morphisms of discrete $\Gamma$-modules.
\end{lem}
\begin{proof}
The first map is canonically induced by the isomorphism
  $\Pic(\sX^s) \xrightarrow{\cong} \Pic(X^s)$. To prove the existence of the
  second map in ~\eqref{eqn:Pic-sch-3-0},
  it suffices to show that the first map sends $\Pic^0(X^s)$ into
  $\Pic^0(\ov{Y})$. For this, we first note that the specialization map
  $\spc \colon \Pic(X^s) \to \Pic(\ov{Y})$ is the direct limit of the maps
  $\Pic(X_{k'}) \to \Pic(Y_{\F'})$, where $k' \in \Sigma^s_k$ and $\F'$ is the
  residue field of $k'$. We next note that any element of $\Pic^0(X^s)$ is an
  element of $\Pic(X^s)$ which is also an element of $\Picc^0(X^s)(k_s)$.
  In particular, it is an element of $\Pic(X_{k'}) \bigcap \Picc^0(X_{k'})(k')$
  for some $k' \in \Sigma^s_k$ by \lemref{lem:Pic-sch-2}.
Note here that $\Picc^0(X^s) = \Picc^0(X)^s$.
It suffices therefore to show that the specialization map
  $\spc \colon \Pic(X_{k'}) \to \Pic(Y_{\F'})$ sends $\Pic^0(X_{k'})$ to
  $\Pic^0(Y_{\F'})$ for every $k' \in \Sigma^s_k$ whose residue field is $\F'$.
To prove this, we can assume without loss of generality that $k' = k$.

We now let $\alpha \in \Pic(X) \bigcap \Picc^0(X)(k)$. By \propref{prop:Pic-var}
and the isomorphism $\Pic(\sX) \xrightarrow{\cong} \Pic(X)$, we see that
$\Pic(\sX) \bigcap \Picc^0(\sX)(S) \to \Pic(X) \bigcap \Picc^0(X)(k)$ is a
bijection. Meanwhile, \propref{prop:Pic-var} also implies that
$\iota^* \colon \Pic(\sX) = \Picc(\sX)(S) \to \Picc(Y)(\F) =
\Pic(Y)$ sends $\Picc^0(\sX)(S)$ into $\Picc^0(Y)(\F)$. This implies that
$\spc(\alpha) \in \Pic^0(Y)$, as desired. It is clear from their construction
that the two maps in ~\eqref{eqn:Pic-sch-3-0} are $\Gamma$-equivariant.
\end{proof}

From the proof of \lemref{lem:Pic-sch-3}, we get a commutative diagram
of exact sequences
\begin{equation}\label{eqn:Pic-sch-4}
  \xymatrix@C1.7pc{
    0 \ar[r] & \Pic^0(X^s) \ar[r] \ar[d] & \Pic(X^s) \ar[r] \ar[d] &
    \NS(X^s) \ar[r] \ar[d] & 0 \\
    0 \ar[r] &  \Pic^0(\ov{Y}) \ar[r] & \Pic(\ov{Y}) \ar[r] &
    \NS(\ov{Y}) \ar[r] & 0.}
\end{equation}
Furthermore, the smoothness of $\Picc^0(\sX)$ and $\Picc(\sX)$ over $S$
(cf. \propref{prop:Pic-var}) implies that the left and the
middle vertical arrows (and hence the right vertical arrow) in this diagram are
surjective.

\begin{lem}\label{lem:Pic-sch-2}
  The cohomological and Azumaya Brauer group of $\sX^s$ coincide and each of them
  is canonically isomorphic to ${\varinjlim}_{k' \in \Sigma^s_k} \Br(\sX_{\sO_{k'}})$.
  This isomorphism also holds for $\Pic(\sX^s)$.
\end{lem}
\begin{proof}
  The first statement is well-known and the other statements follow
  if we show that the canonical map ${\varinjlim}_{k' \in \Sigma^s_k}
  H^i_\et(\sX_{\sO_{k'}}, \G_m) \to H^i_\et(\sX^s, \G_m)$ is an isomorphism for every
  $i \in \N_0$. But this is a result of EGA (cf. \cite[\S~2.2.2]{CTS}).
\end{proof}

\subsection{Construction of the key map}\label{sec:Key-map}
In this subsection, we construct the key exact exact sequence which will be
used in the proof of \thmref{thm:Kai-Main}.

For any map of schemes $f \colon W_1 \to W_2$, we let
$\Br({W_1}/{W_2}) = \Ker(f^* \colon \Br(W_2) \to \Br(W_1))$. If $W_2 = \Spec(A)$,
we shall write $\Br({W_1}/{W_2})$ also as $\Br({W_1}/{A})$. Using the
Hochschild-Serre spectral sequence
\begin{equation}\label{eqn:HS-SS}
  E^{i,j}_2 = H^i_\et(\Gamma, H^j_\et(X^s, \G_m)) \Rightarrow H^{i+j}_\et(X, \G_m),
  \end{equation}
and the fact that $H^3_\et(k, \G_m) = 0$ (cf. \cite[Cor.~7.2.2]{NSW}), one gets
natural exact sequences
\begin{equation}\label{eqn:Pic-sch-HS-SS-0}
  0 \to \Br({X^s}/X) \to \Br(X) \to \Br(X^s)^\Gamma \to H^2_\et(k, \Pic(X^s));
\end{equation}
\begin{equation}\label{eqn:Pic-sch-HS-SS-1}
0 \to \Br_0(X)  \to \Br({X^s}/X) \to H^1_\et(k, \Pic(X^s)) \to 0.
\end{equation}

From the second exact sequence, one obtains a canonical isomorphism
\begin{equation}\label{eqn:Pic-sch-HS-SS-2}
  \phi_{{X^s}/X} \colon \frac{\Br({X^s}/X)}{\Br_0(X)} \xrightarrow{\cong}
  H^1_\et(k, \Pic(X^s)).
\end{equation}
We let $\psi_{{X^s}/X} = \phi^{-1}_{{X^s}/X}$ and let $\delta_X$ denote the
composite 
\begin{equation}\label{eqn:Pic-sch-HS-SS-3}
  H^1_\et(k, \Pic^0(X^s)) \xrightarrow{\kappa_X}
  H^1_\et(k, \Pic(X^s)) \xrightarrow{\psi_{{X^s}/X}}
  \frac{\Br({X^s}/X)}{\Br_0(X)} \to  \wt{\Br}(X).
\end{equation}

In the commutative diagram (cf. \propref{prop:Kato-Br-0})
\begin{equation}\label{eqn:Pic-sch-HS-SS-4}
  \xymatrix@C1.2pc{
    & & \Br(k) \ar[r]^-{\inv_k}_-{\cong} \ar[d] & H^1_\et(\F)
    \ar@{^{(}->}[d]^-{\wt{g}^*} \\
    0 \ar[r] & \Br(\sX) \ar[r] & \Fil_0 \Br(X) \ar[r]^-{\partial_X} & H^1_\et(Y),}
  \end{equation}
the right vertical arrow is injective because $\sX$ is smooth and
$Y$ is geometrically integral.
It follows that $\Br(k) \to \Br(X)$ is injective and its image $\Br_0(X)$
has trivial intersection with $\Br(\sX)$. In particular,
the kernel of the last map in ~\eqref{eqn:Pic-sch-HS-SS-3} is
$\Br({X^s}/{\sX}) = \Br({\sX^s}/{\sX})$, where the latter equality follows from
\lemref{lem:Pic-sch-2} since the map $\Br(\sX_{\sO_{k'}}) \to \Br(X_{k'})$ is
injective for every $k' \in \Sigma^s_k$.

Combining the above discussion with the isomorphism
\[
\coker\left(\Pic(X^s)^\Gamma \to \NS(X^s)^\Gamma\right) \xrightarrow{\cong}
\Ker\left(H^1_\et(k, \Pic^0(X^s)) \to  H^1_\et(k, \Pic(X^s))\right),
\]
obtained by applying the
Galois cohomology to the exact sequence of $\Gamma$-modules
\begin{equation}\label{eqn:Pic-sch-HS-SS-5}
  0 \to \Pic^0(X^s) \to \Pic(X^s) \xrightarrow{\tau_X} \NS(X^s) \to 0,
  \end{equation}
~\eqref{eqn:Pic-sch-HS-SS-3} yields
an exact sequence
\begin{equation}\label{eqn:Pic-sch-HS-SS-6}
0 \to \coker(\Pic(X^s)^\Gamma \to \NS(X^s)^\Gamma) \to
\Ker(\delta_X) \xrightarrow{\theta} \Br({\sX^s}/{\sX}).
\end{equation}

We now look at the diagram
\begin{equation}\label{eqn:Pic-sch-HS-SS-7}
  \xymatrix@C1pc{
    H^1_\et(k, \Pic^0(X^s)) \ar[rr]^-{\kappa_X} \ar@{}[drr] |{{\rm{A}}} &  &
    H^1_\et(k, \Pic(X^s)) \ar[r] & H^1_\et(k, \NS(X^s)) \ar[d]^-{\spc} \\
    \Ker(\delta_X) \ar@{^{(}->}[u] \ar[r]^-{\theta} & \Br({\sX^s}/{\sX})
    \ar[d]_-{\iota^*} 
    \ar@{^{(}->}[r] & \frac{\Br({X^s}/X)}{\Br_0(X)} \ar[u]^-{\phi_{{X^s}/X}}_-{\cong}
    \ar@{}[dr] |{{\rm{B}}} &  H^1_\et(k, \NS(\ov{Y})) \\
    & \Br({\ov{Y}}/Y) \ar[r]^-{\phi_{{\ov{Y}}/Y}} & H^1_\et(\F, \Pic(\ov{Y}))
    \ar[r] & H^1_\et(\F, \NS(\ov{Y})) \ar[u]_-{\rho^*},}
  \end{equation}
where the right vertical arrow on the top level is induced by
\lemref{lem:Pic-sch-3}, and on the bottom level is the restriction map
$\rho^* \colon  H^1_\et(\wh{\Z}, \NS(\ov{Y})) \to  H^1_\et(\Gamma, \NS(\ov{Y}))$,
induced by the quotient map $\rho \colon \Gamma \surj \wh{\Z}$.
The top row is induced by ~\eqref{eqn:Pic-sch-HS-SS-5}.

\begin{lem}\label{lem:Pic-sch-4}
  The above diagram is commutative.
\end{lem}
\begin{proof}
Having the results of \S~\ref{sec:Prelim-Kai} at hand, the proof of the lemma
  is identical to that of \cite[Prop.~3.7]{Kai}, and we therefore omit it.
  \end{proof}

The following is Step~3 that we described in the beginning of \S~\ref{sec:Kai-2}.

\begin{lem}\label{lem:Br-res-spl}
  The map  ${\iota^*} \colon \Br({\sX^s}/{\sX}) \to \Br({\ov{Y}}/Y)$
  is injective.
\end{lem}
\begin{proof}
  The proof is identical to that of \cite[Prop.~3.9]{Kai}, and we therefore
  omit it.
  \end{proof}

\subsection{Compatibility of Brauer--Manin and Tate--Milne pairings}
\label{sec:Key-map-0}
We shall now show the compatibility between the Brauer--Manin pairing
(cf. ~\eqref{eqn:BMP-1}) and the Tate--Milne pairing (cf. ~\eqref{eqn:MD-0}).
This is the last technical step for proving \thmref{thm:Kai-Main}.
We need the following lemma.

Let $K \subset K'$ be two finite field extensions of $k$ and let
$\phi \colon S_{K'} = \Spec(K') \to \Spec(K) = S_K$ be the projection. Let
$Y = X_K$ and $Y' = X_{K'}$. We let $\Br'(Y) = {\Br(Y)}/{\Br_0(Y)}$.
    We let $G(Y) = \Hom(H^1_\et(K, \Picc^0(Y)), \Br(K))$ and
    $G(Y') = \Hom(H^1_\et(K', \Picc^0(Y')), \Br(K'))$.
    Let $(\phi^*)^\vee \colon \Hom(\Br'(Y'), \Br(K')) \to \Hom(\Br'(Y), \Br(K))$
    be the map which sends $f$ to the composite 
    $\Br'(Y) \xrightarrow{\phi^*} \Br'(Y') \xrightarrow{f} \Br(K')
      \xrightarrow{\phi_*} \Br(K)$.
      Let $(\phi^*)^\vee \colon G(Y') \to G(Y)$ be the map which sends $g$
      to the composite $H^1_\et(K, \Picc^0(Y)) \xrightarrow{\phi^*}
      H^1_\et(K', \Picc^0(Y')) \xrightarrow{g} \Br(K') \xrightarrow{\phi_*}
      \Br(K)$.

We consider the diagram
 \begin{equation}\label{eqn:Milne-2-4}
   \xymatrix@C.6pc{   
     A_0(Y') \ar[rr] \ar[dd] \ar[dr]_-{\phi_*}
     & & \Hom(\Br'(Y'), \Br(K')) \ar[dr]^-{(\phi^*)^{\vee}} \ar[dd] & \\
     & A_0(Y) \ar[dd] \ar[rr] & & \Hom(\Br'(Y), \Br(K)) \ar[dd] \\
     \Alb_Y(K') \ar[rr] \ar[dr]_-{\phi_*} & &
     G(Y') \ar[dr]^-{(\phi^*)^{\vee}} & \\
     & \Alb_Y(K) \ar[rr] & & G(Y)}
 \end{equation}
 in which the horizontal arrows are induced by the Brauer--Manin pairing
 ~\eqref{eqn:BMP-1}  on the top face, and the Tate--Milne pairing ~\eqref{eqn:MD-0}
 on the bottom face. The vertical
 arrows on the left face are induced by the Albanese maps while they are given by
 $f \mapsto f \circ \psi_{{Z^s}/Z} \circ \kappa_Z$ for $Z \in \{Y, Y'\}$
  on the right face (cf. ~\eqref{eqn:Pic-sch-HS-SS-3}). The slanted arrows are
 induced by $\phi$. The map $\phi_* \colon \Alb_Y(K') \to \Alb_Y(K)$
 is the transfer map for the abelian variety $\Alb_Y$ defined above.

\begin{lem}\label{lem:Milne-3}
 All faces of the diagram~\eqref{eqn:Milne-2-4} except possibly the front and the
 back faces commute.
\end{lem}
\begin{proof}
The top face of ~\eqref{eqn:Milne-2-4}
  commutes by the functoriality of the Brauer--Manin pairing with
  respect to proper maps (cf. \S~\ref{sec:MBP*}).
  The right face commutes because ~\eqref{eqn:Pic-sch-HS-SS-2} is clearly
  functorial with respect to the pull-back maps induced by $\phi$. The bottom face
  commutes by applying \lemref{lem:Milne-2} to $A = \Picc^0(Y)$.
  To show that the left face commutes, it suffices to show that the diagram
  \begin{equation}\label{eqn:Milne-3-0}
   \xymatrix@C1pc{ 
     Z_0(Y') \ar[r]^-{\alb_{Y'}} \ar[d]_-{\phi_*} & A_Y(K') \ar[d]^-{\phi_*} \\
     Z_0(Y) \ar[r]^-{\alb_Y} & A_Y(K)}
  \end{equation}
  commutes, where $A_Y$ is the (total) Albanese group scheme of $Y$ and
  $\phi_*$ is the transfer map of $A_Y$ (cf. \cite[\S~2.1]{Kai}).

We let $x' \in Y'_{(0)}$ and let $x$ be its image in $Y$. We need to
  show that $\phi_* \circ \alb_{Y'}([x']) = \alb_Y \circ \phi_*([x'])$ in
  ~\eqref{eqn:Milne-3-0}. To that end, we let $F'$ (resp. $F$)
  denote the residue field of $x'$ (resp. $x$), and let $T = \Spec(F)$ and
  $T' = \Spec(F')$. We let $\iota \colon T \inj Y_F$ and
  $\iota' \colon T' \inj Y_{F'}$ denote the inclusions.
We consider the diagram
  \begin{equation}\label{eqn:Milne-3-1}
   \xymatrix@C1pc{ 
     Z_0(T') \ar[rr]^-{\alb_{T'}}_-{\cong} \ar[dr] \ar[dd] & & A_{T'}(F')
     \ar[dr]^-{\psi_{x'}}
     \ar[dd] & \\
     & Z_0(Y') \ar[rr] \ar[dd]^->>>>>>{\phi_*} & & A_Y(K') \ar[dd]^-{\phi_*} \\
     Z_0(T) \ar[rr]^->>>>>>{\alb_T} \ar[dr] & & A_T(F) \ar[dr]^-{\psi_x} & \\
     & Z_0(Y) \ar[rr]^-{\alb_Y} & & A_Y(K),}
   \end{equation}
  in which the vertical and the slanted arrows are the push-forward or the transfer
  maps and the horizontal arrows are the Albanese homomorphisms.

The left face of ~\eqref{eqn:Milne-3-1}
  commutes by the functoriality of proper push-forward
  on the cycle groups. The right face is the composition of the two squares in the
  diagram
  \begin{equation}\label{eqn:Milne-3-2}
   \xymatrix@C1pc{
     A_{T'}(F')  \ar[r]^-{\iota'_*} \ar[d] & A_Y(F') \ar[r]
     \ar[d] & A_Y(K') \ar[d] \\
     A_T(F) \ar[r]^-{\iota_*} & A_Y(F) \ar[r] & A_Y(K),}
  \end{equation}
  whose all arrows are transfer and push-forward maps. 
  The left square of this diagram commutes by \lemref{lem:Alb-4}
  since it is a special case of the right face of the diagram
  ~\eqref{eqn:Alb-3}. The right square of ~\eqref{eqn:Milne-3-2} commutes by the
  composition law of the transfer map for the total Albanese group scheme.
It follows that the right face of ~\eqref{eqn:Milne-3-1} commutes.
  
The top face  of ~\eqref{eqn:Milne-3-1} commutes by the definition of $\alb_{Y'}$
  and $\psi_{x'}$. By the same reason, the bottom face commutes.
  To show that $\phi_* \circ \alb_{Y'}([x']) = \alb_Y \circ \phi_*([x'])$ in
  ~\eqref{eqn:Milne-3-0}, it remains therefore to show
  that the back face of ~\eqref{eqn:Milne-3-1} commutes. But this follows from
  \lemref{lem:Alb-4} since it is a special case of the back face of the diagram
  ~\eqref{eqn:Alb-3}. This completes the proof.
\end{proof}

The heart of the proof of \thmref{thm:Kai-Main} lies in \thmref{thm:Main-3},
and the following result, which is of independent interest.
This is Step~2 that we mentioned in the beginning of \S~\ref{sec:Kai-2}
whose characteristic zero analogue is the most difficult part of Kai's proof
of his theorem (cf. \cite[Prop.~3.4]{Kai}).

\begin{thm}\label{thm:Milne-4}
  With the notation of \thmref{thm:Kai-Main}, the diagram
  \begin{equation}\label{eqn:Milne-4-0}
    \xymatrix@C1pc{
      \Alb_X(k) \times  H^1_\et(k, \Picc^0(X)) \ar@<6ex>[d]^-{\delta_X}
\ar[r]^-{{\rm TM}} & \Br(k)  \ar@{=}[d] \\
 A_0(X) \ \ \ \times \ \ \ \wt{\Br}(X) \ar@<7ex>[u]^-{\alb_X}
 \ar[r]^-{{\rm BM}} & \Br(k)}
\end{equation}
of Brauer--Manin (BM) and Tate--Milne (TM) pairings is commutative.
\end{thm}
\begin{proof}
It suffices to prove the commutativity of ~\eqref{eqn:Milne-4-0} after replacing
  $\wt{\Br}(X)$ by $\Br'(X)$. Letting $H(X) = \Hom(\Br'(X), \Br(k))$, 
  it is enough to show that the diagram
\begin{equation}\label{eqn:Milne-4-1}
    \xymatrix@C1.5pc{
      A_0(X) \ar[r]^-{\alpha_X} \ar[d]_-{\alb_X} & H(X) \ar[d]^-{\delta^\vee_X} \\
      \Alb_X(k) \ar[r]^-{\beta_X} & G(X)}
\end{equation}
is commutative, where $\alpha_X$ (resp. $\beta_X$) is induced by the Brauer--Manin
(resp. Tate--Milne) pairing for $X$.
We shall prove the commutativity of ~\eqref{eqn:Milne-4-1} in several steps.

\vskip .2cm

{\bf{Step~1:}} Assume $\dim(X) \le 1$.
In this case, the lemma is already shown in \cite[\S~4]{Lichtenbaum}.

We now assume that $\dim(X) \ge 2$. We fix $\alpha \in A_0(X)$.

{\bf{Step~2:}} We assume $\alpha = [Q] - [P]$, where
$P, Q \in X(k)$. Using \cite[Thm.~7]{Altman-Kleiman}, we can find a smooth
projective curve $C \subset X$ containing $\{P,Q\}$ such that $C$ is a
scheme-theoretic intersection of very ample smooth divisors on $X$. In particular,
$C$ is geometrically integral. We let $\iota \colon C \inj X$ be the
inclusion. We then have a cycle $\alpha' = [Q] - [P] \in A_0(C)$ such that
$\alpha = \iota_*(\alpha')$. We now consider the diagram
\begin{equation}\label{eqn:Milne-4-2}
    \xymatrix@C1.5pc{
 A_0(C) \ar[rr] \ar[dr]_-{\iota_*} \ar[dd] & & H(C) \ar[dd] \ar[dr] & \\
      & A_0(X) \ar[rr] \ar[dd] & & H(X) \ar[dd]^-{\delta^\vee_X} \\
      \Alb_C(k) \ar[rr] \ar[dr] & & G(C) \ar[dr] & \\
      & \Alb_X(k) \ar[rr] & & G(X),}
    \end{equation}
where the slanted arrows are the push-forward map induced by $\iota$.

The top and the left faces of ~\eqref{eqn:Milne-4-2} commute by the
functoriality of
the Brauer--Manin pairing and the Albanese morphisms with respect to proper maps.
The right face commutes because ~\eqref{eqn:Pic-sch-HS-SS-2} is clearly
functorial with respect to the pull-back maps
$\iota^* \colon H^1_\et(k, \Pic(X^s)) \to  H^1_\et(k, \Pic(C^s))$ and
$\iota^* \colon \Br'(X) \to \Br'(C)$. The bottom face commutes by
\propref{prop:Milne-1}. The back face commutes because $\dim(C) =1$.
As $\alpha = \iota_*(\alpha')$, a diagram chase shows that
$(\delta^\vee_{X} \circ \alpha_{X})(\alpha) =
(\beta_{X} \circ \alb_{X})(\alpha)$.

{\bf{Step~3:}} We assume $X(k) \neq \emptyset$ and choose a point $P \in X(k)$.
We write $\alpha = {\sum}^n_{i =1} n_i[P_i]$. We let 
$e_i = [k(P_i):k]$ and $\alpha_i = [P_i] - e_i[P]$ so that $\alpha_i
\in A_0(X)$ for each $i$ and
$\alpha =  {\sum}^n_{i =1} n_i \alpha_i$ (note that
$\deg(\alpha) = 0$). It suffices to show  for each $i$ that
$(\delta^\vee_{X} \circ \alpha_{X})(\alpha_i) =
(\beta_{X} \circ \alb_{X})(\alpha_i)$. We can therefore assume that
$\alpha = [Q] - e[P] \in A_0(X)$, where $Q \in X_{(0)}$ and $e = [k(Q):k]$.

We let $k' = k(Q)$ and $X' = X_{k'}$. We let $\phi \colon S_{k'} \to S_k$ denote
the projection. We denote the base change map
$X' \to X$ also by $\phi$. We then have $P, Q \in X(k')$ and $\alpha =
\phi_*(\alpha')$, where $\alpha' := [Q] - [P] \in A_0(X')$.
We now look at the diagram
\begin{equation}\label{eqn:Milne-4-3}
    \xymatrix@C1.5pc{
      A_0(X') \ar[rr] \ar[dr]_-{\phi_*} \ar[dd] & & H(X') \ar[dd] \ar[dr] & \\
      & A_0(X) \ar[rr] \ar[dd] & & H(X) \ar[dd] \\
      \Alb_X(k') \ar[rr] \ar[dr] & & G(X') \ar[dr] & \\
      & \Alb_X(k) \ar[rr] & & G(X),}
    \end{equation}
where the slanted arrows are the push-forward or transfer maps induced by $\phi$.

By \lemref{lem:Milne-3}, all faces of ~\eqref{eqn:Milne-4-3} except possibly the
front and the back faces commute. Since $\alpha = \phi_*(\alpha')$, it suffices to
show that the back face of ~\eqref{eqn:Milne-4-3} commutes. But this follows from
Step~2.

{\bf{Step~4:}} We now prove the general case.
We let $\psi_X = \delta^\vee_{X} \circ \alpha_{X} - \beta_{X} \circ \alb_{X}
\in \Hom(A_0(X), G(X))$.
Since $X$ is geometrically integral, we can apply the Lang--Weil estimate to the
special fiber $Y$ of $\sX$ to find finite unramified extensions $k_1, k_2$ of $k$
such that $X(k_i) \neq \emptyset$ for $i = 1,2$ and $([k_1:k], [k_2:k]) =1$.
We let $d_i = [k_i:k]$ and $X_i = X_{k_i}$. Let $\phi_i \colon S_{k_i} \to S_k$
denote the projection. We denote the base change map
$X_i \to X$ also by $\phi_i$. 
If we let $\alpha_i = \phi^*_i(\alpha)$, then it follows from Step~2 that
$(\delta^\vee_{X_i} \circ \alpha_{X_i})(\alpha_i) =
(\beta_{X_i} \circ \alb_{X_i})(\alpha_i)$ for $i = 1,2$.
Using the diagram ~\eqref{eqn:Milne-4-3} (with $X'$ replaced by $X_i$),
we get 
$d_i (\psi_X(\alpha)) = \psi_X(d_i\alpha) = \psi_X(\phi_{i *}(\alpha_i)) = 0$ for
$i =1,2$. Since $(d_1, d_2) = 1$, this implies that $\psi_X(\alpha) = 0$.
This completes the proof.
\end{proof}

\subsection{Proofs of the main results}\label{sec:Prf-Kai-fin}
We shall now finish the proofs of \thmref{thm:Kai-Main} and
\corref{cor:Kai-Main-0}. We begin with the following result.

\begin{lem}\label{lem:Torsion-property}
  $\coker(\alb_X)$ is a torsion group and 
$\coker\left(\Pic(X^s)^\Gamma \to \ns(X^s)^\Gamma\right)$ is a finite $p$-group.
\end{lem}
\begin{proof}
Since the Albanese map is known to be surjective over algebraically closed
fields, and it is functorial with respect to base change by
field extension (cf. proof of \propref{prop:Alb-8}), any element 
$\alpha \in \coker(\alb_X)$ dies over a finite field extension of $k$. Since the
Albanese map is also functorial with respect to proper push-forward
(cf. \lemref{lem:Milne-3}), it follows that $\alpha$ is a torsion element.

To prove the second part, we follow the strategy of \cite[Rem.~3.3]{Kai}.
We let $L\Pic(X^s)$ denote the kernel of the
specialization map $\spc \colon \Pic(X^s) \to \Pic(\ov{Y})$ and let
$L\NS(X^s)$ denote the kernel of the map $\spc \colon \NS(X^s) \to \NS(\ov{Y})$
(cf. \lemref{lem:Pic-sch-3}). We fix an integer $n \in I_p$.

\vskip.2cm

{\bf Claim~1:} ${L\NS(X^s)}/n = 0$.

To prove the claim, we first note that the map
$\spc \colon L\Pic(X^s) \to L\NS(X^s)$ is surjective, as one checks using
~\eqref{eqn:Pic-sch-4}. It suffices therefore to show that
${L\Pic(X^s)}/n = 0$. To prove the latter, we use the commutative diagrams
\begin{equation}\label{eqn:Torsion-property-0}
  \xymatrix@C1.2pc{
    H^1_\et(X^s, {\Z}/n(1)) \ar[d]_-{\spc}^-{\cong} \ar@{->>}[r] &
    \Pic(X^s)[n] \ar[d]^-{\spc} & &
    \Pic(X^s)/n \ar@{^{(}->}[r] \ar[d]_-{\spc} & H^2_\et(X^s, {\Z}/n(1))
    \ar[d]^-{\spc}_-{\cong} \\
    H^1_\et(\ov{Y}, {\Z}/n(1)) \ar@{->>}[r] & \Pic(\ov{Y})[n] & &
    \Pic(\ov{Y})/n \ar@{^{(}->}[r] & H^2_\et(\ov{Y}, {\Z}/n(1)),}
  \end{equation}
obtained from the Kummer sequence.

The horizontal arrows are surjective in the first square and
injective in the second square by the Kummer sequence. The left vertical arrow
in the first square and the right vertical arrow in the second square are
bijective by the smooth proper base change theorem
(cf. \cite[Chap.~VI, Cor.~4.2]{Milne-EC}). It follows that the right vertical
arrow in the first square is surjective and the left vertical arrow in the
second square is injective.

We now use the long exact sequence
resulting from applying the functor $(-) \otimes {\Z}/n$ to the exact sequence
\[
0 \to L\Pic(X^s) \to \Pic(X^s) \to \Pic(\ov{Y}) \to 0,
\]
we conclude the proof of Claim~1.

Since $\NS(X^s) \subset \NS(\ov{X})$ by definition, and the latter
is a finitely generated abelian group (cf. \cite[\S~5.1, p.~122]{CTS}),
it follows that $\NS(X^s)$ is a finitely generated abelian group.
Combining this with the above claim, we deduce that $L\NS(X^s)$ is a finite
$p$-group. In particular, $\Ker\left(\NS(X^s)^\Gamma \to \NS(\ov{Y})^\Gamma\right)$
is a  finite $p$-group. Our next claim is the following.

\vskip.2cm

{\bf Claim~2:} The canonical map $\Pic({Y}) \to \NS(\ov{Y})^\Gamma$ is surjective.

To prove this claim, let $\Gamma_0$ denote the Galois group of $\F$.
We observe using the Hochschild-Serre spectral
sequence for $\ov{Y} \to Y$ (cf. \cite[(5.20)]{CTS} that the map $\Pic({Y}) \to
\Pic(\ov{Y})^{\Gamma_0}$ is an isomorphism. On the other hand, applying the
long exact Galois cohomology sequence to ~\eqref{eqn:Pic-sch-HS-SS-5} (with
$X^s$ replaced by $\ov{Y}$), and using Lang's theorem which implies that
$H^1_\et(\F, \Picc^0(Y)) = 0$, we get that the map
$\Pic(\ov{Y})^{\Gamma_0} \to  \NS(\ov{Y})^{\Gamma_0} \cong \NS(\ov{Y})^{\Gamma}$
is surjective. Putting everything together, Claim~2 follows.

Using the two claims and the commutative diagram
\begin{equation}\label{eqn:Torsion-property-1}
  \xymatrix@C1.7pc{
    \Pic(X) \ar[r] \ar@{->>}[d] & \NS(X^s)^\Gamma \ar[d] \\
    \Pic(Y) \ar@{->>}[r] & \NS(\ov{Y})^\Gamma,}
\end{equation}
it follows that $\coker\left(\Pic(X) \to \NS(X^s)^\Gamma\right)$ is a finite
$p$-group. But this implies that
$\coker\left(\Pic(X^s)^\Gamma \to \NS(X^s)^\Gamma\right)$ is a finite $p$-group.
This completes the proof.
\end{proof}

\vskip .2cm

{{\bf{Proof of \thmref{thm:Kai-Main}:}}
  Lemma~\ref{lem:Torsion-property} implies that the two groups in question
  are discrete torsion groups.
A combination of \thmref{thm:Main-3}, \cite[Thm.~7.8]{Milne-Duality}
(cf. ~\eqref{eqn:MD-0}) and \thmref{thm:Milne-4} implies that that there is a
canonical isomorphism
\begin{equation}\label{eqn:Kai-Main-0-0}
  \beta_X \colon  \coker(\alb_X) \xrightarrow{\cong} (\Ker(\delta_X))^\vee.
\end{equation}
Combining this with ~\eqref{eqn:Pic-sch-HS-SS-6},
it suffices to show that $\theta$ is the zero map.

To that end, we look at the diagram ~\eqref{eqn:Pic-sch-HS-SS-7}.
Since this diagram is commutative by \lemref{lem:Pic-sch-4}, and
since the composite top horizontal arrow in this diagram is clearly zero, 
it remains to show that the composite map
\begin{equation}\label{eqn:Kai-Main-0-1}
\Br({\sX^s}/{\sX}) \xrightarrow{\iota^*} \Br({\ov{Y}}/Y)
\xrightarrow{\phi_{{\ov{Y}}/Y}} H^1_\et(\F, \Pic(\ov{Y})) \xrightarrow{\tau^*_Y}
H^1_\et(\F, \ns(\ov{Y})) \xrightarrow{\rho^*} \H^1_\et(k, \ns(\ov{Y}))
\end{equation}
in ~\eqref{eqn:Pic-sch-HS-SS-7} is injective.

Now, $\rho^*$ is injective because it is the same as the inflation
map ${\rm inf} \colon H^1_\et(\F, \ns(\ov{Y})) \to \H^1_\et(k, \ns(\ov{Y}))$,
which is known to be injective. The map $\tau^*_Y$ is injective by Lang's theorem
used earlier. The map $\phi_{{\ov{Y}}/Y}$
is an isomorphism by using the analogue of ~\eqref{eqn:Pic-sch-HS-SS-2} for $Y$
and using that $\Br_0(Y) = 0$. Finally, $\iota^*$ is injective by
\lemref{lem:Br-res-spl}. This completes the proof.
\qed

\vskip .2cm

{{\bf{Proof of \corref{cor:Kai-Main-0}:}}
This is a direct consequence of  Lemma~\ref{lem:Torsion-property} and
  \thmref{thm:Kai-Main}.
  \qed

\section{A Bertini theorem for semistable schemes over a dvr}\label{sec:Bertini}
In this section, we prove a Bertini theorem for semistable schemes over a discrete
valuation ring. Special cases of this theorem were used in
Sections~\ref{sec:Esp} and ~\ref{sec:BMP}. Our proofs are based on \cite{GK-JLMS},
and we adopt the notation and terminology introduced there throughout this section.
Unless otherwise stated, all schemes considered in this section are assumed to be
Noetherian, separated, excellent, and of finite Krull dimension.

\subsection{Bertini theorem for normal crossing schemes}\label{sec:NCS}
Let $Z$ be a scheme and let $X \subset Z$ be a closed subscheme. Recall that
$X$ is said to be an snc divisor on $Z$ if the latter is a regular scheme, and at
every closed point $x \in X$, the kernel of the canonical surjection $\sO_{Z,x} \surj
\sO_{X,x}$ is an ideal of the form $(x_1\cdots x_r)$, where $(x_1, \cdots , x_{m+1})$
is the maximal ideal of $\sO_{Z,x}$ and $r \in J_{m+1}$.

A scheme $X$  is called a simple normal crossing (snc) scheme
if it is reduced with irreducible components $X_1, \ldots , X_r$, each of dimension
$m$ such that for all $\emptyset \neq J \subseteq J_r$, the
scheme-theoretic intersection $X_J := {\underset{i \in J}\bigcap} X_i$ is either
empty or regular of pure dimension $m+1-|J|$. By a scheme of negative dimension, we
shall mean the empty scheme. We let $X_\emptyset = X$. A closed subscheme $W$ of
$X$ is called a stratum of $X$ if there exists $J \subset J_r$ such that $W$ is
an irreducible component of $X_J$. For $J \subset J_r$, we let
$Z_J = {\bigcup}_{J' \supsetneq J} X_{J'}$ and $U_J = X_J \setminus Z_J$.
We shall need the following property of snc schemes.

\begin{lem}\label{lem:SNC-0}
  Let $X$ be an equidimensional scheme of dimension $m$ with irreducible
  components
  $X_1, \ldots , X_r$. Let $Y \subset X$ be a reduced locally principal closed
  subscheme such that $X_i \bigcap Y$ is connected for every $i \in J_r$ and
  $U_J \bigcap Y$ is either empty or a regular equidimensional scheme of dimension
  $m - |J|$ for every $J \subset J_r$. Then we have the following.
  \begin{enumerate}
    \item
    If there is a closed immersion $X \inj X'$ of equidimensional schemes such that
    $X'$ is regular of dimension $m+1$, then $X$ is an snc scheme if and only if it
    is an snc divisor on $X'$.
    \item
    If $X$ is an snc scheme and $J \subset J' \subset J_r$ are such that
    $|J'| = |J| +1$, then $X_{J'}$ is a regular Cartier divisor on $X_J$.
  \item
    If $X$ is an snc scheme and $J \subset J_r$, then $Z_J$ is an snc divisor on
    $X_J$ whose irreducible components are the $(m - |J|)$-dimensional strata of $X$
    contained in $X_J$.
  \item
    If $X$ is an snc scheme, then $Y$ is an snc scheme of dimension $m - 1$ with
    irreducible components $X_1 \bigcap Y, \ldots , X_r \bigcap Y$.
  \item
    If $X$ is projective over a field in (4) and $Y$ is an ample divisor on $X$,
    then for every $d \ge 1$, the $d$-dimensional strata of $Y$ are of the form
    $W \bigcap Y$, where $W$ runs through $(d+1)$-dimensional strata of $X$.
    \end{enumerate}
\end{lem}
\begin{proof}
Item (1) follows from \cite[Tag~0BIA]{SP}, (2) is obvious and (3) follows 
  from (1) because one checks directly from the definition that $Z_J$ is an
  snc scheme of dimension $m- |J|$. To prove (4), we let $Y_i = X_i \bigcap Y$
  and first claim that each $Y_i$ is irreducible and regular of dimension $m-1$.
  To prove this claim, we can assume without loss of
  generality that $i =1$. We let $X^j_1 = X_1 \bigcap \cdots \bigcap X_j$ for
  $j \in J_r$ and $Y^j_1 = X^j_1 \bigcap Y$ so that we have a chain of closed
  embeddings $Z^r_1 \subsetneq \cdots \subsetneq Z^2_1 \subsetneq Z^1_1 = Z_1$ for
  $Z \in \{X_1, Y_1\}$. We shall show more generally by a descending induction on $j$
  that each $Y^j_1$ is regular of pure dimension $m - j$. We are already given that
  $Y^r_1$ is regular of pure dimension $m-r$ (note that $X_{J_r} = U_{J_r}$).

We now let $j < r$ and write $X^j_1 = W_1 \amalg \cdots \amalg W_s$ as a disjoint
  sum of connected regular schemes of dimension $m+1 -j$ such that
  $V_i := W_i \setminus X_{j+1}$ is dense in $W_i$ for
  every $i$. It follows that $Y^j_1 = (W_1 \bigcap Y) \amalg \cdots \amalg
  (W_s \bigcap Y)$ and
  $Y^j_1 \setminus Y^{j+1}_1 = (V_1 \bigcap Y) \amalg \cdots \amalg (V_s \bigcap Y)$.
  Let $x \in Y^j_1$ be a closed point. If $x \in V_i$ for some $i$, then
  $\sO_{Y^j_1, x}$ is a regular local ring of dimension $m-j$ by our assumption.
  Suppose now that $x \in W_i \bigcap Y^{j+1}_1$ for some $i$. Then we can write
  $\sO_{Y^j_1, x} = {\sO_{X^j_1,x}}/{(f)}$ and
  $\sO_{Y^{j+1}_1, x} =  {\sO_{X^{j+1}_1,x}}/{(f)} = {\sO_{X^j_1,x}}/{(f,g)}$.

We know that
  $\sO_{X^j_1,x}$ is a regular local ring of dimension $m+1-j$. The induction
  hypothesis meanwhile implies that $\sO_{Y^{j+1}_1, x}$ is a regular local ring of
  dimension $m-1-j$. It follows that if $x_1, \ldots , x_{m-1-j} \in \sO_{X^j_1,x}$
  are such that their images in $\sO_{Y^{j+1}_1, x}$ generate latter's maximal ideal,
  then $(f,g, x_1, \ldots , x_{m-1-j})$ is the maximal ideal of $\sO_{X^j_1,x}$.
  This implies that ${\sO_{X^j_1,x}}/{(f)} = \sO_{Y^j_1, x}$ is a regular local ring of
    dimension $m-j$. We have thus shown that $Y^j_1$ is a regular scheme of pure
    dimension $m-j$. Since $\dim(Y^{j+1}_1) = m-1-j$, no component of $Y^j_1$ can
    be contained in $Y^{j+1}_1$. In particular, $Y^j_1 \setminus Y^{j+1}_1$ is
    furthermore dense in $Y^j_1$. Finally, to prove our claim, it remains to
    show that each $Y_i$ is irreducible. But this is clear since $Y_i$ is  regular
    and connected.

To finish the proof of (4), we let $J \subset J_r$ and define $Y_J$ similarly to
    $X_J$. We need to show that $Y_J$ is either empty or a regular scheme of
    pure dimension $m-|J|$ if $J \neq \emptyset$. We shall prove this by a descending
    induction on $J$. If $|J| =r$, this is already clear from our assumption.
    If $0 < |J| < r$, we choose $i \in J_r \setminus J$ and let
    $J' = J \bigcup \{i\}$ so that
    $Y_{J'} = Y_J \bigcap X_i = (X_J \bigcap X_i) \bigcap Y$. We let $W$ be an
    irreducible component of $X_J$ and let $x \in (W \bigcap X_i) \bigcap Y$ be a
    closed point. We can then write $\sO_{W \bigcap Y,x} = {\sO_{W,x}}/{(f)}$ and
    $\sO_{Y_{J'},x} = {\sO_{W \bigcap X_i},x}/{(f)} = {\sO_{W,x}}/{(f,g)}$, where the last
    identity holds because $W$ is regular of dimension $m+1-|J|$ and
    $W \bigcap X_i$ is regular of dimension $m-|J|$. In particular, $W \bigcap X_i$
    is locally principal in $W$.

We now know that ${\sO_{W,x}}$ is a regular local ring of dimension $m+1 -|J|$.
    The induction hypothesis implies that $\sO_{Y_{J'},x}$ is a regular local ring of
    dimension $m-1-|J|$. It follows that if $x_1, \ldots , x_{m-|J'|} \in \sO_{W,x}$
  are such that their images in $\sO_{Y_{J'}, x}$ generate latter's maximal ideal,
  then $(f,g, x_1, \ldots , x_{m-|J'|})$ is the maximal ideal of $\sO_{W,x}$.
  This implies that ${\sO_{W,x}}/{(f)} = \sO_{Y_{J}, x}$ is a regular local ring of
  dimension $m-|J|$. We have thus shown that $Y_J$ is a regular scheme of pure
  dimension $m-|J|$. This completes the proof of (4).

 If $X$ is as in (5) and $W$ is any stratum of $X$ of dimension at least 2, then
 $W \bigcap Y$ is an ample divisor on $W$ and hence connected because
 $\dim(W) \ge 2$ (this is an easy consequence of \cite[Lem.~5.1]{GK-Jussieu}).
  Since $W \bigcap Y$ is regular as shown in (4), it must be irreducible.
  This completes the proof of the lemma.
\end{proof}

\begin{lem}\label{lem:Bertini-field}
  Let $k$ be a field of arbitrary characteristic
  and let $X \inj \P^N_k$ be a closed snc subscheme of
  dimension $m \ge 2$ with irreducible components $X_1, \ldots , X_r$.
  Let $T, Z \subset \P^N_k$ be 0-dimensional
  closed subschemes such that the following hold.
  \begin{enumerate}
  \item
    $T \bigcap X_i \neq \emptyset$ for every irreducible component $X_i$ of $X$.
  \item
    $T \bigcap Z = \emptyset$.
  \item
    $Z \bigcap X \subset X_\reg$.
  \item
    $Z$ is reduced.
 \item
    $X$ is Cohen-Macaulay.
 \end{enumerate}

  If $k$ is infinite, then for all $d \gg 0$, there exists a
  dense open $U \subset |\sI_Z(d)|$ such that every $H \in U(k)$
  has the property that $T \bigcap H = \emptyset$ and $X \bigcap H$
  is an snc scheme of
  dimension $m-1$ with irreducible components
  $X_1 \bigcap H, \ldots , X_r \bigcap H$. If $k$ is finite and we let
  \[
  \sP = \left\{f \in I^Z_\homg|X \cap H_f \ \mbox{is  an  snc  scheme  and} \
  T \cap H_f = \emptyset\right\},
  \]
  then there exists $\sP' \subseteq \sP$ such that
  $\mu_Z(\sP') > 0$. For $f \in \sP$, the irreducible components of $X \bigcap H_f$
  are $X_1 \bigcap H_f, \ldots , X_r \bigcap H_f$.
\end{lem}
\begin{proof}
We let $X_1, \ldots , X_r$ be the irreducible components of $X$.
  Assume first that $k$ is infinite and let
  \[
  \sP(d) = \{H \in |\sI_Z(d)|| T \cap H = \emptyset \ \mbox{and} \
  X_J \cap H \ \mbox{is  empty  or  regular  of  dimension} 
\]
\hspace*{1.4cm} $\ m - |J| \ \forall \ J \subset J_r\}$,
\\
where $|\sI_Z(d)| \subseteq |\sO_{\P^N_k}(d)|$ is the linear system defined by the
global sections of $\sI_Z(d)$.

Since each $X_J$ is regular, it follows from \cite[Thm.~3.4]{GK-JLMS} that
for all $d \gg 0$, there exists a dense open $U \subset |\sI_Z(d)|$
such that every $H \in U(k)$ has the property that $T \bigcap H = \emptyset$ and
$H \in \sP(d)$. We pick $H \in U(k)$ and let $Y = X \bigcap H$.
To show that $Y$ is an snc scheme of dimension $m-1$, it suffices to show
using \lemref{lem:SNC-0}(4) that $Y$ is reduced and $X_i \bigcap H$ is connected
for all $i \in J_r$.

Since $X$ is reduced, its associated points coincide with the generic points
(cf. \cite[Lem.~3.3]{GK-JAG}). It follows from condition (1) of the
lemma that $H$ does not meet any associated point of $X$. In particular,
$Y$ is a Cartier divisor on $X$. The condition (5) now implies that
$Y$ is also Cohen-Macaulay. Furthermore, $Y$ is a scheme which satisfies
Serre's $R_0$-condition as $H \in \sP(d)$. These two properties imply
that $Y$ is reduced. The claim that $X_i \bigcap H$ is connected
for any $i \in J_r$ is an easy consequence of \cite[Lem.~5.1]{GK-Jussieu}
because $X_i$ is an integral normal projective $k$-scheme of dimension at least two. 
This completes the proof of the lemma when $k$ is infinite.

We now assume $k$ to be finite and let
\[
\sP' = \left\{f \in I^Z_\homg|T \cap H_f = \emptyset  \ \mbox{and} \ X_J
\cap H_f \ 
\mbox{is empty or regular of dimension} \ m - |J| \ \forall \ 
J\right\}.
\]
Then \cite[Prop.~4.8]{GK-JLMS} implies that $\mu_Z(\sP') > 0$. It therefore remains
to show that $\sP' \subset \sP$. This follows by applying \lemref{lem:SNC-0}(4) and
repeating the argument used in the infinite field case above. The final assertion
is also proved in the same way as in the infinite field case.
\end{proof}

\subsection{Bertini theorem for semistable schemes}\label{sec:BSS}
Let $R$ be a discrete valuation ring with quotient field $k$, residue field $\F$
and let $\fm = (\pi)$ denote the maximal ideal of $R$. We let $S = \Spec(R)$.
Unlike the other sections of this paper, we allow $R$ to have mixed or
equal characteristic. Let $\sX \subset \P^N_R$ be a connected and regular closed
subscheme which is flat over $S$ and has relative dimension $m \ge 2$ over $S$.
Let $\sX_\eta$ (resp. $\sX_s$) denote the generic (resp. special) fiber of $\sX$ and
let $Y = (\sX_s)_\red$. We assume that $\sX_\eta$ is smooth over $k$ and $Y$ is an snc
divisor on $\sX$. Let $Y_1, \ldots , Y_r$ denote the irreducible components of $Y$.

The following is the main result of this section.

\begin{thm}\label{thm:Bertini-dvr}
 Let $T, Z_1, Z_2 \subset \P^N_R$ be  closed subschemes such that the following hold.
  \begin{enumerate}
  \item
    $T$ is finite over $S$.
  \item
    Either $Z_1 = \emptyset$ or
    $Z_1 \subset Y_\reg$ is reduced and finite over $\Spec(\F)$. 
  \item
    Either $Z_2 = \emptyset$ or $Z_2$ is finite {\'e}tale over $S$.
  \item
    $T \bigcap Y_i \neq \emptyset$ for every $i$.
  \item
    $T \bigcap (Z_1 \bigcup Z_2) = \emptyset$.
 \end{enumerate}
  Then for all $d \gg 0$, there are infinitely many hypersurfaces $H \subset \P^N_R$
  of degree $d$ defined over $R$ such that letting $\sX' = \sX \bigcap H$, we have
  the following.
  \begin{enumerate}
  \item
    $\sX'$ is a connected and regular scheme which is flat of relative
    dimension $m-1$ over $S$ .
  \item
    $\sX'_\eta$ is smooth over $k$.
  \item
    $\sX'_\eta$ is geometrically integral over $k$ if $\sX_\eta$ is so.
 \item
   $\sX' \bigcap Y = (\sX'_s)_\red$ is an snc divisor on $\sX'$ whose irreducible
   components are $Y_1 \bigcap H, \ldots , Y_r \bigcap H$.
  \item
    $\sX' \bigcap T = \emptyset$.
  \item
    $Z_1, Z_2 \subset H$.
  \end{enumerate}
\end{thm}
\begin{proof}
By \cite[Lem.~5.1]{GK-Jussieu}, there exists $d_1 \gg 0$ such that
  $H^i_\zar(\sX_\eta, \sO_{\sX_\eta}(-j)) = 0$ for all
  $j \ge d_1$ and $0 \le i \le 1$. It follows that
  $H^0_\zar(\sX_\eta, \sO_{\sX_\eta}) \to H^0_\zar(\sX_\eta \bigcap G, \sO_{\sX_\eta \cap G})$
  is an isomorphism for every $G \in |\sO_{\P^N_K}(j)|(k)$ whenever $j \ge d_1$.
 In particular, $\sX_\eta \bigcap G$ is geometrically connected over $k$ if
 $\sX_\eta$ is geometrically connected over $k$ (cf. \cite[Tag 03GX]{SP}).
  Combining this with \cite[Thm.~3.10]{GK-JLMS},  we get that there exists
 $d \gg 0$ such that for all $j \ge d$, we can find a dense open
  subset $U \subset |\sI_{(Z_2)_\eta}(j)|$ such that every $G \in U(k)$
  has the property that $T_\eta \bigcap G = \emptyset$, $(Z_2)_\eta \subset G$ and
  $\sX_\eta \bigcap G$ is a smooth and connected $k$-scheme of dimension $m-1$.
Furthermore, $\sX_\eta \bigcap G$ is geometrically connected over $k$ if $\sX_\eta$ is
  so.

Since $Y$ is an snc divisor on a regular scheme, it is Cohen-Macaulay.
  Under our assumptions, \lemref{lem:Bertini-field} therefore implies that for all
  $d \gg 0$, there are infinitely many hypersurfaces $F \subset \P^N_\F$ having
  degrees at least $d$ defined over $\F$ such that $Z_1 \subset F$,
  $T \bigcap F = \emptyset$ and $Y \bigcap F$ is an snc $\F$-scheme of
  dimension $m-1$. We choose such an $F$ of degree $d'$.

We now apply \cite[Lem.~6.4]{GK-JLMS} which says that if ${\rm sp} \colon
\P^{q}_k(k) \to \P^{q}_\F(\F)$ denotes the specialization map
(where $q = \dim_k(|\sI_{Z_\eta}(d')|)$) , then
  ${\rm sp}^{-1}(F) \bigcap U(k)$ is an infinite set. We pick any
  $H' \in {\rm sp}^{-1}(F) \bigcap U(k)$ and let $H$ denote the closure of $H'$ in
  $\P^{N}_R$. It is then clear that $H \subset \P^N_R$ is defined over $R$ such
  that $H_\eta = H'$ and $H_s = F$. We let $\sX' = \sX \bigcap H$ so that
  $\sX'_\eta = \sX_\eta \bigcap H'$ and $\sX'_s = \sX_s \bigcap F$.
  Since $Y \bigcap F$ is reduced, letting $Y' := (\sX'_s)_\red$, we get
  $Y' =  Y \bigcap F$. This immediately implies properties (2), (5)
and (6). This also implies that $Y'$ is an snc $\F$-scheme of dimension $m-1$
  with irreducible components as claimed in (4). 

To establish property (1), we let $x \in Y'$ be a
  closed point so that $x \in Y'_i := Y_i \bigcap F$ for some $i \in J_r$.
  Since $Y_i$ is a regular Cartier divisor on
  $\sX$ and $\sX' = \sX \bigcap H$ is a locally principal closed subscheme of $\sX$,
  there are
  non-zero elements $f, g \in \sO_{\sX,x}$ such that
  $\sO_{\sX',x} = {\sO_{\sX,x}}/{(f)}$,
  $\sO_{Y_i,x} = {\sO_{\sX,x}}/{(g)}$ and $\sO_{Y'_i,x} = {\sO_{Y_i,x}}/{(f)} =
  {\sO_{\sX,x}}/{(f,g)}$. Since $\sO_{Y'_i,x}$ is a regular local ring of
  dimension $m-1$, we can find elements $x_1, \ldots , x_{m-1} \in \sO_{\sX,x}$ whose
  images in $\sO_{Y'_i,x}$ generate latter's maximal ideal. This implies that
  $(f,g, x_1, \ldots , x_{m-1})$ is the maximal ideal of $\sO_{\sX,x}$. We conclude
  from this that $\sO_{\sX',x} = {\sO_{\sX,x}}/{(f)}$ is a regular local ring of
  dimension $m$. We have thus shown that $\sX'$ is regular such that
  $\dim_k(\sX'_\eta) = \dim_\F(\sX'_s) = m-1$.

  
We next claim that $\sX'$ is connected. If not, then connectedness of $\sX_\eta$
  implies that $\sX'$ has a connected component which is faithfully flat over $S$
  and any other connected component must be contained in $\sX'_s$. In particular,
  it has dimension at most $m-1$. But this is a contradiction since the dimension
  of $\sX'$ at each of its closed point is $m$ by \cite[Thm.~14.2]{Matsumura}.
  It follows that $\sX'$ is connected (hence integral) and flat over $S$. This
  proves (1). If $\sX_\eta$ is geometrically integral (in particular, geometrically
  connected) over $k$, then it follows from the choice of $U$ that
  $\sX'_\eta = \sX_\eta \bigcap H_\eta = \sX_\eta \bigcap H'$ is geometrically
  connected over $k$. In combination with (2), this implies that $\sX'_\eta$ is
  geometrically integral over $k$. This proves (3).
Finally, we apply \lemref{lem:SNC-0}(1) to conclude that
  $Y'$ is an snc divisor on $\sX'$. This completes the proof.
\end{proof}

\vskip.4cm

{\bf AI Declaration:} We hereby declare that the first version of this paper was
posted on arXiv in January 2026 with a different title
(arXiv:2601.15461v1 [math.AG]). We further declare that no AI tools of any kind
were used in any part of the preparation or writing of this paper.

\end{document}